\documentclass[11pt,reqno,oneside]{amsart}
\usepackage[T1]{fontenc}
\usepackage{lmodern}
\usepackage[letterpaper,hmargin=1.15in,vmargin=1.10in,headheight=14pt]{geometry}
\usepackage{amsmath,amssymb,microtype}
\usepackage{enumitem,tikz,booktabs,array}
\usepackage[hyphens]{url}
\definecolor{ink}{HTML}{1F3D7A}
\definecolor{accent}{HTML}{A6192E}
\usepackage[unicode,bookmarksnumbered,bookmarksdepth=2,colorlinks,linkcolor=blue,citecolor=blue,urlcolor=blue]{hyperref}
\hypersetup{pdftitle={Compact Hermitian manifolds of nonzero constant Chern holomorphic sectional curvature are K\"ahler},
  pdfauthor={Qingsong Wang and Fangyang Zheng},pdfsubject={Chern torsion and the K\"ahler condition on compact Hermitian manifolds}}
\newtheorem{lemma}{Lemma}[section]
\newtheorem{theorem}[lemma]{Theorem}
\newtheorem{proposition}[lemma]{Proposition}
\newtheorem{triangleidentity}[lemma]{Triangle identity}
\newtheorem{introtheorem}{Theorem}

\newtheorem*{maintheorem}{Main Theorem}
\newcommand{\mainthm}{\hyperref[thm:main]{Main Theorem}}

\theoremstyle{definition}
\newtheorem{example}[lemma]{Example}
\theoremstyle{plain}

\newcommand{\dd}{\mathrm d}
\newcommand{\tr}{\operatorname{tr}}
\newcommand{\vol}{\operatorname{vol}}
\newcommand{\cross}{\mathcal C}
\newcommand{\Span}[1]{\operatorname{span}\{#1\}}
\newcommand{\Id}{\operatorname{Id}}
\newcommand{\Gr}{\operatorname{Gr}}
\newcommand{\rad}{\operatorname{rad}}
\newcommand{\im}{\operatorname{Im}}
\newcommand{\rank}{\operatorname{rank}}
\newcommand{\standing}{\textup{(\(\star\))}}
\newcolumntype{Y}[1]{>{\raggedright\arraybackslash}p{#1\textwidth}}

\setlist[itemize]{leftmargin=1.7em,topsep=4pt,itemsep=3pt}
\newtheorem{corollary}[lemma]{Corollary}
\allowdisplaybreaks[1]
\title[Constant Chern holomorphic sectional curvature]{Compact Hermitian manifolds of nonzero constant\\ Chern holomorphic sectional curvature are K\"ahler}
\author{Qingsong Wang}
\address{Qingsong Wang. Hal{\i}c{\i}o\u{g}lu Data Science Institute, University of California San Diego, La Jolla, CA 92093, USA}
\email{qswang92@gmail.com}
\author{Fangyang Zheng}
\address{Fangyang Zheng. School of Mathematical Sciences, Chongqing Normal University, Chongqing 401331, China}
\email{20190045@cqnu.edu.cn; franciszheng@yahoo.com}\thanks{Zheng is the corresponding author and is partially supported by National Natural Science Foundation of China
with the grant No. 12471039 and 12626201.}

\subjclass[2020]{53C55 (primary), 53C05 (secondary)}
\keywords{Chern connection, holomorphic sectional curvature, Hermitian manifolds, flat connections, Chern torsion.}

\date{December 12, 2026}

\begin{document}

\begin{abstract}
We prove that a compact Hermitian manifold of nonzero constant
Chern holomorphic sectional curvature is K\"ahler.
On a holomorphic slice of the complexified manifold the Chern
connection is flat. For any flat connection, we show that the first
variations of geodesic triangles at one vertex determine the parallel
coframe and detect the subspaces tangent to parallel leaves. The
curvature hypothesis gives a potential whose derivative has prescribed
diagonal, and hence a quadratic equation for the first variations.
We use this equation on surfaces and on three-dimensional leaves to
relate the derivative of the torsion to its iterate. In higher
dimensions we compare triangles with a common side to exclude
nonzero torsion.
\end{abstract}
\maketitle
\begingroup
\setlength{\parskip}{2.5pt}
\tableofcontents
\endgroup
\clearpage

\section{Introduction, statement, and outline of proof ideas}
Let \(g\) be a Hermitian metric on a complex manifold \(M\), and
let \(R\) be the curvature of its Chern connection. The Chern
holomorphic sectional curvature is
\[
             H(X)=\frac{R_{X\bar X X\bar X}}{|X|^4},
             \qquad 0\ne X\in T^{1,0}_{x_0}M .
\]
If \(g\) is K\"ahler, polarization of \(|X|^4H(X)\) recovers
\(R\). In general it recovers only the part of \(R\) symmetric
in the two holomorphic and in the two antiholomorphic arguments.
When \(M\) is compact and \(H\) is a nonzero constant, must
\(g\) be K\"ahler? We answer this longstanding question in the
affirmative.

\begin{maintheorem}\phantomsection\label{thm:main}
Let \((M^n,g)\) be a compact Hermitian manifold.
If the Chern holomorphic sectional curvature of \(g\) is a nonzero
constant \(c\), then \(g\) is K\"ahler.
\end{maintheorem}

In dimension one the fundamental form is closed by degree.
For compact surfaces, Balas and Gauduchon \cite{BG} proved the
negative case in 1985 and Apostolov, Davidov and Mu\v{s}karov
\cite[Theorem~2]{ADM} proved the general case in 1996.
Qin and Tian proved the threefold case even locally
\cite[Theorem~C]{QT} and the compact case for \(c<0\) in all
dimensions \cite[Corollary~1.2]{QTN}. The case left open is
\(c>0\) with \(n\ge4\). We give a proof for both signs in every dimension.

We remark that originally the so-called {\em constant holomorphic sectional curvature conjecture} states that if  the Chern holomorphic sectional curvature of a compact Hermitian manifold is a constant $c$, then when $c\neq 0$ the metric must be K\"ahler, while when $c=0$ the metric must be Chern flat. The $c\neq 0$ case is now confirmed by the above theorem, while the $c=0$ case turned out to be false, as Qin and Tian \cite{QT} constructed a counterexample in dimension $n=7$. However, the statement for the $c=0$ case is true when $n=2$ by \cite{BG} and when $n=3$ by \cite{ChenZn=3} and \cite{QT}. It remains an interesting question on what would happen in dimensions between $4$ and $6$.

In \cite{Zheng-survey}, Zheng surveyed on the partial confirmation of this conjecture under various additional assumptions, for example when for all twistor spaces by Davidov, Grantcharov and Mu\v{s}karov \cite{DGM}, for locally conformally K\"ahler manifolds by Chen, Chen and Nie \cite{CCN} when $c\leq 0$ and for all signs by Huang and Wan \cite{HuangWan}, for all Chern K\"ahler-like manifolds by Tang \cite{Tang}, for all Bismut K\"ahler-like manifolds by Rao and Zheng \cite{RaoZ}, for all compact complex  nilmanifolds by Li and Zheng \cite{LiZ}. We refer the readers to \cite{Zheng-survey} and the excellent paper by Angella \cite{Angella} for more discussions and references.

Bismut torsion-parallel (BTP) manifolds form an interesting class of special Hermitian manifolds. This class was treated systematically by Zhao and Zheng in \cite{ZhaoZ-curvature}, and it contains all Bismut K\"ahler-like manifolds (hence  all Bismut flat manifolds \cite{WYZ}) by another work of Zhao and Zheng \cite{ZhaoZ-Crelle}. For all non-balanced BTP manifolds, the conjecture was proved by  Chen and Zheng in \cite{ChenZnb}. For balanced BTP manifolds, the $3$ dimensional case was proved  by Chen and Zheng in \cite{ChenZnb}, utilizing the classification results of Zhao and Zheng in \cite{ZhaoZ-threefold} for such threefolds, the $4$-dimensional case was proved by Wang and Zheng in \cite{WZ4}, while the general dimensional case was proved independently by Wang and Zheng in \cite{WZ} and by H. Wang in \cite{HWang}. 

The idea of proof of the \mainthm\ of the present paper mimics the proof in \cite{WZ}, where the BTP assumption turns the tangent space at any fixed point into a Lie algebra with bracket given by the Chern torsion, and discussion was focused on special Lie subalgebras. Without the BTP assumption, the argument can still be made to work, but one has to consider the torsion over a small neighborhood of the fixed point. In the rest of this section, we will give a brief outline of the ideas of the proof, while leaving the details to the later sections and appendices.

\vspace{0.2cm}

\subsection*{Subspaces closed under torsion}
The \mainthm\ asserts that the Chern torsion \(T\) vanishes, since
this characterizes K\"ahler metrics. When \(H=c\), polarization
determines the part of \(R\) symmetric in both pairs of arguments,
and the Bianchi identity expresses the remaining parts through first
derivatives of \(T\) (Section~\ref{sec:curvature}). Thus the
curvature is determined by \(c\) and the derivatives of \(T\), and
its identities become equations for the torsion. We study these
equations on subspaces of the tangent space that are closed under
\(T\). For general vectors \(x,y\), the torsion gives a third
direction \(T(x,y)\). If the three-space \(\Span{x,y,T(x,y)}\) were
closed under the torsion and the curvature, the equations restricted
to it would force \((\nabla'_xT)(x,y)=-2T(x,T(x,y))\), where
\(\nabla'\) is the \((1,0)\) part of the Chern connection. This
fails at general points. In dimension at least three, we show that
nonzero torsion would force exactly this closure.

In our earlier work on balanced metrics with Bismut-parallel torsion
\cite[Theorem~2]{WZ}, such subspaces could be found at a single
point. There \(T\) is a Lie bracket preserved by the Bismut
connection, and the Bismut curvature acts by derivations of this
bracket. Subspaces closed under \(T\) are subalgebras, and the
curvature preserves those built from the bracket, such as the derived
algebra and the radical. The hypothesis \(H=c\) expresses the Bismut
curvature through \(c\) and \(T\), so the argument there is algebra
in one tangent space.

We now work locally. The curvature equation
implies that the metric is real analytic. We complexify and hold the
conjugate coordinates fixed. On the resulting slice the Chern
connection is flat, and a parallel frame identifies all tangent spaces
with \(V=T^{1,0}_{x_0}M\). Writing \(e_a\) for the parallel field with
value \(a\in V\), we have \([e_a,e_b]=-e_{T(a,b)}\). For
Bismut-parallel torsion, \(T\) is constant along the slice and the
parallel fields are left-invariant fields on a Lie group
(Example~\ref{ex:btp}). In general \(T\) varies along the slice.

A subalgebra is then replaced by a \emph{parallel leaf}, a
submanifold whose tangent spaces are one fixed subspace
\(S\subset V\) in the parallel frame. The parallel fields with
values in \(S\) are tangent to it, so \(T(S,S)\subseteq S\) at each
of its points. For parallel torsion, the tangent spaces of the leaves
through \(x_0\) are exactly the subalgebras of \(V\). In general, the
torsion at \(x_0\) does not decide whether a leaf exists. In
Example~\ref{ex:fourth}, two flat connections have the same torsion
at the origin, and \(\Span{x,y,T(x,y)}\) is tangent to a parallel
leaf for only one of them. No fixed number of derivatives of the
torsion at the origin decides it either.

\subsection*{Torsion along geodesic triangles}
To decide from the vertex whether a parallel leaf exists, we use
geodesic triangles. A geodesic of the flat connection has constant
velocity in the parallel frame. Take \(x,y\in V\) spanning a plane
\(P\), the initial plane. From \(x_0\) follow the geodesics with
initial velocities \(tx\) and \(sy\) for unit time, to points \(p_t\)
and \(q_s\), and join these endpoints by a third geodesic. Its
velocity in the frame is a vector \(\ell(q_s,p_t)\). If the torsion
vanished, the three velocities would close up into a triangle in
\(V\). In general
\[
       d(t,s)=sy+\ell(q_s,p_t)-tx
\]
is the integral of the torsion over the triangle
(Figure~\ref{fig:development}). This vector at the vertex depends on
the torsion at the points of the triangle. For parallel torsion the
Baker--Campbell--Hausdorff formula computes it from \(T\) at \(x_0\)
(Example~\ref{ex:btp}). Shrinking the side with velocity \(sy\) gives
the first variation
\[
       w_x(t)y=-\partial_s d(t,0)=\tfrac t2 T(x,y)+O(t^2).
\]
It depends on the torsion along the geodesic from \(x_0\) to \(p_t\),
and its leading coefficient is the torsion at \(x_0\). For a subspace
\(S\subset V\), let \(\mathcal W_S\) be the span of the first
variations with both initial velocities in \(S\).

The first variations at one vertex determine the connection near
it, and they decide whether a parallel leaf exists. The following two
results hold for any flat connection and use no metric.

\begin{introtheorem}[Theorem~\ref{thm:coframe}]\label{thm:A}
Let a smooth real or holomorphic connection be flat near \(x_0\).
The first variations, given for \(tx\) in a neighborhood of zero in
\(V\), determine the parallel coframe in exponential coordinates
at \(x_0\). Every smooth or
holomorphic germ \(K\) of matrices with \(K(0)=\Id\) and \(K(z)z=z\)
arises as \(K(tx)=\Id+w_x(t)\) for such a connection.
\end{introtheorem}

\begin{introtheorem}[Theorem~\ref{thm:leaf-test}]\label{thm:B}
In the setting of Theorem~\ref{thm:A}, let \(S\subset V\) be a
subspace. Then \(\exp_{x_0}S\) is a parallel leaf with tangent space
\(S\) if and only if \(\mathcal W_S\subseteq S\).
\end{introtheorem}

In Example~\ref{ex:fourth}, a first variation leaves
\(\Span{x,y,T(x,y)}\) for exactly one of the two connections.
Adjoining the first variations and repeating the test gives the
smallest parallel leaf through \(x_0\) whose tangent space contains
\(P\). When torsion is parallel this recovers the Lie subalgebra
generated by \(P\).

\subsection*{Potentials with a fixed diagonal}
The curvature hypothesis constrains these displacements through a
potential. For \(H=c\ne0\) we symmetrize the barred indices of the
Chern curvature, raise them and divide by \(c\). This gives a
bilinear map \(L:V\times V\to S^2V\) with \(L(v,v)=v^2\). On each
slice there is a holomorphic map \(F\) into
\(\operatorname{Hom}(V,S^2V)\) with \(\dd F(e_a)b=L(a,b)\)
(Lemma~\ref{lem:potential}). Thus \(F\) is a potential for \(L\), and
the values \(L(v,v)=v^2\) on the diagonal are fixed. Along a geodesic
with velocity \(u\) in the frame, the derivative of \(Fu\) is therefore
\(u^2\). The
change of \(F\) between the endpoints of one side can also be computed
along the other two sides. Comparing the two computations constrains
the displacement, and only the value of \(L\) at the vertex enters.

\begin{introtheorem}[Triangle identity~\ref{thm:triangle} and Theorem~\ref{thm:point-data}]\label{thm:C}
Let a holomorphic connection be flat near \(x_0\), and let \(F\) be
a holomorphic map into \(\operatorname{Hom}(V,S^2V)\) such that
\(L(a,b)=\dd F(e_a)b\) satisfies \(L(a,a)=a^2\). Then every small
triangle with initial velocities in a plane \(P\) satisfies
\[
                    d(t,s)^2\in L(V,P),
\]
with \(L\) evaluated at \(x_0\). If this \(L\) is injective on
\(V\otimes P\) for one plane \(P\), then \(T\) and \(L\) at \(x_0\)
determine the parallel coframe in exponential coordinates.
\end{introtheorem}

Since \(d(t,s)\) integrates the torsion over the triangle, the
inclusion is an algebraic condition at \(x_0\) on the torsion nearby.
The second statement replaces the group law of the parallel case: the
values of \(T\) and \(L\) at one point determine the parallel coframe
near that point.

The leading coefficient of \(d(t,s)^2\) is \(s^2t^2\,T(x,y)^2/4\), and
we identify the two terms of \(L(V,x)+L(V,y)\) that give it
(Lemma~\ref{lem:pure}). This coefficient identity remains informative
when \(L(V,P)=S^2V\), so that the inclusion of the square imposes no
condition. That happens on surfaces and, when \(L\) is injective on
\(V\otimes P\), in dimension three.

\subsection*{Three-dimensional leaves}
In these dimensions we use the coefficient identity to compare the
derivative of torsion along \(x\) with the result of applying
\(T(x,\cdot)\) a second time. With \(\nabla'\) the flat connection, put
\[
               J_xy=(\nabla'_xT)(x,y)+2T(x,T(x,y)).
\]

\begin{introtheorem}[Theorem~\ref{thm:three}]\label{thm:D}
In the setting of Theorem~\ref{thm:C}, suppose that \(\dim V=3\).
If at one point some plane \(P=\Span{x,y}\) satisfies
\(T(x,y)\notin P\) and \(L\colon V\otimes P\to S^2V\) is an
isomorphism, then \(J=0\) in a neighborhood of that point.
\end{introtheorem}

The theorem also applies to three-dimensional parallel leaves. Suppose
that \(L\) at \(x_0\) is injective on \(V\otimes P\) and that a
three-space \(B\supset P\) is closed under the torsion and the
curvature, that is, \(T(B,B)\subseteq B\) and
\(L(B,B)\subseteq S^2B\). Then \(\exp_{x_0}B\) is a parallel leaf on
which the restrictions of \(T\) and \(L\) satisfy the identities used
in the proof of Theorem~\ref{thm:D} (Corollary~\ref{cor:three-leaf}). If moreover
\(T(x,y)\notin P\), Theorem~\ref{thm:D} gives \(J=0\) on the leaf.
For the Chern connection this fails at general points: if \(T\ne0\),
the mixed curvature equations give \(J_xy\ne0\) for general \(x,y\)
(Proposition~\ref{prop:repeated}).

\subsection*{The proof of the Main Theorem}
For \(n=2\) every torsion has the form \(T(x,y)=\alpha(x)y-\alpha(y)x\),
and Lemma~\ref{lem:conformal} shows that it vanishes. Let \(n\ge3\),
and suppose that \(T\ne0\) on an open set. The metric enters through
three facts at general points, stated in Section~\ref{sec:metric}. We
use compactness to exclude nonzero proper subspaces \(I\subset V\)
with \(L(I,V)\subseteq S^2I\). We use this exclusion to prove that
\(L\) is injective on \(V\otimes P\) for a general plane \(P\). The
third fact is \(J_xy\ne0\) for general \(x,y\).

By Lemma~\ref{lem:conformal}, \(T(x,y)\notin P\) for a general pair,
so \(B=\Span{x,y,T(x,y)}\) has dimension three. By
Lemma~\ref{lem:three-test}, \(B\) is not closed under both \(T\) and
\(L\), since on the corresponding leaf Theorem~\ref{thm:D} would give
\(J_xy=0\). In dimension three \(B=V\) is closed under both, so \(n\ge4\).

\begin{figure}[htb]
\centering
\begin{tikzpicture}[x=1cm,y=1cm,font=\small,>=stealth,
                    side/.style={draw=ink,thick,->,shorten >=1.7pt},
                    pt/.style={circle,fill=ink,inner sep=1.4pt}]
 \coordinate (o) at (0,0);
 \coordinate (r) at (1.7,0);
 \coordinate (p) at (4.8,0);
 \coordinate (q) at (1.1,2.4);
 \fill[ink!8] (o)--(q)--(p)--cycle;
 \fill[accent!10] (r)--(q)--(p)--cycle;
 \draw[side] (o)--(q);
 \draw[side] (o)--(p);
 \draw[side,line width=1.4pt] (q)--(p);
 \draw[accent,thick,->,shorten >=1.7pt] (r)--(q);
 \draw[ink] (0.5,0) arc (0:65.4:0.5);
 \node[ink] at (32:0.82) {\(P\)};
 \draw[accent] (r) ++(0.45,0) arc (0:104:0.45);
 \path (r) ++(48:0.84) node[accent] {\(P_{r,s}\)};
 \node[pt,label=below:\(x_0\)] at (o) {};
 \node[pt,fill=accent,label=below:\(p_r\)] at (r) {};
 \node[pt,label=below:\(p_t\)] at (p) {};
 \node[pt,label=above:\(q_s\)] at (q) {};
 \node at (2.4,-1.2) {(a) Two triangles with a common side};
 \begin{scope}[shift={(9.5,-0.1)}]
  \coordinate (s1) at (0,0);
  \coordinate (s2) at (0,2.95);
  \filldraw[draw=ink!60,fill=ink!9] (s1)--(s2)--++(-2.6,-0.7)--++(0,-2.95)--cycle;
  \filldraw[draw=accent!70,fill=accent!9] (s1)--(s2)--++(2.3,-0.45)--++(0,-2.95)--cycle;
  \draw[ink,thick] (s1)--(s2);
  \coordinate (torsion) at (0,0.75);
  \coordinate (ex) at (0,2.3);
  \coordinate (ey) at (-1.6,1.3);
  \draw[ink,densely dotted,thick] (torsion)--(ey);
  \draw[accent,line width=1.6pt,->] (torsion)--(0,1.75);
  \node[pt,label={right:\([T(x,y)]\)}] at (torsion) {};
  \node[pt,label={right:\([Ex]\)}] at (ex) {};
  \node[pt,label={left:\([Ey]\)}] at (ey) {};
  \node[accent,anchor=east] at (-0.06,1.62) {\([w_x(t)y]\)};
  \node[ink] at (-1.85,0.12) {\(\mathbb P(\mathcal W_P)\)};
  \node[accent] at (1.55,0.22) {\(\mathbb P(\mathcal W_r)\)};
  \node at (-0.15,-1.1) {(b) The two spaces in \(\mathbb P(V)\)};
 \end{scope}
\end{tikzpicture}
\caption{The two comparisons in the proof of the Main Theorem.
(a) The triangles with vertices \(x_0\) and \(p_r\) share the side
from \(q_s\) to \(p_t\). Their initial planes are \(P\) and
\(P_{r,s}\), with \(P_{r,s}\to P_r\) as \(s\to0\). (b) The spaces
\(\mathcal W_P\) and \(\mathcal W_r\) spanned by the first variations
at the two vertices, drawn as projective planes. They are distinct
and meet in the line containing the directions \([w_x(t)y]\), which
start at \([T(x,y)]\). This line passes through a point \([Ex]\)
that depends on \(x\) but not on \(y\). The dotted line comes from
the reversed basis \(y,x\), so \(\mathcal W_P\) is spanned by
\(T(x,y)\), \(Ex\) and \(Ey\).}
\label{fig:triangle}
\end{figure}
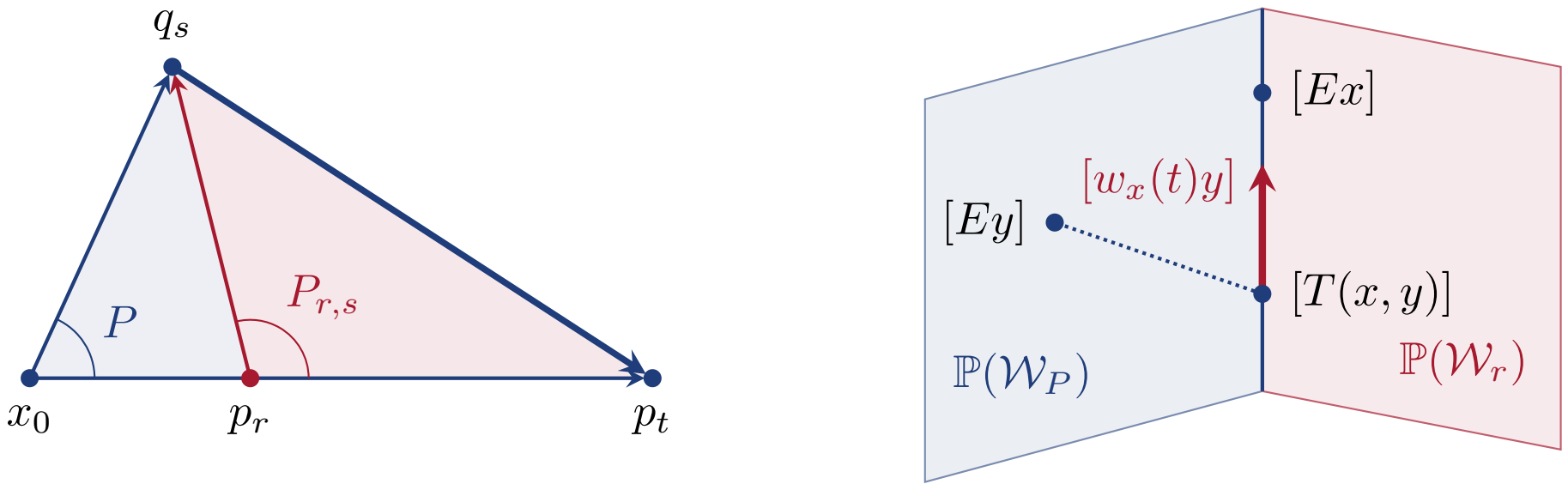

For \(n\ge4\) we compare \(B\) with the space \(\mathcal W_P\) of
first variations. Using their squares, which lie in \(L(V,P)\) by
Theorem~\ref{thm:C}, we prove that \(\dim\mathcal W_P=3\) at a
general point and for a general plane \(P\). Since
\(T(P,P)\subseteq\mathcal W_P\), the first variations stay in \(B\)
exactly when \(\mathcal W_P=B\), that is, when \(P\subseteq\mathcal W_P\).
To show that they leave \(B\), we move the vertex \(x_0\) to a point
\(p_r\) of the side towards \(p_t\), keeping the side from \(q_s\) to
\(p_t\) (Figure~\ref{fig:triangle}(a)). For this fixed pair \(x,y\),
the curve \(t\mapsto w_x(t)y\) lies in both \(\mathcal W_P\) and the
space \(\mathcal W_r\) of first variations at \(p_r\). If both spaces
contained their initial planes, they would coincide, and
\(B=\mathcal W_P\) would be closed under \(T\) and \(L\). Thus some
first variation leaves \(B\).

For general small \(r\), we show that \(\mathcal W_P\cap\mathcal W_r\)
is a plane, so the directions \([w_x(t)y]\) trace part of a projective
line. To show that the first variations nevertheless stay in \(B\), we
vary the initial plane at the fixed vertex. For fixed \(x\) the lines
obtained as \(y\) varies pass through a common point \([Ex]\), with
\(E\) linear, and \(\mathcal W_P=\Span{T(x,y),Ex,Ey}\)
(Figure~\ref{fig:triangle}(b)). The curvature identities put these
three vectors in \(P+{\mathbb C}a\) for one vector \(a\) independent of \(P\).
Since \(\mathcal W_P\) has dimension three, it equals \(P+{\mathbb C}a\) and
contains \(P\). This contradiction proves the \mainthm.

\subsection*{Organization}
Part~\ref{part:flat} concerns a flat connection and uses no metric.
Section~\ref{sec:flat} computes the displacements of geodesic
triangles and their first variations, and Section~\ref{sec:recon} proves Theorems~\ref{thm:A}
and~\ref{thm:B}. Section~\ref{sec:tri} adds a potential with a fixed
diagonal and proves Theorem~\ref{thm:C}. Section~\ref{sec:leaves}
proves Theorem~\ref{thm:D}.

Part~\ref{part:hsc} proves the \mainthm.
Section~\ref{sec:chern} constructs the slice and the potential from
the curvature equation. In Section~\ref{sec:outline} we deduce
the \mainthm\ from three propositions about first variations.
We prove them in Sections~\ref{sec:surface}--\ref{sec:lines} by
varying the basis of a plane, moving the vertex along a side and
varying the plane at a fixed vertex. The three facts about the
ambient metric are proved in
Appendices~\ref{sec:compact}--\ref{sec:repeated}. We use compactness
directly only in Appendix~\ref{sec:compact}.
Table~\ref{tab:notation} lists the notation.

\begin{table}[!ht]
\centering
\phantomsection
\addcontentsline{toc}{subsection}{\protect\tocsubsection{}{}{Notation}}
\caption{Notation}\label{tab:notation}\label{sec:notation}
\small
\renewcommand{\arraystretch}{1.12}
\begin{tabular}{@{}Y{0.25}Y{0.56}l@{}}
\toprule
Symbol & Meaning & Introduced\\
\midrule
\(V,\ \vartheta,\ e_a\) & tangent space at the vertex, parallel coframe and parallel field & \S\ref{sec:development}\\
\(\ell(p,q),\ p_t,\ q_s,\ d(t,s)\) & velocity of the geodesic from \(p\) to \(q\) in the parallel frame, two vertices and the displacement of the triangle & \S\ref{sec:development}\\
\(T(U,Z),\ T_x,\ \mathcal T\) & span of torsion values, \(T(x,\cdot)\), and the image \(T(V,V)\) & \S\S\ref{sec:development}--\ref{sec:one-side}\\
\(P,\ T(P,P)\) & initial plane \(\Span{x,y}\) and its torsion line \({\mathbb C}T(x,y)\) & \S\ref{sec:variations}\\
\(w_x(t)y,\ \mathcal W_S\) & first variation, and the span of the first variations with velocities in \(S\) & \S\ref{sec:variations}\\
\(K_x(t),\ \Phi_x(t)\) & \(\Id+w_x(t)\) and \(tK_x(t)^{-1}\) & \S\ref{sec:one-side}\\
\(F,\ L\) & potential and its derivative \(L(a,b)=\dd F(e_a)b\) & \S\ref{sec:column}\\
\(ab,\ UU',\ uV\) & products in \(S^2V\) & \S\ref{sec:sym}\\
\(L_x,\ I_x,\ \mathcal L_P\) & the column \(L(\cdot,x)\), its image, and \(L(V,P)\) & \S\ref{sec:sym}\\
\(m_x\) & multiplication by \(x\) in \(S^2V\) & \S\ref{sec:third-side}\\
\(k_p(x,y),\ J_x y\) & the coefficient in \eqref{eq:w} and the derivative in \eqref{eq:def-J} & \S\ref{sec:shrinking}\\
\(\Gamma,\ \Gamma_x,\ \Gamma_y\) & inverse of \(L\) on \(V\otimes P\) and its coefficients & \S\ref{sec:determination}\\
\(\cross,\ \kappa\) & components of the Chern curvature in \eqref{eq:curv} & \S\ref{sec:curvature}\\
\(Y_P,\ Z_P\) & closure of the directions of first variations, and the directions whose squares lie in \(\mathcal L_P\) & \S\S\ref{sec:statements}, \ref{sec:projection}\\
\(\Psi_{x,y}\) & map on \(P\) whose values span \(\mathcal W_P\) & \S\ref{sec:first-side}\\
\(E,\ \lambda,\ \varphi\) & common points and the coefficients in \eqref{eq:coefs} & Lemma~\ref{lem:endpoint-linear}\\
\bottomrule
\end{tabular}
\end{table}

\vspace{0.5cm}

\part{Geodesic triangles of flat connections}\label{part:flat}

\vspace{0.3cm}

\section{First variations of geodesic triangles}\label{sec:flat}
Let a smooth real or holomorphic connection be flat near \(x_0\).
We transport the velocities of the sides of a geodesic triangle with
vertex \(x_0\) to the tangent space at \(x_0\). They need not close up
into a triangle, and we express the displacement as an integral of
torsion. Shrinking one side gives the first variations that we use
throughout. All statements are local
near \(x_0\).

\vspace{0.1cm}

\subsection{The displacement of a triangle}\label{sec:development}
Write \(V\) for the tangent space at \(x_0\) and
\(\vartheta_p:T_pM\to V\) for parallel transport back to \(x_0\).
Flatness makes this identification independent of the path.
Let \(e_a\) denote the parallel field with \(\vartheta(e_a)=a\).
We use the full torsion \(T(X,Y)=\nabla_XY-\nabla_YX-[X,Y]\).
In the parallel frame we have
\[
      \dd\vartheta(e_a,e_b)=-\vartheta([e_a,e_b])=T(a,b).
\]
Thus \([e_a,e_b]=-e_{T(a,b)}\). For parallel \(p,x,y\) the Jacobi
identity for these fields gives
\begin{equation}
 \sum_{\mathrm{cyc}}(\nabla_pT)(x,y)
             =-\sum_{\mathrm{cyc}}T(T(p,x),y).
             \label{eq:cyclic}
\end{equation}
We write \(T|_p(a,b)\) when we wish to indicate the point, and
\(T_x=T(x,\cdot)\). For subspaces \(U,Z\subset V\), let \(T(U,Z)\) denote the span of
the values with arguments in \(U,Z\) at the point in question.

A geodesic is an integral curve of a parallel field, so its velocity
is constant in the parallel frame.
Write \(\exp_p\) for the exponential map and
\(\log_p\) for its local inverse. For a short geodesic from \(p\) to
\(q\) in unit time, this constant velocity is
\[
       \ell(p,q)=\vartheta_p\log_p(q)=\int_p^q\vartheta .
\]
The integral is along the geodesic. Reversal gives
\(\ell(q,p)=-\ell(p,q)\). Local inversion of
\((p,v)\mapsto(p,\exp_p v)\) gives smooth or holomorphic dependence
on the endpoints.

Set \(p_t=\exp_{x_0}(tx)\) and \(q_s=\exp_{x_0}(sy)\).
We compare two paths from \(x_0\) to \(p_t\), the geodesic and the
detour through \(q_s\). Integrating \(\vartheta\) along a path from
\(x_0\) gives a path in \(V\) from \(0\), the development of the
original path \cite[Ch.~III, \S4]{KN}. The geodesic gives the segment
from \(0\) to \(tx\), and the detour gives a broken line ending at
\(sy+\ell(q_s,p_t)\). The displacement from the first endpoint to the
second is
\begin{equation}
 d_{x,y}(t,s)=sy+\ell(q_s,p_t)-tx
       =\oint_{\partial\Delta}\vartheta=\int_\Delta\dd\vartheta .
 \label{eq:develop}
\end{equation}
Here \(\Delta\) is any local piecewise smooth real two-chain with
oriented boundary \(x_0\to q_s\to p_t\to x_0\). The last equality is
Stokes' theorem. We write the last integral as \(\int_\Delta T\).
In dislocation theory this displacement is the Burgers vector
of the loop \cite{OY}.

\begin{figure}[htb]
\centering
\begin{tikzpicture}[x=1cm,y=1cm,font=\small,>=stealth,
  edge/.style={very thick,ink,->,shorten >=2pt},
  pt/.style={circle,fill=ink,inner sep=1.25pt}]
 \coordinate (O) at (0,0);
 \coordinate (Q) at (1,1.8);
 \coordinate (A) at (4,0);
 \fill[ink!8] (O)--(Q)--(A)--cycle;
 \draw[edge] (O)--(Q);
 \draw[edge] (Q)--(A);
 \draw[edge] (O)--(A);
 \node[pt,label=below:\(x_0\)] at (O) {};
 \node[pt,label=above:\(q_s\)] at (Q) {};
 \node[pt,label=below:\(p_t\)] at (A) {};
 \node at (2,-.94) {(a) On the manifold};
 \begin{scope}[shift={(6.8,0)}]
 \coordinate (B) at (0,0);
 \coordinate (C) at (1,1.8);
 \coordinate (D) at (4,0);
 \coordinate (E) at (4.46,.91);
 \draw[edge] (B)--node[left]{\(sy\)}(C);
 \draw[edge] (C)--node[above]{\(\ell(q_s,p_t)\)}(E);
 \draw[edge] (B)--node[below]{\(tx\)}(D);
 \draw[accent,line width=1.35pt,->,shorten >=2pt] (D)--node[right]{\(d(t,s)\)}(E);
 \node[pt,label=below:\(0\)] at (B) {};
 \node[pt] at (C) {}; \node[pt] at (D) {}; \node[pt,fill=accent] at (E) {};
 \node at (2.3,-.94) {(b) In the tangent space};
 \end{scope}
\end{tikzpicture}
\caption{Two paths to the same point. Integrating the parallel coframe
along them gives two paths in the tangent space, whose endpoints differ
by the integral of torsion.}
\label{fig:development}
\end{figure}
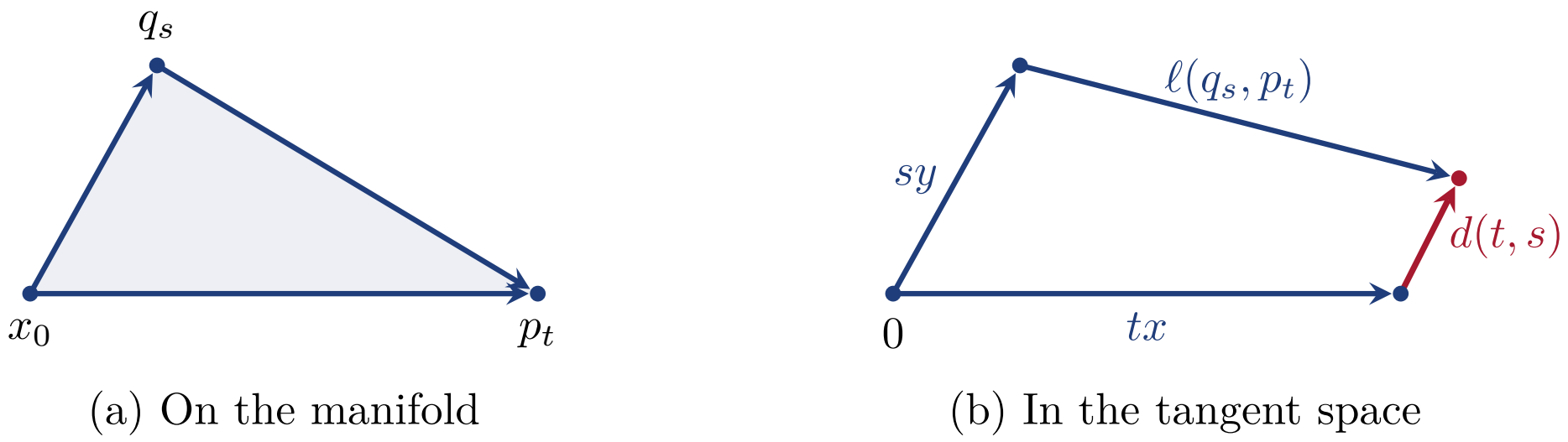

\vspace{0.1cm}

\subsection{The initial plane and the torsion image}\label{sec:variations}
Fix \(p_t\). Move \(q_s\) towards \(x_0\) and take the first variation
\[
        w_x(t)y=-\left.\frac{\partial}{\partial s}\right|_{s=0}
                   d_{x,y}(t,s).
\]
It is linear in \(y\), depends on \(x,t\) through \(tx\), and vanishes
when \(y=x\). For any subspace \(S\subset V\) write
\[
       \mathcal W_S=\Span{w_x(t)y:x,y\in S,\ tx\text{ near }0}.
\]
We take the span on shrinking neighborhoods until it stabilizes,
which happens since the dimension is finite. At other vertices we write
\(\mathcal W_S(p)\) to indicate the base point. For \(S=P\) a plane
it suffices to vary the ordered basis \(x,y\) of \(P\).

The leading term is \(w_x(t)y=tT(x,y)/2+O(t^2)\), as we show
below. Thus the pointwise image \(\mathcal T=T(V,V)\) and the space of
first variations satisfy
\[
             T(P,P)={\mathbb C}T(x,y)\ \subseteq\ \mathcal T\cap\mathcal W_P
\]
over \({\mathbb C}\), with the corresponding real statement over \(\mathbb R\).
If torsion is parallel, \eqref{eq:develop} gives \(\mathcal W_P\subseteq\mathcal T\).
When the image of torsion moves, a triangle can leave \(\mathcal T\).

\begin{example}\label{ex:fourth}
On \({\mathbb C}^4\), for \(\epsilon=0,1\), declare the coframe
\[
   (\dd u,\dd v,\dd r+u\,\dd v,\dd z+\epsilon u^2\,\dd v)
\]
parallel. These connections are also the Chern connections of the
metrics for which the coframes are unitary, since the dual frames
are holomorphic and unitary. The only nonzero torsion product
up to skew symmetry is \(T(e_1,e_2)=e_3+2\epsilon u e_4\).
The image of torsion is a line everywhere in both examples.

At the origin take \(x=e_1,\ y=e_2,\ P=\Span{x,y}\).
On the side from \(q_s\) to \(p_t\), the first two coordinates
are \((\lambda t,(1-\lambda)s)\), \(0\le\lambda\le1\).
Only \(u\,\dd v\) and \(\epsilon u^2\,\dd v\) contribute to the loop integral.
Hence
\[
 d_{x,y}(t,s)=-\tfrac{st}{2}e_3-\epsilon\tfrac{st^2}{3}e_4,
 \qquad w_x(t)y=\tfrac t2e_3+\epsilon\tfrac{t^2}{3}e_4 .
\]
Here \(T(P,P)=\mathcal T={\mathbb C}e_3\) at the origin for both connections.
The first two forms are exact, so no other variation can add a
component in \(P\). We obtain
\[
\begin{array}{c|cc}
 &\mathcal W_P&\dim(P+\mathcal W_P)\\ \hline
 \epsilon=0&{\mathbb C}e_3&3\\
 \epsilon=1&\Span{e_3,e_4}&4 .
\end{array}
\]
Replacing \(u^2\) by \(u^m\), \(m\ge2\), changes the last term of
\(w_x(t)y\) to \(\epsilon t^m e_4/(m+1)\).
The two connections then agree in their torsion derivatives at
the origin through order \(m-2\). No fixed number of derivatives
there suffices to decide whether \(\dim(P+\mathcal W_P)=4\).
\end{example}

\vspace{0.1cm}

\subsection{Comparison along a side}\label{sec:one-side}
We compute the first variation in terms of torsion along one ray.
Along \(p_t=\exp_{x_0}(tx)\) write \(T_x(t)=T|_{p_t}(x,\cdot)\)
and define
\[
 U'=-U T_x(t),\quad U(0)=\Id,\qquad
 \Phi_x'=U,\quad \Phi_x(0)=0 .
\]

These operators act on \(V\). We take the two endpoint derivatives
\(\dd_1\ell,\dd_2\ell\) in the parallel frame.
\begin{lemma}\label{lem:endpoint-derivative}
Let \(p=p_s\), \(q=p_t\), \(u=\ell(p,q)\). If the endpoints
move with velocities \(a,b\), respectively, then
\begin{equation}
 \frac{\Phi_x(t)-\Phi_x(s)}{t-s}\,\delta u=U(t)b-U(s)a.
 \label{eq:side-velocity}
\end{equation}
\end{lemma}
\begin{proof}
Parametrize the joining geodesics on \([0,1]\). On the original
side put \(\tau=s+\lambda(t-s)\) and let \(J(\lambda)\) be the
variation field in the parallel frame. Evaluating
\(\mathrm d\vartheta\) on the velocity and the variation field gives
\[
 J'=\delta u+(t-s)T_x(\tau)J,\qquad
 \frac{\mathrm d}{\mathrm d\lambda}\big(U(\tau)J\big)=U(\tau)\delta u.
\]
Integrating from \(J(0)=a\) to \(J(1)=b\) gives
\eqref{eq:side-velocity}. The divided difference extends to \(U(s)\)
at \(t=s\), so both endpoint derivatives are invertible for short sides.
\end{proof}

For \(s=0\) the lemma gives
\[
 K_x(t):=\Id+w_x(t)=-\dd_1\ell(x_0,p_t)=t\Phi_x(t)^{-1},
 \qquad \dd_2\ell(x_0,p_t)=K_x(t)U(t).
\]
Here \(K_x(0)=\Id\). Since \(T_x(t)x=0\), we have
\(\Phi_x(t)x=tx\) and \(K_x(t)x=x\). With \(T_x=T_x(0)\), expansion gives
\begin{equation}
 \Phi_x(t)=t\Id-\tfrac{t^2}2 T_x+\tfrac{t^3}6\big(T_x^2-T_x'(0)\big)+O(t^4).
 \label{eq:phi-series}
\end{equation}
Inverting \(\Phi_x(t)/t\) gives the leading term of \(w_x(t)y\)
used above.

\vspace{0.3cm}

\section{Reconstruction of the coframe and a test for parallel leaves}\label{sec:recon}
To restrict the torsion with triangles at a single vertex, we show
that their first variations determine the parallel coframe
(Theorem~\ref{thm:coframe}) and detect the subspaces tangent to
parallel leaves (Theorem~\ref{thm:leaf-test}).

\vspace{0.1cm}

\subsection{The coframe from first variations}\label{sec:coframe}
Write \(\exp_{x_0}^*\vartheta=A(z)\,\dd z\) in exponential coordinates.
Put \(K(tx)=K_x(t)\) and \((\mathcal E K)(z)=(\dd K)_z(z)\).

\begin{theorem}\label{thm:coframe}
The first variations of all triangles at \(x_0\) determine the
parallel coframe in exponential coordinates. More precisely,
\begin{equation}
          A(z)^{-1}=\Id-(\mathcal E K)(z)K(z)^{-1}.
          \label{eq:recover}
\end{equation}
Conversely, every smooth real or holomorphic matrix germ \(K\)
with \(K(0)=\Id\) and \(K(z)z=z\) arises in this way.
\end{theorem}
\begin{proof}
The derivative of \(\ell(x_0,p_t)\) in the second endpoint is the
derivative of the inverse exponential, in the parallel frame. Hence
\[
             A(tx)^{-1}=K_x(t)\Phi_x'(t).
\]
Differentiate \(\Phi_x(t)=tK_x(t)^{-1}\) and multiply on the left
by \(K_x(t)\). This gives \eqref{eq:recover}.

Conversely define \(A\) by \eqref{eq:recover}. Radial differentiation
of \(K(z)z=z\) gives \((\mathcal E K)(z)z=0\), so \(A(z)z=z\).
Declare \(A(z)\,\dd z\) parallel. The radial lines are geodesics with
their prescribed velocities, hence these coordinates are exponential.
For this connection the actual first variations, after adding the
identity, satisfy the same equation as the prescribed \(K\),
\[
 \frac{\dd}{\dd t}K(tx)=\frac{\Id-A(tx)^{-1}}{t}K(tx),\qquad K(0)=\Id.
\]
The coefficient extends across zero. Uniqueness concludes the proof.
\end{proof}

\vspace{0.1cm}

\subsection{A test for parallel leaves}\label{sec:leaf-test}
A \emph{parallel leaf} is a submanifold whose tangent spaces are
one fixed subspace of \(V\) in the parallel frame.
Given \(S\subset V\), the only possible such germ through
\(x_0\) with tangent space \(S\) is \(N=\exp_{x_0}S\). Indeed,
the fields \(e_a\), \(a\in S\), would be tangent along the leaf, so
their flows from \(x_0\) would lie in the leaf.

\begin{theorem}\label{thm:leaf-test}
The following conditions are equivalent.
\begin{enumerate}[label=\textup{(\roman*)},leftmargin=2em]
\item \(N\) is a parallel leaf through \(x_0\) with tangent space \(S\).
\item \(T|_{\exp_{x_0}z}(z,S)\subseteq S\) for all \(z\) in a neighborhood of zero in \(S\).
\item \(\mathcal W_S\subseteq S\).
\item All small triangles with initial velocities in \(S\) have displacement in \(S\).
\end{enumerate}
\end{theorem}
\begin{proof}
Along a parallel leaf the pullback of \(\vartheta\) takes values in
\(S\), so its exterior derivative does too. This proves (ii).
Conversely, vary the initial velocity \(x\) by \(y\in S\). In the frame
the variation field \(Z\) along \(p_t\) satisfies
\[
          Z'=y+T|_{p_t}(x,Z),\quad Z(0)=0,\quad Z(t)=tA(tx)y .
\]
This follows by evaluating \(\dd\vartheta\) on the two parameter
directions as in Lemma~\ref{lem:endpoint-derivative}.
By (ii), \(Z(t)\in S\), so \(A(tx)S=S\) by invertibility. This is (i).

Under (i) a short geodesic with tangent velocity stays in the leaf.
Local inversion of the restricted exponential gives the joining side
within the leaf, proving (iv). Shrinking one side gives (iii). Finally,
if (iii) holds, \(K(z)\), \(K(z)^{-1}\) and \((\mathcal E K)(z)\)
preserve \(S\) when \(z\in S\). By \eqref{eq:recover}, \(A(z)S=S\).
\end{proof}

Starting with a plane \(P\), put
\[
                S_0=P,\qquad S_{j+1}=S_j+\mathcal W_{S_j}.
\]
At the first equality we obtain a parallel leaf. It is the smallest
one through \(x_0\) whose tangent space contains \(P\), since every
such space contains each \(S_j\) by induction. If torsion is parallel,
condition (ii) reduces to \(T(S,S)\subseteq S\), so the final space
is the subalgebra generated by \(P\) for the bracket \(-T\)
(compare Example~\ref{ex:btp}). In particular, a parallel leaf
through \(x_0\) is tangent to \(P\) exactly when
\(\mathcal W_P\subseteq P\).

\vspace{0.3cm}

\section{Potentials with a fixed diagonal}\label{sec:tri}
To restrict the displacements further, we add a potential whose
derivative has a fixed diagonal. It gives a second way to compare
the two paths in Figure~\ref{fig:development}. We first show that
an image of the derivative stays fixed along each geodesic. Comparing
the changes of the potential modulo the two images at the vertex then
constrains the square of the displacement. In Part~\ref{part:hsc}
the potential comes from the Chern curvature (Lemma~\ref{lem:potential}).

\vspace{0.1cm}

\subsection{The image of a column along a geodesic}\label{sec:column}
Let \(\vartheta\) be any of the parallel coframes of
Section~\ref{sec:flat}, real or holomorphic, and let \(F\) take values
in \(\operatorname{Hom}(V,\mathcal S)\) for a vector space \(\mathcal S\). Assume
\[
       L_p(a,b)=\dd F_p(e_a)b,\qquad L_p(a,a)=Q(a,a)
\]
for a fixed symmetric bilinear map \(Q:V\times V\to\mathcal S\).
We call \(F\) a \emph{potential} with diagonal \(Q\).
Denote by \(L_{p,a}\) the column \(L_p(\cdot,a)\).
From Section~\ref{sec:sym} on, \(\mathcal S=S^2V\) and \(Q(a,b)=ab\).

\begin{lemma}\label{lem:edge-comparison}
Join \(p\) to \(q\) by a short geodesic with frame velocity \(u=\ell(p,q)\).
Put \(A=F(q)-F(p)\) and \(M_{pq}=2Q(u,\cdot)-A\). Then
\begin{equation}
       Au=Q(u,u),\qquad
       L_{p,u}=-M_{pq}\,\mathrm d_1\ell(p,q),\qquad
       L_{q,u}=M_{pq}\,\mathrm d_2\ell(p,q).
       \label{eq:edge-comparison}
\end{equation}
In particular \(\im L_{p,u}=\im M_{pq}=\im L_{q,u}\).
\end{lemma}
\begin{proof}
Along this geodesic the derivative of \(Fu\) is \(Q(u,u)\), so
\(Au=Q(u,u)\). Let \(p,q\) move with frame velocities \(a,b\),
respectively, and write \(\delta u\) for the change in \(u\).
Differentiating the identity gives
\(M_{pq}\,\delta u=L_{q,u}b-L_{p,u}a\).
Varying one endpoint at a time gives \eqref{eq:edge-comparison}.
Both endpoint derivatives are invertible by
Lemma~\ref{lem:endpoint-derivative}, so the three images agree.
\end{proof}

Consider two geodesics from \(x_0\) to \(p,q\) with velocities
\(a,b\) in a subspace \(P\). Put \(z=a-b\) and \(\ell(q,p)=z+d\).
To see what this says about \(d\), write
\[
 F(p)-F(q)=2Q(z,\cdot)-M_{x_0p}+M_{x_0q}.
\]
Apply both sides to \(z+d\). By \eqref{eq:edge-comparison} the left
side gives \(Q(z+d,z+d)\). Cancelling the mixed terms gives
\begin{equation}
 Q(d,d)=Q(z,z)-(M_{x_0p}-M_{x_0q})(z+d)\in L_{x_0}(V,P).
 \label{eq:general-triangle}
\end{equation}
Indeed \(Q(z,z)=L_{x_0}(z,z)\) and both images lie in this space.
Even if the diagonal is fixed only modulo \(L_{x_0}(V,P)\), the
inclusion follows by applying the lemma in the quotient.

\vspace{0.1cm}

\subsection{Symmetric products and the transport equation}\label{sec:sym}
From now on the connection is holomorphic. In Part~\ref{part:hsc} it
is the \((1,0)\) part of the Chern connection on a slice, and we write
\(\nabla'\) for it throughout. All spans are complex. In
\(S^2V=\operatorname{Sym}^2 V\) we use \(ab=(a\otimes b+b\otimes a)/2\),
so \(a^2=a\otimes a\). For subspaces \(U,U'\subset V\), \(UU'\)
denotes the span of these products. We abbreviate \(({\mathbb C}u)V\) to \(uV\).

Let \(F\) be a holomorphic potential with values in
\(\operatorname{Hom}(V,S^2V)\) and diagonal \(Q(a,b)=ab\). Thus
\(L(a,b)=\dd F(e_a)b\) satisfies \(L(a,a)=a^2\), and by polarization
\(L(a,b)+L(b,a)=2ab\). Put
\[
 L_x(a)=L(a,x),\qquad I_x=L_x(V).
\]
If \(P=\Span{x,y}\), the image of
\(L\colon V\otimes P\to S^2 V\) is
\(\mathcal L_P=L(V,P)=I_x+I_y\). More generally, \(L(U,P)\)
denotes the span of the values on \(U\times P\).

\begin{lemma}\label{lem:transport}
The derivative of \(L\) satisfies
\begin{equation}
 2(\nabla'_p L)(a,b)=L(T(a,p),b)+L(T(a,b),p)+L(T(p,b),a).
 \label{eq:transport}
\end{equation}
\end{lemma}
\begin{proof}
For fixed \(b\), the one-form \(\mathrm d F(\cdot)b\) is closed.
Evaluating its exterior derivative on \(e_p,e_a\) and using their
bracket gives
\[
   (\nabla'_p L)(a,b)-(\nabla'_a L)(p,b)=-L(T(p,a),b).
\]
Also \((\nabla'_p L)(a,b)\) is alternating in \(a,b\), since
\(L(a,b)+L(b,a)=2ab\) is parallel for constant \(a,b\). These two
conditions determine the derivative. The difference between two
solutions would be symmetric in the first two arguments and
alternating in the last two, hence zero. Substitution verifies
\eqref{eq:transport}.
\end{proof}

\vspace{0.1cm}

\subsection{The triangle identity}\label{sec:third-side}
We write \(m_x(a)=xa\) and \(L_x=L_{x_0,x}\).
Along \(p_t=\exp_{x_0}(tx)\), the two endpoint derivatives of
Section~\ref{sec:one-side} give explicit formulas for the columns.
By \eqref{eq:edge-comparison}, \(M_{x_0p_t}K_x(t)=tL_x\).
Subtracting the formulas for \(t,s\) and using the derivative
at the other endpoint, \(\mathrm d_2\ell(x_0,p_t)=K_x(t)U(t)\), gives
\begin{equation}
 M_{p_sp_t}=L_x\big(\Phi_x(t)-\Phi_x(s)\big),\qquad
 L_{p_t,x}=L_x\Phi_x'(t).
 \label{eq:endpoints}
\end{equation}

The second equation shows directly that \(I_x=L_x(V)\) stays fixed,
even when the column has a kernel.

Fix a basis \(x,y\) of \(P\) and put \(q_s=\exp_{x_0}(sy)\).
We abbreviate \(d_{x,y}(t,s)\) to \(d(t,s)\). Reversing the loop
gives \(d_{y,x}(s,t)=-d_{x,y}(t,s)\).

\begin{triangleidentity}\label{thm:triangle}
The displacement \(d=d(t,s)=sy+\ell(q_s,p_t)-tx\) satisfies
\begin{equation}
 \begin{split}
 d^2={}&L_x\bigl(s(\Phi_x(t)-t\Id)y-\Phi_x(t)d\bigr)\\
       &+L_y\bigl(t(\Phi_y(s)-s\Id)x+\Phi_y(s)d\bigr).
 \end{split}\label{eq:triangle}
\end{equation}
In particular \(d(t,s)^2\in\mathcal L_P\).
\end{triangleidentity}
\begin{proof}
Put \(z=tx-sy\). Substitution of \eqref{eq:endpoints} in
\eqref{eq:general-triangle} gives
\[
 d^2=z^2-\bigl(L_x\Phi_x(t)-L_y\Phi_y(s)\bigr)(z+d).
\]
Expanding \(z^2\) and using \(\Phi_x(t)x=tx\),
\(\Phi_y(s)y=sy\) and \(L_x y+L_y x=2xy\) gives
\eqref{eq:triangle}.
\end{proof}

\begin{corollary}\label{cor:squares-leaf}
Suppose that for a subspace \(S\) at \(x_0\),
\[
                     v^2\in L(V,S)\quad\Longrightarrow\quad v\in S .
\]
Then \(\exp_{x_0}S\) is a parallel leaf.
\end{corollary}
\begin{proof}
For two velocities in \(S\), \eqref{eq:general-triangle} gives
\(d^2\in L(V,S)\). Apply (iv) of Theorem~\ref{thm:leaf-test}.
\end{proof}
For example, when \(S=\ker\xi\) for \(0\ne\xi\in V^*\), it suffices
that \(L(a,b)(\xi,\xi)=\xi(a)\xi(b)\) for all \(a,b\) at \(x_0\), since
the test then reduces to \(\xi(v)^2=0\). For the Chern potential of
Section~\ref{sec:potential} this condition says that
\(\cross(a,b)(\xi,\xi)=0\).

\vspace{0.1cm}

\subsection{Two coefficients of the triangle identity}\label{sec:shrinking}
In dimension two we have \(P=V\) and \(\mathcal L_P=S^2V\)
by polarization. In dimension three the map
\(L\colon V\otimes P\to S^2V\) is between spaces of dimension six,
so if it is injective we again have \(\mathcal L_P=S^2V\).
Whenever \(\mathcal L_P=S^2V\), the inclusion \(d^2\in\mathcal L_P\)
alone imposes no restriction on the direction of \(d\).

We keep track of the vectors in the two columns that give this
square. For the ordered pair \(x,y\) and any vector \(p\) set
\[
 k_p=k_p(x,y)=(\nabla'_p T)(x,y)
        +\tfrac12\big(T(T(p,x),y)+T(x,T(p,y))\big).
\]
For fixed \(p\) this is alternating in \(x,y\). For \(p\in P\) its
second term is \(T(p,T(x,y))/2\). The order of the pair in \(k_y\)
is still \(x,y\).

\begin{lemma}\label{lem:variation}
For any pair \(x,y\) the vector \(w=w_x(t)y\) satisfies
\begin{equation}
  w=\tfrac t2T(x,y)+\tfrac{t^2}{6}k_x+O(t^3),\qquad
  w^2-L\big(\tfrac t2T(x,y)-w,y\big)\in I_x .
 \label{eq:w}
\end{equation}
In particular \(w^2\in\mathcal L_P\).
\end{lemma}
\begin{proof}
The expansion follows by inverting \(\Phi_x(t)/t\) in
\eqref{eq:phi-series}. Now \(d(t,s)=-sw+O(s^2)\) and
\(\Phi_y(s)x=sx+s^2T(x,y)/2+O(s^3)\).
Comparing coefficients of \(s^2\) in \eqref{eq:triangle} modulo
\(I_x\) gives the asserted inclusion.
\end{proof}

Both \(k_x\) and \(k_y\) therefore belong to \(\mathcal W_P\), by
taking the second coefficient in both orders and using alternation.
The next identity holds whether or not \(L\) is injective on
\(V\otimes P\).
\begin{lemma}\label{lem:pure}
For every \(x,y\in V\),
\begin{equation}
                 \tfrac32 T(x,y)^2=L(k_y,x)-L(k_x,y).
                 \label{eq:pure}
\end{equation}
\end{lemma}
\begin{proof}
Since \(d\) vanishes on both axes, \(d/(st)\) extends holomorphically.
By \eqref{eq:w} and \(d_{x,y}(t,s)=-d_{y,x}(s,t)\),
\[
   \frac{d(t,s)}{st}=-\tfrac12 T(x,y)-\frac{t k_x+s k_y}{6}
                           +O((|t|+|s|)^2).
\]
In \eqref{eq:triangle}, compare the coefficients of \(s^2t^2\).
The left side gives \(T(x,y)^2/4\). On the right only \(-tL_xd\) and
\(sL_yd\) contribute, giving \((L_xk_y-L_yk_x)/6\).
\end{proof}

The derivative of torsion enters our argument in a second combination.
Write
\begin{equation}
 J_x y=(\nabla'_xT)(x,y)+2T(x,T(x,y))
       =k_x+\tfrac32 T(x,T(x,y)).
 \label{eq:def-J}
\end{equation}
This quantity compares the two ends of a segment. Indeed, put
\(N_s(t)=(t-s)(\Phi_x(t)-\Phi_x(s))^{-1}\), with the removable
value on the diagonal. Then \(N_0(t)=K_x(t)\), and
\eqref{eq:phi-series} gives
\[
        6\,\partial_s\partial_t N_s(t)\big|_{s=t=0}=J_x.
\]
We will meet \(J\) first on a plane closed under torsion and
again when we vary the origin of a geodesic.

\vspace{0.1cm}

\subsection{Determination by the tensors at the vertex}\label{sec:determination}
When \(L|_{V\otimes P}\) is injective, denote its inverse on
\(\mathcal L_P\) by \(\Gamma\colon\mathcal L_P\to V\otimes P\).
The coefficient maps \(\Gamma_x,\Gamma_y\) depend on the entire
ordered basis \(x,y\) of \(P\). Thus
\[
  \Gamma(G)=\Gamma_x(G)\otimes x+\Gamma_y(G)\otimes y
              \qquad(G\in\mathcal L_P).
\]
Equation~\eqref{eq:w} gives \(\Gamma_y(w^2)=\tfrac t2 T(x,y)-w\), and
Lemma~\ref{lem:pure} gives
\begin{equation}
             \Gamma(T(x,y)^2)=\tfrac23(k_y\otimes x-k_x\otimes y).
             \label{eq:hook}
\end{equation}

Let \(P=\Span{x,y}\) be a plane on which \(L|_{V\otimes P}\) is
injective, and extend the two coefficient maps \(\Gamma_x,\Gamma_y\)
linearly to \(S^2V\).

\begin{lemma}\label{lem:determination}
The vectors \(w=w_x(t)y\) and \(e=d(t,s)/(st)\) satisfy
\begin{equation}
 \begin{aligned}
 w+\Gamma_y(w^2)&=\tfrac t2 T(x,y),\\
 e+s(\Id+w_x(t))\Gamma_x(e^2)&=-w/t .
 \end{aligned}\label{eq:small-solutions}
\end{equation}
For small \(t\), the vector \(w\) is the unique solution of the
first equation near zero. For small \(s,t\), the vector \(e\) is
the unique solution of the second equation near \(-T(x,y)/2\). Thus the
values of \(L\) and \(T\) at \(x_0\) determine \(w_x(t)\) and the
displacement of every sufficiently small triangle with initial
velocities in \(P\).
\end{lemma}
\begin{proof}
The first equation follows from \eqref{eq:w}.
For the second, apply \(\Gamma_x\) to \eqref{eq:triangle},
multiply by \(\Phi_x(t)^{-1}\) and divide by \(st\).

The first equation has a unique small solution with \(w(0)=0\)
by the implicit function theorem. To recover \(w_x(t)\) on all of \(V\), keep \(x\) fixed and
vary \(y\) in a neighborhood in \(V\). Injectivity on
\(V\otimes\Span{x,y}\) persists by openness, and the values of
the linear map \(w_x(t)\) on this neighborhood determine it.
Now \(w/t\) extends holomorphically across zero. The second
equation has derivative \(\Id\) in \(e\) at \(s=t=0\), so it
determines the germ with \(e(0,0)=-T(x,y)/2\). The actual variations
and displacements solve these equations for any extensions of
the coefficient maps. Hence the solutions are independent of
the extensions.
\end{proof}

\begin{theorem}\label{thm:point-data}
Let a holomorphic parallel coframe admit a holomorphic potential \(F\)
with \(L_p(a,b)=\dd F_p(e_a)b\) and \(L_p(a,a)=a^2\).
If \(L\) at \(x_0\) is injective on \(V\otimes P\) for some two-plane
\(P\), then \(T,L\) at \(x_0\) determine the germ of the parallel
coframe in exponential coordinates.
\end{theorem}
\begin{proof}
Choose a basis of \(P\). Injectivity holds on the planes of all
nearby ordered pairs. For each such pair Lemma~\ref{lem:determination}
recovers \(w_x(t)y\). Since \(w_x(t)y=w_{tx}(1)y\), its Taylor
coefficients in \(t\) are polynomials in \(x,y\), linear in \(y\).
Their values on this open set determine them everywhere. Holomorphy
gives all first variations at the vertex. Apply
Theorem~\ref{thm:coframe}.
\end{proof}
In Part~\ref{part:hsc} this germ lives on one holomorphic slice,
while the ambient metric also varies with the barred coordinates.

\begin{corollary}\label{cor:three-leaf}
In the setting of Theorem~\ref{thm:point-data}, suppose that
a three-space \(B\) containing \(P\) satisfies
\[
              T(B,B)\subseteq B,\qquad L(B,B)\subseteq S^2 B
\]
at \(x_0\). Then \(\exp_{x_0} B\) is a parallel leaf. On it the
restricted tensors satisfy the transport equation
\eqref{eq:transport} and the coefficient identity \eqref{eq:pure}.
\end{corollary}
\begin{proof}
The map \(L:B\otimes P\to S^2 B\) is injective and both spaces
have dimension six. It remains an isomorphism for nearby planes
in \(B\). Thus for every nearby ordered pair \(a,b\) in \(B\) the
inverse coefficient \(\Gamma_b\) maps \(S^2 B\) into \(B\).
The equation \(w+\Gamma_b(w^2)=tT(a,b)/2\) has a small solution
in \(B\). Uniqueness in \(V\) identifies it with \(w_a(t)b\).
As in Theorem~\ref{thm:point-data} the Taylor coefficients now give
\(\mathcal W_B\subseteq B\). Theorem~\ref{thm:leaf-test} gives the leaf.

By Lemma~\ref{lem:transport}, \eqref{eq:transport} holds in the
setting of Theorem~\ref{thm:point-data}.
On this leaf the components of \(L(B,B)\) modulo \(S^2B\)
satisfy a homogeneous linear system along every path by
\eqref{eq:transport}, since \(T\) is tangent. They vanish at
\(x_0\), so they vanish throughout the leaf. The restricted tensors
satisfy \eqref{eq:pure} since torsion and its derivatives along
the leaf are tangent.
\end{proof}

\vspace{0.1cm}

\subsection{Level sets when the diagonal vanishes}\label{sec:level}
Lemma~\ref{lem:edge-comparison} also describes the level sets of a
potential whose diagonal vanishes. Suppose that \(Q=0\) in
Section~\ref{sec:column}. The square constraint is then empty, but
the endpoint identities still determine the level sets.
For \(u=\ell(p,q)\) we have \(M_{pq}=F(p)-F(q)\).
Since \(L_p\) is alternating, \eqref{eq:edge-comparison} gives
\[
  F(q)=F(p)\quad\Longleftrightarrow\quad L_{p,u}=0
  \quad\Longleftrightarrow\quad u\in\ker\mathrm dF_p .
\]
Thus each level set near \(p\) is \(\exp_p(\ker\mathrm dF_p)\).
Applying this at each of its points shows that it is totally
geodesic, even if the ranks at nearby points vary.

\begin{example}\label{ex:level}
On a slice of a Hermitian metric with \(H\equiv0\), the construction
of Lemma~\ref{lem:potential} without the factor \(1/c\) gives a
potential with vanishing diagonal, so its level sets are totally
geodesic. A single component of this unscaled potential can serve
the same purpose even when \(H\not\equiv0\). Near the origin in
\({\mathbb C}^3\) take
\[
 g=e^{|z_3|^2}\operatorname{diag}
       \big((1+|z_2|^2)^2,(1-|z_1|^2)^2,1\big).
\]
Here \(H(\partial_1)=0\) and \(H(\partial_3)=-e^{-|z_3|^2}\).
Let \(G\) be the \(\bar1\bar2\) component of the unscaled potential.
For a diagonal metric
\(R_{i\bar j k\bar k}=-g_{k\bar k}\partial_i\partial_{\bar j}
\log g_{k\bar k}\), with no sum over \(k\). Hence on each slice
\[
 \mathrm dG(X)b=e^{|z_3|^2}\big(X^1(e_b)^2-X^2(e_b)^1\big),
\]
where superscripts are coordinate components and the barred
coordinates are held fixed. Thus \(\mathrm dG(e_a)a=0\) and the
kernel of \(\mathrm dG\) is the third coordinate line. The curves
on the slice with \(z_1,z_2\) fixed are totally geodesic.
\end{example}

\vspace{0.3cm}

\section{Torsion in dimension three}\label{sec:leaves}

The coefficient identity \eqref{eq:pure} remains useful even when
every square belongs to \(\mathcal L_P\). We show how it controls
the derivative \(J\) of \eqref{eq:def-J} in dimensions two and three.
We will apply the results both to an entire slice and to the
leaves of Corollary~\ref{cor:three-leaf}.

Throughout this section \(V\) is the space of parallel vectors of a
holomorphic flat connection on a manifold of dimension two or three.
We write \(D=\nabla'\) for the connection and \(C(a,b)=L(a,b)-ab\).
We assume only the bracket formula for the parallel fields, that
\(L\colon V\times V\to S^2V\) varies holomorphically with
\(L(a,a)=a^2\), and that \eqref{eq:transport} and \eqref{eq:pure}
hold. By Lemmas~\ref{lem:transport} and~\ref{lem:pure}, these
hypotheses hold for every potential with diagonal \(Q(a,b)=ab\).

\begin{theorem}\label{thm:three}
Let \(\dim V=3\). If at one point some \(P=\Span{x,y}\) satisfies
\[
        T(x,y)\notin P,\qquad L\colon V\otimes P\longrightarrow S^2V
                           \quad\text{is an isomorphism},
\]
then \(J=0\) in a neighborhood of that point.
\end{theorem}

We first show that on a surface either \(J=0\) at the point under
consideration or a column of \(L\) has a kernel. In dimension three
the planes closed under torsion form a conic. We show that they give
surfaces, apply the surface calculation, and exclude the exceptional
columns along a pencil of planes. The last step uses a first-order
variation when the conic is a double line.

\vspace{0.1cm}

\subsection{Planes closed under torsion}\label{sec:closed}
We call \(P=\Span{x,y}\) \emph{closed at the point} if \(T(x,y)\in P\).
This condition concerns a single value of torsion. For an arbitrary
flat connection it need not give a leaf.

\begin{lemma}\label{lem:closed}
If \(P=\Span{x,y}\) is closed at a point, then at that point
\begin{equation}
               L(J_x y,y)+L(J_y x,x)=0. \label{eq:preimages}
\end{equation}
\end{lemma}
\begin{proof}
Write \(T(x,y)=\lambda y+\mu x\). Then
\(T_x T(x,y)=\lambda T(x,y)\) and \(T_y T(x,y)=-\mu T(x,y)\).
By \eqref{eq:def-J},
\[
  J_x y=k_x+\tfrac32\lambda T(x,y),\qquad
  J_y x=-k_y+\tfrac32\mu T(x,y).
\]
Thus \eqref{eq:pure} and \(L(T(x,y),T(x,y))=T(x,y)^2\) give
\eqref{eq:preimages}.
\end{proof}
This calculation is polynomial. It applies modulo \(\epsilon^2\)
to a plane closed to first order, a fact we will use in
Section~\ref{sec:double}.

\vspace{0.1cm}

\subsection{The two alternatives on a surface}\label{sec:leaf-surface}
Let \(\dim V=2\). Write \(T(x,y)=\alpha(x)y-\alpha(y)x\). There is a unique
endomorphism \(A\) of trace one for which
\[
 L(x,y)=xy+(Ax)y-(Ay)x .
\]
Indeed, the map \(A\mapsto ((x,y)\mapsto (Ax)y-(Ay)x)\) has scalar
kernel and three-dimensional target. Put \(q=\dd\alpha\). This form
measures the part of the derivative that the symmetric identity alone
might leave undetermined.

\begin{lemma}\label{lem:surface}
Let \(\dim V=2\). Then
\begin{equation}
 D_p A=p\otimes\alpha-\alpha(p)A,\qquad
 (D_p\alpha)(a)=-2\alpha(p)\alpha(a)+q(p,Aa).                     \label{eq:surface}
\end{equation}
At every point where \(q=0\) we have \(J=0\). On the open set where
\(q\ne0\) we have \(A^2=A\) and \(\alpha A=\alpha\), and the line
\(I=\ker A\) satisfies
\begin{equation}
 L(i,v)=i(v-Av)\in S^2 I,\qquad
              L(i,z)=0\qquad (i\in I,\ v\in V,\ z\in\im A).                    \label{eq:leaf-projection}
\end{equation}
\end{lemma}
\begin{proof}
For the first formula in \eqref{eq:surface}, substitution in
\eqref{eq:transport} determines \(D_p A\) modulo scalars, and its
trace is zero. For the second set
\(\beta=D\alpha+\alpha\otimes\alpha/2\). Then
\(k_p=\beta(p,x)y-\beta(p,y)x\) and
\(\beta(x,y)-\beta(y,x)=q(x,y)\) since \(\alpha(T)=0\).
The coefficient of \(y^2\) in \eqref{eq:pure} gives
\[
      \tfrac32\alpha(x)^2=-\beta(x,x)+q(x,Ax).
\]
This determines the symmetric part. The alternating difference is
correct since \(q(p,Aa)-q(a,Ap)=(\tr A)q(p,a)\).

At any point where \(q=0\) we obtain
\(D\alpha=-2\alpha\otimes\alpha\). Since
\(T(x,T(x,y))=\alpha(x)T(x,y)\), this gives \(J=0\).

\smallskip\noindent\emph{A nonzero skew derivative forces a projection.}
On \(q\ne0\) write \(Dq=\rho\otimes q\). Then \(\rho=\dd\log(q/\Omega)\)
for a parallel area form \(\Omega\), so \(\dd\rho=0\).
For parallel \(p,r,a\), set \(\alpha_p=\alpha(p)\). Differentiate
\eqref{eq:surface} to obtain
\[
 D_pD_r\alpha(a)=-2(D_p\alpha)(r)\alpha(a)-2\alpha_r(D_p\alpha)(a)
   +(\rho(p)-\alpha_p)q(r,Aa)+q(r,p)\alpha(a).
\]
Subtract the reversed order and the derivative along the bracket
\(-\alpha_p r+\alpha_r p\). With \(\mu=\rho+2\alpha\) this gives
\[
 0=-4q(p,r)\alpha(a)+\mu(p)q(r,Aa)-\mu(r)q(p,Aa)
   =-q(p,r)\big(4\alpha(a)+\mu(Aa)\big).
\]
The second equality holds since \(\mu\wedge q=0\) in dimension two.
Thus \(\mu A=-4\alpha\). If \(A\) is invertible, then
\(\rho=-4\alpha A^{-1}-2\alpha\), while the trace of \(A^{-1}DA\) gives
\(\dd\log\det A=\alpha A^{-1}-2\alpha\). Eliminating \(\alpha A^{-1}\),
\[
 \rho=-4\dd\log\det A-10\alpha .
\]
Taking \(\dd\) now gives \(10q=0\). Hence \(\det A=0\) on \(q\ne0\), and
\(A^2=A\) since \(\tr A=1\). As the adjugate of \(A\) is \(\Id-A\),
differentiating \(\det A=0\) by \eqref{eq:surface} gives
\(0=\tr\big((\Id-A)D_pA\big)=\alpha(p)-\alpha(Ap)\), that is,
\(\alpha A=\alpha\). Finally
\eqref{eq:leaf-projection} holds since \(v-Av\in\ker A\) for every
\(v\) and \(Az=z\) for \(z\in\im A\).
\end{proof}

The same rank-one projection has two uses. It gives a line \(I\)
with \(L(I,V)\subseteq S^2 I\), which will be excluded on the
ambient surface in Lemma~\ref{lem:conformal}. On a surface inside
a three-dimensional manifold we will use the other conclusion: for
each nonzero \(z\in\im A\), the column \(L_z\) has a kernel.

\vspace{0.1cm}

\subsection{The conic of closed planes}\label{sec:leaf-det}
Assume the hypotheses of Theorem~\ref{thm:three}. Fix a parallel
volume form. In parallel bases set
\[
        Q(x,y)=\vol(x,y,T(x,y)),\qquad f(x,y)=\det[L_x,L_y].
\]
Here \([L_x,L_y]\) sends \((a,b)\) to \(L(a,x)+L(b,y)\).
Both polynomials are nonzero at the given pair and stay so on
a neighborhood. We work on this neighborhood of base points.

The normal covector \(u=\vol(x,y,\cdot)\) identifies \(\Lambda^2 V\)
with \(V^*\). Since \(T(x,y)\) depends linearly on \(x\wedge y\),
\(Q=u(T(x,y))\) is a quadratic form in \(u\). Its zero set in
\(\mathbb P(V^*)\) is the conic of planes closed under torsion. A
change of basis of \(P\) multiplies \(Q\) by the square of its
determinant and \(f\) by the cube.

\begin{lemma}\label{lem:closed-leaf}
On this neighborhood, for all parallel \(x,y\),
\begin{equation}
              D_x(f^3Q)=-5(\tr T_x) f^3Q .\label{eq:law}
\end{equation}
Every plane that is closed at a point of the neighborhood is the
tangent space of a parallel surface through that point, and the
torsion is tangent to this surface at all of its points.
\end{lemma}
\begin{proof}
To pass from a closed plane at one point to a parallel leaf, we use
condition (ii) of Theorem~\ref{thm:leaf-test}, which requires closure
along the rays of the plane. The product \(f^3Q\) has a particularly
simple derivative along such a ray.

\smallskip\noindent\emph{The derivative along a ray.}
Along a geodesic with velocity \(x\) keep \(x,y\) parallel. Use a
prime for differentiation. Since \(L_x'=-L_x T_x\), the image
\(I_x\) is fixed. Project to the quotient by \(I_x\), writing
\(\pi\) for the projection and \(G=\pi L_y\).
Evaluate \eqref{eq:transport} on the second column and use
\eqref{eq:pure} to obtain
\[
 2G'T(x,y)=-GT_xT(x,y)+\pi(T(x,y)^2)
           =-GT_xT(x,y)-\tfrac23 G k_x .
\]
Here \(G'\) differentiates the map, leaving its argument fixed.
Since \(k_x=(D_xT)(x,y)+T_xT(x,y)/2\), we have
\begin{equation}
            3G'T(x,y)+G J_x y=0 .\label{eq:column}
\end{equation}
So far the calculation works in all dimensions.

In dimension three, take a pair with \(f\ne0\) and choose a
parallel \(z\) with \(\vol(x,y,z)=1\). The vectors
\(Gx=2\pi(xy)\) and \(Gy=\pi(y^2)\) are fixed and independent.
Modulo their span only one coordinate remains. In this coordinate
write \(Ga=h\vol(x,y,a)\).
To compute the last component of \(T_xT(x,y)\), expand \(T(x,y)\)
in \(x,y,z\). Its last coefficient is \(Q\), and \(T_x x=0\),
\(T_x y=T(x,y)\), so
\[
       \vol(x,y,T_xT(x,y))=Q\,\tr T_x .
\]
Equation~\eqref{eq:column} becomes
\[
             3h'Q+h(Q'+2Q\tr T_x)=0 .
\]
The determinant \(f\) is \(h\) times the determinant of
\(L_x\colon V\to I_x\), up to a constant factor. The latter has
logarithmic derivative \(-\tr T_x\). Consequently \eqref{eq:law}
holds where \(f\ne0\). The identity extends to all \(x,y\) by
polynomiality.

\smallskip\noindent\emph{The roots along a ray.}
Fix a general \(x\). As a binary form in \(y\bmod{\mathbb C}x\), \(f^3Q\)
changes by a nonzero scalar independent of \(y\). Up to scale it
has only finitely many quadratic factors. The factor \(Q\) varies
continuously, so its projective class stays fixed, with multiplicities.

Hence if \(P\) is closed and \(x\in P\), we have
\(T_{\exp_{x_0}(tx)}(x,P)\subseteq P\) for small \(t\). Initially this holds
for general \(x\) on general closed planes of each component. Indeed
each component of the conic meets the projective line of planes
through any fixed direction. The pairs \((x,P)\) with \(x\in P\)
over that component form the total space of a vector bundle over
an irreducible curve. They therefore have a dense subset with \(x\)
general in \(V\). The Taylor coefficients in \(t\) of the tangency
condition extend to all pairs by continuity.

Condition (ii) of Theorem~\ref{thm:leaf-test} now gives a parallel
surface through every closed plane. Torsion is tangent to this
surface at all of its points.
\end{proof}

\vspace{0.1cm}

\subsection{The derivative on a closed plane}\label{sec:leaf-pencil}
The only possible obstruction from the surface calculation
is a column with a kernel. There are too few such columns to account
for a smooth conic. A line component requires one further argument.

\begin{lemma}\label{lem:pencil}
Assume the hypotheses of Theorem~\ref{thm:three}, and let \(\Omega\)
be an open subset of the neighborhood of Lemma~\ref{lem:closed-leaf}
on which the quadratic form defining the conic of closed planes has
constant rank. Then \(J_xy=0\) at every point of \(\Omega\) whenever
\(x,y\) span a plane closed at that point.
\end{lemma}
\begin{proof}
All arguments are local. The components of the conic are a smooth
conic, two lines, or a double line. Locally the lines can be
chosen holomorphically, by factoring the constant-rank quadratic form.

\smallskip\noindent\emph{If the derivative does not vanish.}
Suppose \(J_x y\ne0\) for some basis of a closed plane \(P\). This
persists on an open set of pairs consisting of a nearby base point
and a plane on the same component. Work away from the crossing of
two components. On the leaf of \(P\) given by
Lemma~\ref{lem:closed-leaf}, both \(J_x y\) and \(J_y x\)
belong to \(P\), since the torsion is tangent and \(P\) is parallel.
By \eqref{eq:preimages}, \(L\) has a kernel on \(P\otimes P\).
It is the identity on \(S^2P\), and the alternating summand has
dimension one. Hence \(L(P,P)\subseteq S^2P\) locally on this leaf.

We may apply Lemma~\ref{lem:surface} there. If \(q=0\) at our point,
\eqref{eq:surface} gives \(J_x y=0\). Thus \(q\ne0\), and
\eqref{eq:leaf-projection} gives a line \({\mathbb C}e=\im A\subset P\) for which
\(L_e\) has a nonzero kernel.

At a general base point only finitely many \([e]\) have a noninjective
column \(L_e\).
Otherwise their algebraic locus would meet every projective line,
contradicting injectivity on \(V\otimes P'\) for general \(P'\).
An open part of our component therefore lies in a finite union of
pencils of planes. By irreducibility the component is itself one
pencil, consisting of all planes through some \({\mathbb C}e\).

This holds at nearby base points as well, so choose a holomorphic
generator \(e\) of the line of this pencil. Nonvanishing for some
basis is an open polynomial condition on the plane, hence dense on
the component. Only finitely many members can contain a second
singular direction. Thus \(\im A={\mathbb C}e\) for general members. Along
a general leaf we follow the same component locally by continuity.

\smallskip\noindent\emph{A pencil cannot carry the skew derivative.}
On its planes \eqref{eq:leaf-projection} and \(\alpha A=\alpha\) give
\[
 L(v,e)=\eta(v)e^2,\qquad T(e,v)=\sigma(v-\eta(v)e),\qquad
 D_v e=\sigma v+\gamma(v)e .
\]
Indeed the first formula defines \(\eta\), with \(\eta(e)=1\),
and \(Av=\eta(v)e\) on each general plane. Since \(T_e\) preserves
every line modulo \(e\), we have \(\sigma=\alpha(e)=\tr(T_e)/2\) and
\(\alpha=\sigma\eta\) on these planes. Differentiate \(Ae=e\) along a leaf
using \eqref{eq:surface} for the last formula. The three identities
extend to all \(v\) by linearity. Work where \(\sigma\ne0\). If \(\sigma\)
vanished on the neighborhood, \(\alpha\) would vanish along the
corresponding leaves, contrary to \(q\ne0\).

For \(v,w\in V_0=\ker\eta\), differentiate \(L(w,e)=\eta(w)e^2\)
along \(v\) with \(w\) held parallel. Modulo \({\mathbb C}e^2\), we obtain
\[
 0\equiv(D_v L)(w,e)+L(w,D_v e)\equiv -\sigma wv+\sigma L(w,v)=\sigma C(w,v)
\]
by \eqref{eq:transport}. Thus \(C(V_0,V_0)\subseteq {\mathbb C}e^2\) and
\(C(V,V)\subseteq eV\).
Differentiating \(C(v,w)\in {\mathbb C}e^2\) with \(v,w\) extended in \(V_0\)
gives \((D_v C)(v,w)\in eV\). By \eqref{eq:transport} this is
\(L(T(v,w),v)\), so \(T(V_0,V_0)\subseteq {\mathbb C}e\).

Commuting the derivatives of \(e\) along \(v,w\in V_0\) gives, modulo \(e\),
\[
   0\equiv(v\sigma-\sigma\gamma(v))w-(w\sigma-\sigma\gamma(w))v+\sigma T(v,w).
\]
The last term vanishes modulo \(e\). Since \(\dim V_0=2\),
\(v\sigma=\sigma\gamma(v)\). But on the plane of \(e,v\),
\(q(v,e)=(D_v\alpha)(e)=v\sigma-\sigma\gamma(v)=0\), a contradiction.

Thus \(J_x y=0\) on each component away from the crossing of two
components. A plane at the crossing is a limit of planes on either
component, every basis of it is a limit of bases of those planes, and
\(J_xy\) is polynomial in \(x,y\). Hence \(J_xy=0\) there as well.
\end{proof}

\vspace{0.1cm}

\subsection{The reduced conic and the double line}\label{sec:double}
\begin{proof}[Proof of Theorem~\ref{thm:three}]
Work on an open set \(\Omega\) as in Lemma~\ref{lem:pencil}.
If the conic is reduced, a general \(x\) belongs to two distinct closed
planes. Lemma~\ref{lem:pencil} shows that \(J_x\) vanishes on both,
hence on \(V\). This gives \(J=0\) by polynomiality. We now treat the
case of a double line.

Use the parallel volume to write \(u=\vol(x,y,\cdot)\). The quadratic
\(Q\) in \(u\) is now \(u(e)^2\), with \(e\ne0\) chosen locally.
Subtracting \((x,y)\mapsto\vol(e,x,y)e\) from \(T\) kills this
quadratic. The difference takes every pair into its span, hence
is vectorial. Thus
\[
 T(x,y)=z+\omega(x,y)e,\qquad z=\tau(x)y-\tau(y)x,\qquad
 \omega=\iota_e\vol,\qquad D_p e=\rho p+\lambda(p)e .
\]
For the last formula, all planes through \(e\) are leaves by
Lemma~\ref{lem:closed-leaf}, so their constant velocity spaces
contain \(e\) along the leaf. Hence \(D_p e\in\Span{p,e}\), giving
the formula by linearity.

\smallskip\noindent\emph{The derivative transverse to a closed plane.}
Put \(\sigma=\tau(e)\). Since \(J_xe=0\) by Lemma~\ref{lem:pencil},
substituting the preceding formulas gives \(\beta(x,x)e-\beta(x,e)x=0\),
with \(\beta=D\tau+2\tau\otimes\tau\). Thus \(\beta=b\omega\). Using
the identity \(T_xT(x,y)=\tau(x)T(x,y)+\omega(x,y)T(x,e)\) gives
\begin{align}
 J_x y&=\omega(x,y)(m x+\nu(x)e),&
            m&=\rho-b-2\sigma,\quad \nu=2\lambda+4\tau .                 \label{eq:J}\\
 \dd\tau&=(2b+\sigma)\omega,&
 \dd\rho&=\rho(\lambda-\tau),\qquad \dd\lambda=-\rho\omega .         \label{eq:d}
\end{align}
Indeed \((D_p\omega)(x,y)=\rho\vol(p,x,y)+\lambda(p)\omega(x,y)\).
The first exterior derivative includes the term \(\tau(T)\). For
the other two, flatness on \(e\) gives
\[
 (\dd\rho+\rho\tau-\rho\lambda)\wedge\Id+(\dd\lambda+\rho\omega)e=0.
\]
Projection modulo \(e\) forces the first coefficient to vanish, since
\(\dim V/{\mathbb C}e=2\). In \eqref{eq:cyclic} the two cyclic sums before
the minus sign are \((2b+4\rho+2\lambda(e))\vol\,e\) and
\(2\sigma\vol\,e\). Thus \(2m+\nu(e)=-2\chi\) for \(\chi=\rho+2b+\sigma\).

\smallskip\noindent\emph{A first-order variation of the closed plane.}
Work modulo \(\epsilon^2\). For \(x\) independent of \(e\) and
\(v=e+\epsilon y\) we have \(Q(x,v)=\vol(x,v,e)^2=0\) to this
order. Thus \(T(x,v)\in\Span{x,v}\) modulo \(\epsilon^2\), and
\eqref{eq:preimages} gives
\[
                    L(J_x v,v)+L(J_v x,x)=0 .
\]
Insert \eqref{eq:J} and take the coefficient of \(\epsilon\).
After cancelling \(\omega(x,y)\) for general \(x,y\), we get
\[
     mL(x,e)+\nu(x)e^2-(m+\nu(e))L(e,x)=0 ,
     \qquad -2\chi C(e,x)=\nu(x)e^2-\nu(e)ex .
\]
If \(\chi=0\), then \(\nu=0\) and \(m=0\), giving \(J=0\).
On an open set where \(J\ne0\), we therefore have \(\chi\ne0\).
By \eqref{eq:d},
\[
            0=\dd^2\rho=\rho(\dd\lambda-\dd\tau)=-\rho\chi\omega .
\]
Hence \(\rho=0\). The line \({\mathbb C}e\) is parallel and
\(C(e,y)\in\Span{e^2,ey}\). Differentiate along a parallel \(y\).
This gives \(0\equiv(D_yL)(e,y)=L(T(e,y),y)\equiv\sigma y^2\)
modulo \(eV\), so \(\sigma=0\).
Now differentiate along \(x\) with \(x,y,e\) independent. Modulo
\(\Span{e^2,ey}\), \eqref{eq:transport} gives
\[
  0\equiv 2(D_x L)(e,y)
  =-\tau(x)L(e,y)-\tau(y)L(e,x)+L(T(x,y),e)
  \equiv -2\tau(y)ex .
\]
Thus \(\tau=0\), so \(b=0\), contrary to \(\chi\ne0\). This proves
\(J=0\) in the double line case as well.

To include the points where the rank of the conic drops, take a
connected neighborhood of the original point on which
\(f(x,y)Q(x,y)\ne0\) for the original pair. The quadratic form
defining the conic has holomorphic coefficients, so its rank is
maximal on an open dense subset, where we have shown that \(J=0\).
Hence \(J=0\) on the whole neighborhood by continuity.
\end{proof}

\vspace{0.5cm}

\part{Constant Chern holomorphic sectional curvature}\label{part:hsc}

\vspace{0.3cm}

\section{The Chern connection on a holomorphic slice}\label{sec:chern}
We return to a Hermitian metric with \(H=c\). We use the curvature
equation twice in this section. Its symbol gives real analyticity,
so the flat connection of Part~\ref{part:flat} is available on
a slice. Its polarization gives a potential whose derivative has
prescribed diagonal, so the results of Sections~\ref{sec:tri}
and~\ref{sec:leaves} apply on each slice.

\vspace{0.1cm}

\subsection{Curvature and torsion}\label{sec:curvature}
We use our conventions in \cite[\S2]{WZ}. Let
\(\nabla=\nabla'+\nabla''\) be the Chern connection, decomposed
into types \((1,0)\) and \((0,1)\). We use the full torsion
\(T(X,Y)=\nabla_XY-\nabla_YX-[X,Y]\) and curvature
\(R(X,Y)=[\nabla_X,\nabla_Y]-\nabla_{[X,Y]}\). Write \(\langle\, ,\,\rangle\) for the
complex bilinear extension of \(g\) and
\((x,y)=\langle x,\bar y\rangle\) for the Hermitian product, linear
in \(x\). In a unitary frame \(e_1,\ldots,e_n\),
\[
 T(e_i,e_k)=\sum_j T^j_{ik}e_j,\qquad
 R_{i\bar j k\bar\ell}=\langle R(e_i,\bar e_j)e_k,\bar e_\ell\rangle.
\]
In holomorphic coordinates let \(\theta_i\) denote the connection
matrix in direction \(\partial_i\), acting on columns. Our signs
and normalization are
\[
 R_{i\bar j}=-\partial_{\bar j}\theta_i,\qquad
 T^k_{ij}=(\theta_i)^k_j-(\theta_j)^k_i .
\]

Put \(V=T^{1,0}_{x_0}M\), and let \(T(U,Z)\), \(\mathcal T=T(V,V)\),
\(T_x=T(x,\cdot)\) and the products in \(S^2V\) be as in
Part~\ref{part:flat}. Write \(\rad T=\{x:T_x=0\}\).
Thus \(\rank T=\dim\mathcal T\), while \(\rank T_x=\dim T_xV\).

Decompose \(R_{i\bar j k\bar\ell}\) according to its symmetries in
\(i,k\) and \(j,\ell\). Polarization of \(H=c\) gives the component
symmetric in both pairs. The two components symmetric in just one
pair are conjugate to each other. After raising indices with \(g\),
let \(\cross\colon\Lambda^2 V\to S^2 V\) be twice the component
alternating in \(i,k\) and symmetric in \(j,\ell\). Write
\(-\kappa/2\) for the component alternating in both pairs. Then
\begin{equation}
 \begin{split}
 R_{i\bar j k\bar\ell}
 &=\tfrac c2(\delta_{ij}\delta_{k\ell}+\delta_{i\ell}\delta_{kj})
 +\tfrac12\bigl(\cross_{ik}^{\ell j}
       +\overline{\cross_{j\ell}^{ki}}-\kappa_{\ell j,ik}\bigr),\\
 (\nabla''_{\bar e_j}T)^\ell_{ik}
 &=-\cross_{ik}^{\ell j}+\kappa_{\ell j,ik}.
 \end{split}\label{eq:curv}
\end{equation}
For the second line, subtract the two orders of \(i,k\) in the
first line and use the coordinate formulas above. Pairing both
output indices with the same covector \(\xi\in V^*\) eliminates
\(\kappa\). If \(g^{-1}\xi\) denotes the barred vector corresponding
to \(\xi\) under \(g\), we obtain
\[
  \cross(a,b)(\xi,\xi)
       =-\xi\bigl((\nabla''_{g^{-1}\xi}T)(a,b)\bigr).
\]

\vspace{0.1cm}

\subsection{A parallel frame on a complexified slice}\label{sec:analytic}
To hold the conjugate coordinates fixed we first show that the
metric is real analytic in holomorphic coordinates. This argument
works for any constant \(c\), including zero. See also
\cite[Proposition~2.4]{QT}.

The second-order term of \(R_{i\bar j k\bar\ell}\) is
\(-\partial_{\bar j}\partial_i g_{k\bar\ell}\). In real components
of the Hermitian matrix \(g\), the polarized equation thus has the
form
\[
                   A(D)g+\mathcal N(g,Dg)=0
\]
with \(A(D)\) a homogeneous constant-coefficient operator of order
two and \(\mathcal N\) real analytic for positive definite \(g\). At a nonzero real covector with
\((1,0)\) part \(\xi\), evaluate the symbol on a Hermitian variation
\(b\) and then on \(z,\bar z,z,\bar z\). Up to a nonzero factor
we obtain \(|\xi(z)|^2 b(z,\bar z)\). If this vanishes for every
\(z\), continuity and polarization give \(b=0\). Thus the symbol
\(\sigma\) of \(A(D)\) is injective. Applying the formal adjoint
\(A(D)^*\) gives a fourth-order system with positive definite
principal symbol \(\sigma^*\sigma\). The remaining terms have order
at most three. Morrey's interior analyticity theorem for elliptic
systems \cite[\S6.7, Theorem~6.7.6]{Morrey} now applies.

We may therefore let the coordinates and their conjugates vary
independently in a product of two small balls with coordinates
\((z,\zeta)\). The original manifold is the real diagonal
\(\zeta=\bar z\). Shrink the balls so that the metric matrix
remains invertible. On each slice \(\zeta=\mathrm{const}\)
the Chern connection is flat because its
curvature has type \((1,1)\). Pairing with the fixed barred coordinate
fields identifies the holomorphic tangent spaces on the slice with
\(V\) by parallel translation.

The coframe \(\vartheta\), the parallel fields \(e_a\), and the
exponential on the slice will have the meaning of
Section~\ref{sec:development}. In particular, these geodesics
are taken with the barred coordinates fixed.
On the slice the flat connection is \(\nabla'\), so the results of
Part~\ref{part:flat} apply there. In particular \eqref{eq:cyclic}
holds with \(\nabla'\). Because of its derivative terms, the
pointwise operation \([a,b]_c=T(a,b)\) of \cite[(10)]{WZ} need not
satisfy Jacobi. The subscript \(c\) here refers to the Chern connection.

\vspace{0.1cm}

\subsection{The case of parallel torsion}
We give a class of metrics for which torsion at the vertex already
determines the displacement of every small triangle. We will then see how curvature
can give a related conclusion when torsion varies.

\begin{example}[Bismut-parallel torsion]\label{ex:btp}
Let \(g\) be a real analytic metric with Bismut-parallel torsion (BTP), with no assumption on
\(H\). Then \([a,b]_c\) is a Lie bracket \cite[Theorem~4.1]{Ni}.
We can compute the displacement from the group law.

Indeed, the Bismut connection \(\nabla^b\) satisfies
\(\nabla^b T=0\) by \cite[Lemma~1]{WZ}.
On \(T^{1,0}M\) the two connections differ in a holomorphic direction
\(a\) by \(\nabla^b_a-\nabla'_a=-T(a,\cdot)\). Jacobi makes
\(T(a,\cdot)\) a derivation of the torsion bracket. Thus
\(\nabla'T=0\), and the bracket of the parallel fields has
constant coefficients on the slice. Their dual coframe satisfies
the Maurer--Cartan equation for the Lie bracket \(-T\). Locally
the fields are therefore left invariant on the corresponding group.

With \(x_0\) as identity, the third side satisfies
\(\exp(sy)\exp(\ell(q_s,p_t))=\exp(tx)\). The
Baker--Campbell--Hausdorff formula gives
\[
 \ell(q_s,p_t)=\log\bigl(\exp(-sy)\exp(tx)\bigr)
 =tx-sy-\tfrac12 st\,T(x,y)+O\bigl(|st|(|s|+|t|)\bigr).
\]
Thus the torsion at \(x_0\) determines all the small displacements.
Since torsion is constant in this frame, integrating it over a
triangle gives a vector in \(\mathcal T\). Consequently
\[
             [P,P]_c=T(P,P)\subseteq\mathcal W_P
                   \subseteq\mathcal T=[V,V]_c .
\]
\end{example}

For \(\epsilon=1\) in Example~\ref{ex:fourth}, the space \(\mathcal W_P\)
contains \(e_4\) although the torsion image at the origin is \(\mathcal T={\mathbb C}e_3\).

\vspace{0.1cm}

\subsection{A potential with prescribed diagonal}\label{sec:potential}
Assume henceforth \(c\ne0\) unless stated otherwise.
Symmetrize the two barred indices in \eqref{eq:curv} and divide
by \(c\). Denote the resulting map by \(L\). Thus
\begin{equation}
 L(a,b)=ab+\frac{\cross(a,b)}{2c},
 \label{eq:potential}
\end{equation}
and \(L(a,a)=a^2\) since \(\cross\) is alternating. We use the
notation \(L_x\), \(I_x\) and \(\mathcal L_P\) of Section~\ref{sec:sym}.

\begin{lemma}\label{lem:potential}
On the slice there is a holomorphic map
\(F\) into \(\operatorname{Hom}(V,S^2V)\) with
\(\mathrm d F(e_a)b=L(a,b)\). In particular \(L\) satisfies the
transport equation \eqref{eq:transport}.
\end{lemma}
\begin{proof}
Let \(\bar\theta_{\bar j}\) be the matrix of the conjugate connection
in direction \(\partial_{\bar j}\). At a point \(p\) of the slice put
\[
 (F(p)b)_{\bar j\bar\ell}
 =-\frac{1}{2c}\big\langle e_b,\,
       \bar\theta_{\bar j}\partial_{\bar\ell}+\bar\theta_{\bar\ell}\partial_{\bar j}\big\rangle .
\]
Pairing with barred vectors identifies these symmetric components
with an element of \(S^2V\). The fields \(e_b\) and \(\partial_{\bar j}\)
are parallel in holomorphic directions. Metric compatibility gives
\[
 \big\langle e_b,(\partial_{e_a}\bar\theta_{\bar j})
      \partial_{\bar\ell}\big\rangle=-R_{a\bar j b\bar\ell}.
\]
Thus \(\mathrm d F(e_a)b\) is \(1/c\) times the symmetrization
of \(R_{a\bar j b\bar\ell}\) in \(j,\ell\). By \eqref{eq:curv}
this is \(L(a,b)\). Lemma~\ref{lem:transport} gives the transport
equation.
\end{proof}

For comparison, the curvature tensors denoted by \(P\) and \(E\)
in \cite[(2.16) and Proposition~2.2]{QT} are \(\cross/(2c)\)
and \(L\), respectively.

\vspace{0.3cm}

\section{Proof of the Main Theorem}\label{sec:outline}

We now prove the \mainthm. The results of
Part~\ref{part:flat} apply to a single holomorphic slice. We first
state three facts about the ambient Hermitian metric, then use
Theorem~\ref{thm:three} to reduce the problem to two
comparisons of triangles.

\vspace{0.1cm}

\subsection{The standing assumption}\label{sec:standing}
Since \(T=0\) is equivalent to \(\mathrm d\omega=0\) for the
fundamental form \(\omega\), the theorem asserts that \(T\) vanishes.
In dimension one this holds by degree. In dimension two the torsion
is always of the form \(T(x,y)=\alpha(x)y-\alpha(y)x\).
We exclude nonzero torsion of this form in
Lemma~\ref{lem:conformal}, using the surface calculation of
Lemma~\ref{lem:surface}. We now assume
\begin{itemize}[leftmargin=3.2em]
\item[\standing] \(M\) is compact and connected, \(n\ge3\), the Chern
holomorphic sectional curvature is a constant \(c\ne0\), and
\(T\ne0\) on a nonempty open subset of \(M\).
\end{itemize}
Base points then range over a small complexification of a
coordinate ball in this open subset, constructed as in
Section~\ref{sec:analytic}.

\vspace{0.1cm}

\subsection{General points}\label{sec:general}
Here and below, \emph{general} for algebraic parameters means on a
nonempty Zariski open set. In particular the \(k\)-planes in \(V\)
are parametrized by the Grassmannian \(\Gr(k,V)\). General base
points lie outside a proper analytic subset. At such a point,
general directions, pairs and planes lie in nonempty Zariski open
sets.

We will use that a nonzero polynomial in \(x,y\) stays nonzero
as a polynomial on the bases of a general plane. Indeed, substitute
a varying basis in a Grassmannian chart and take coefficients in
the change of basis. The same observation applies when the coefficients
depend holomorphically on the base point.

\vspace{0.1cm}

\subsection{Three facts about the ambient metric}\label{sec:metric}
Recall that \(J_x y=(\nabla'_xT)(x,y)+2T(x,T(x,y))\).
Under \standing\ we use the following facts at general base points.
\begin{enumerate}[label=\textup{(\roman*)},leftmargin=2em]
\item No nonzero proper \(I\subset V\) satisfies \(L(I,V)\subset S^2I\)
(Proposition~\ref{prop:compact}).
\item For general \(P\), \(L\) is injective on \(V\otimes P\)
(Proposition~\ref{prop:inject}).
\item For general \(x,y\), \(J_x y\ne0\)
(Proposition~\ref{prop:repeated}).
\end{enumerate}

In Appendix~\ref{sec:compact} we use compactness to prove (i).
We apply (i) in Appendix~\ref{sec:inject} to prove (ii).
The proof of (iii) in Appendix~\ref{sec:repeated} is local.

These facts pass from the real diagonal to the complexification
by the identity theorem. For (i) we use the local defining equations
of Appendix~\ref{sec:compact}. For (ii) we use minors of \(L\), and
for (iii) the coefficients of \(J\).

We will also use \(T(x,y)\notin P=\Span{x,y}\) for a general pair.
Otherwise the torsion would be vectorial on an open set, and
Lemma~\ref{lem:conformal} would force it to vanish.

\vspace{0.1cm}

\subsection{The obstruction on a three-dimensional leaf}\label{sec:test}
For a general pair, a three-space containing \(P\) and closed
under torsion equals \(P+T(P,P)\). We show that this space
is not also preserved by \(L\).

\begin{lemma}\label{lem:three-test}
Assume \standing. At a general point and for a general two-plane
\(P\), there is no three-space \(B\supset P\) with
\[
              T(B,B)\subset B,\qquad L(B,B)\subset S^2B .
\]
\end{lemma}
\begin{proof}
Choose a basis \(x,y\) with \(J_x y\ne0\) and \(T(x,y)\notin P\).
If \(B\) existed, (ii) and Corollary~\ref{cor:three-leaf} would
give a parallel leaf through \(x_0\) with tangent space \(B\).
On it the map \(L:B\otimes P\to S^2 B\) at \(x_0\) is an
isomorphism, and \eqref{eq:transport} and \eqref{eq:pure} hold.
Theorem~\ref{thm:three}, applied to the leaf, gives \(J_x y=0\) there. Both this derivative and the iterated
torsion agree with their ambient values, contrary to the choice of
the pair.
\end{proof}

In dimension three \(B=V\) satisfies both inclusions automatically.
Thus \standing\ implies \(n\ge4\). In higher dimension we will apply
the same argument in Section~\ref{sec:shift} after moving a vertex.

\vspace{0.1cm}

\subsection{Two ways to vary the triangle}\label{sec:statements}
For a general two-plane \(P\), consider \(\mathcal W_P\) from
Section~\ref{sec:variations} and the Zariski closure of the projective
directions of its generating curves,
\[
 Y_P=\overline{\{[w_x(t)y]:(x,y)\text{ an ordered basis of }P,\ t\text{ small}\}}^{\,\mathrm{Zar}} .
\]
Here we projectivize only nonzero vectors and take the union of
the curve germs at zero. Keeping the vertex and \(P\) fixed, we
first let the two velocities vary in \(P\).

\begin{proposition}\label{prop:moving}
Assume \standing. At a general base point and for a general
two-plane \(P\),
\[
      Y_P=\mathbb P(\mathcal W_P),\qquad \dim \mathcal W_P=3,\qquad S^2\mathcal W_P\subset\mathcal L_P .
\]
The span \(\mathcal W_P\) depends holomorphically on the base point and
rationally on \(P\) on a dense open set.
\end{proposition}

The span in this proposition has dimension three.
Since \(T(P,P)={\mathbb C}T(x,y)\subseteq\mathcal W_P\) and \(T(x,y)\notin P\),
the dimension of \(P+\mathcal W_P\) detects whether
\(P\subseteq\mathcal W_P\):
\[
 \dim(P+\mathcal W_P)=3
   \quad\Longleftrightarrow\quad
 \mathcal W_P=P+T(P,P)
   \quad\Longleftrightarrow\quad
 P\subseteq\mathcal W_P .
\]

Move the vertex along one side while keeping the opposite side.
If both spaces of first variations contained their initial planes,
the two spaces would coincide. Section~\ref{sec:vertex} shows how
this would give a three-space preserved by \(T\) and \(L\), contrary
to Lemma~\ref{lem:three-test}.

\begin{proposition}\label{prop:fixed-span}
Assume \standing. At a general base point and for general \(P\),
\[
                             P\not\subset \mathcal W_P .
\]
\end{proposition}

Return to the original vertex and vary \(P\). The intersections
found by moving the vertex describe the lines traced by the first
variations. For fixed \(x\) these lines have a common point \([Ex]\)
as \(y\) varies. In Section~\ref{sec:lines} we show that we can take
\(E\) linear and that \(\mathcal W_P=\Span{T(x,y),Ex,Ey}\).
The curvature equations put all three generators in \(P+{\mathbb C}a\)
for a single \(a\) independent of \(P\). Since \(\mathcal W_P\)
has dimension three, it equals \(P+{\mathbb C}a\).

\begin{proposition}\label{prop:plane-recovered}
Assume \standing. At a general base point there is \(0\ne a\in V\)
such that \(\mathcal W_P=P+{\mathbb C}a\) for general \(P\).
\end{proposition}

\begin{proof}[Proof of the Main Theorem]
For \(n=1\) the assertion is immediate, and for \(n=2\) it follows
from Lemma~\ref{lem:conformal}. Otherwise, if \(T\ne0\) somewhere,
\standing\ holds. Lemma~\ref{lem:three-test} forces \(n\ge4\).
At a general base point and for a general plane
\(P\), Proposition~\ref{prop:plane-recovered} gives
\(P\subset \mathcal W_P\), contrary to Proposition~\ref{prop:fixed-span}.
Hence \(T=0\) and \(g\) is K\"ahler.
\end{proof}

\vspace{0.3cm}

\section{The projective plane of first variations}\label{sec:surface}

Fix a two-plane \(P\subset V\). For every basis \(x,y\) of \(P\)
the curve \(w_x(t)y\) starts at zero with tangent \(T(x,y)/2\).
Thus the first coefficient gives the same line \(T(P,P)\) when
\(T(x,y)\ne0\). To count the directions of the entire curves as the
basis varies, we prove Proposition~\ref{prop:moving} by comparing two
subsets of \(\mathbb P(V)\). The first, \(Y_P\), is the Zariski closure of the
directions of the first variations. The second consists of all
directions allowed by the curvature. For a general \(P\), this
second set contains at most one irreducible surface, and that surface
is a projective plane. To show that the variations themselves give a
surface, we find, for each general first velocity \(x\), a point
common to the projective closures of the curves obtained by varying
the second velocity.

\vspace{0.1cm}

\subsection{The constraint on squares}\label{sec:projection}
Put
\[
 Z_P=\{[u]\in\mathbb P(V):u^2\in\mathcal L_P\},\qquad
 \mathcal L_P=L(V,P).
\]
The Veronese embedding \([u]\mapsto[u^2]\) identifies \(Z_P\)
with the intersection of its image and \(\mathbb P(\mathcal L_P)\).
Divide \(d(t,s)^2\in\mathcal L_P\) by \(s^2\) and let \(s\to0\).
We obtain \((w_x(t)y)^2\in\mathcal L_P\), hence
\[
                       Y_P\subseteq Z_P .
\]
If \(Y_P\) is nonempty, it is irreducible. The space of ordered
bases is connected and the germ \(w_x(t)y\) depends holomorphically
on the basis. If a product of two homogeneous polynomials vanishes
on this family, the identity theorem forces one factor to vanish
on the whole family.

The upper bound on \(\dim Z_P\) uses only the identity \(L(a,a)=a^2\)
for a bilinear map \(L:V\times V\to S^2V\). In dimension two,
\(\mathbb P(V)\) itself is a line. For \(n\ge3\) take a general
complement \(Q\) of \(P\) and consider
\[
      \mathcal L_P\longrightarrow S^2V/S^2Q .
\]
The source has dimension at most \(2n\) and the target has dimension
\(2n-1\). If this projection is onto, its kernel contains at most
one line of squares. Thus \(Z_P\) meets the general codimension-two
subspace \(\mathbb P(Q)\) in at most one point.

To prove surjectivity we first replace \(P\) by a single line
\({\mathbb C}z\). After choosing a Hermitian product, we seek \(z\) for which projecting \(L(V,z)\) along
\(S^2(z^\perp)\) gives all of \(zV\). We can then repeat the argument
on \(z^\perp\).

\vspace{0.1cm}

\subsection{A determinant average and the projection lemma}\label{sec:determinant}
Take the Hermitian product on \(V\) linear in the first slot
and use the induced product on \(S^2V\subset V\otimes V\).
In an orthonormal basis put
\[
 \mathcal P_i(z)=\tfrac12(z^2,L(e_i,z)),\qquad
 \mathsf M_{ij}(z)=\partial_{z_j}\mathcal P_i(z)
\]
with \(\bar z\) held fixed. Then
\begin{equation}
               (\mathsf M(z)^*a)_j=(L(a,z),e_jz).
               \label{eq:gram-L}
\end{equation}
Thus invertibility of \(\mathsf M(z)\) tests whether \(L(V,z)\)
projects onto \(zV\) along \(S^2(z^\perp)\). It will suffice to show that the average
of the determinant is nonzero. Its exact value enters the
characteristic number in Appendix~\ref{sec:compact}.

\begin{lemma}\label{lem:gaussian}
For a standard complex Gaussian \(z\) of density
\(\pi^{-n}e^{-|z|^2}\),
\[
                \mathbb E\det \mathsf M(z)=2^{1-n}\frac{(2n-1)!}{(n-1)!}.
\]
\end{lemma}
\begin{proof}
Interpolate linearly from \(L(a,b)=ab\) to the given map and
denote differentiation in the real parameter by a dot.
Since \(L(z,z)=z^2\) throughout,
\[
        \bar z^{\,T}\mathcal P=|z|^4/2,\qquad
        \bar z^{\,T}\mathsf M=|z|^2\bar z^{\,T}.
\]
Integration by parts against the Gaussian gives
\[
 \frac{d}{dt}\mathbb E\det \mathsf M
 =\mathbb E\sum_{i,j}\operatorname{adj}(\mathsf M)_{ji}\partial_{z_j}\dot{\mathcal P}_i
 =\mathbb E\big(\bar z^{\,T}\operatorname{adj}(\mathsf M)\dot{\mathcal P}\big)=0 .
\]
Indeed, in \(\sum_j\partial_{z_j}\operatorname{adj}(\mathsf M)_{ji}\)
the terms cancel in pairs by alternation of columns and equality
of mixed partials. For the last equality multiply the row identity
for \(\mathsf M\) on the right by its adjugate and use
\(\bar z^{\,T}\dot{\mathcal P}=0\).
At the symmetric product \(\mathsf M=(|z|^2\Id+z\bar z^{\,T})/2\).
Its determinant is \(2^{1-n}|z|^{2n}\), and radial integration
gives \(\mathbb E|z|^{2n}=(2n-1)!/(n-1)!\).
\end{proof}

\begin{lemma}\label{lem:projection}
For a general \(k\)-plane \(P\) and a general complement \(Q\) of
\(P\), the projection \(\mathcal L_P\to S^2V/S^2Q\) is onto.
Consequently,
\begin{equation}
          \dim(\mathcal L_P\cap S^2Q)\le\binom{k}{2}.
          \label{eq:projection}
\end{equation}
\end{lemma}
\begin{proof}
By Lemma~\ref{lem:gaussian}, \(\mathsf M(z)\) is invertible for some
\(z\ne0\). With \(Q_1=z^\perp\), equation~\eqref{eq:gram-L}
gives
\[
                    S^2V=L(V,z)\oplus S^2Q_1 .
\]
Indeed \(S^2Q_1\) is orthogonal to \(zV\), and both \(zV\) and
\(L(V,z)\) have dimension \(n\). Project \(L|_{Q_1\otimes Q_1}\)
onto \(S^2Q_1\) along \(L(V,z)\). The projected map still takes
\((a,a)\) to \(a^2\), so we can repeat the construction on \(Q_1\).

After \(k\) steps the chosen lines span a \(k\)-plane \(P\) with
complement \(Q_k\), and \(\mathcal L_P+S^2Q_k=S^2V\).
Indeed each projected value differs from the original by a sum
of values of \(L\) with second argument on the preceding lines.
Surjectivity is the nonvanishing of some maximal minor of the
combined columns. In a chart for splittings we expand this
minor as a polynomial in the complement coordinates. At least
one coefficient is nonzero for general \(P\), so the minor is
nonzero for general \(Q\) over each such \(P\).
Since \(\dim\mathcal L_P\le kn\) and the quotient has dimension
\(kn-\binom{k}{2}\), we obtain \eqref{eq:projection}.
\end{proof}

\vspace{0.1cm}

\subsection{Squares for one velocity}
When \(P={\mathbb C}x\), we have \(\mathcal L_P=I_x\) and the quotient
has dimension \(n\). Thus for general \(x\) the map \(L_x\) is
injective.

\begin{lemma}\label{lem:finite}
For general \(x\), there are at most \(n\) directions
\([u]\in\mathbb P(V)\) with \(u^2\in I_x\).
\end{lemma}
\begin{proof}
Choose a complement \(Q\) as in Lemma~\ref{lem:projection}.
For any \(m\)-dimensional subspace \(U\subset V\), the projection
\[
              I_x\cap S^2U\longrightarrow S^2U/S^2(U\cap Q)
\]
is injective since \(I_x\cap S^2Q=0\). Its target has dimension
at most \(m\), since \(Q\) is a hyperplane.

Now let \(U\) be the span of the vectors whose squares lie in
\(I_x\), and choose a basis \(u_1,\dots,u_m\) from these vectors.
Their \(m\) squares are independent, so they span \(I_x\cap S^2U\).
If \(u^2\) lies in this span, all its mixed coefficients in
the chosen basis vanish. Hence a nonzero \(u\) is proportional
to one of the \(u_i\).
\end{proof}

In particular we can follow any such direction along the geodesic.
Along a geodesic of general initial velocity \(x\), any continuous
choice of such a direction is constant in the parallel frame,
since \(I_x\) stays fixed by Lemma~\ref{lem:edge-comparison}.
For a fixed representative \(u\) let \(L_{p_t,x}a(t)=u^2\).
Differentiating and using \eqref{eq:transport} and injectivity gives
\begin{equation}
                \dot a=T|_{p_t}(x,a).
                \label{eq:square-transport}
\end{equation}

\vspace{0.1cm}

\subsection{Squares for a two-plane}\label{sec:equality}
Let \(n\ge3\) and return to a general two-plane \(P\). By \eqref{eq:projection}
a general \(\mathbb P(Q)\) of codimension two meets \(Z_P\) in
at most one point. We use this bound twice, first to identify
any surface in \(Z_P\) and then to determine which products \(uz\)
can lie in \(\mathcal L_P\) for a general point \([u]\) of that surface.

\begin{lemma}\label{lem:plane}
For general \(P\), every irreducible closed subvariety of \(Z_P\)
of dimension at least two is a projective plane \(\mathbb P(U)\)
with \(\dim U=3\). There is at most one such plane. If it exists,
then \(L\colon V\otimes P\to\mathcal L_P\) is injective and for
general \(u\in U\),
\begin{equation}
                  \mathcal L_P\cap uV=uU .
                  \label{eq:tangent}
\end{equation}
\end{lemma}
\begin{proof}
Suppose first that an irreducible component has dimension
greater than two. Then it meets a general \(\mathbb P(Q)\) in
positive dimension, which is impossible. Suppose next that an
irreducible surface in \(Z_P\) is not a plane. We can choose two
smooth points of the surface such that each lies outside the embedded tangent plane at the
other. Indeed, no tangent plane contains the surface, so both
conditions hold for a general pair.

We claim that some projective subspace of codimension two meets
the surface transversely at both points. Quotient \(V\) by the
span of representatives of the two points. Each tangent space
to the affine cone has two-dimensional image in the quotient,
by our choice of the points. A general complement to one image
also complements the other. Its inverse image in \(V\) gives the
required projective subspace. Both intersections persist under
small perturbations, contradicting the bound for general \(Q\),
since a nonempty Zariski open set of complements is dense in
the ordinary topology. Two distinct planes in \(Z_P\) would
likewise give distinct intersections for general \(Q\).

Now suppose \(\mathbb P(U)\subset Z_P\). Polarization gives
\(S^2U\subset\mathcal L_P\). For general \(Q\) we have
\(U\cap Q={\mathbb C}u\) and \(U+Q=V\). Since \(u^2\) belongs to the
kernel of the projection, \eqref{eq:projection} gives
\(\mathcal L_P\cap S^2Q={\mathbb C}u^2\). By surjectivity we get
\(\dim\mathcal L_P=(2n-1)+1=2n\), which proves injectivity of \(L\)
on \(V\otimes P\).

If \(uz\in\mathcal L_P\), choose \(b\in U\) with \(z-b\in Q\).
Then \(u(z-b)\in\mathcal L_P\cap S^2Q={\mathbb C}u^2\), so \(z\in U\).
The reverse inclusion in \eqref{eq:tangent} follows from
\(S^2U\subset\mathcal L_P\). As \(Q\) varies, the lines \(U\cap Q\)
are dense in \(\mathbb P(U)\). Since equality in \eqref{eq:tangent}
is an open rank condition, it holds for general \(u\in U\).
\end{proof}

We can detect the plane by linear algebra. It exists exactly
when \(\mathcal L_P\cap S^2Q\) is generated by a rank-one tensor
for general \(Q\). In one direction the proof gives the generator
\(u^2\). Conversely, a rank-one generator gives a point of \(Z_P\)
in \(\mathbb P(Q)\) for general \(Q\). The incidence variety of pairs
\(([u],Q)\) with \([u]\in Z_P\) and \(u\in Q\) therefore dominates
\(\Gr(n-2,V)\). Since containing a fixed line imposes two conditions
on \(Q\), we have \(\dim Z_P\ge2\). The lemma gives the plane.
Three general choices of \(Q\) thus recover \(U\) as the span
of the three lines \({\mathbb C}u\).

\vspace{0.1cm}

\subsection{Varying a basis of the initial plane}\label{sec:first-side}
We now assume \standing. By Lemma~\ref{lem:three-test}, \(n\ge4\).
Lemma~\ref{lem:plane} reduces Proposition~\ref{prop:moving} to
showing that \(Y_P\) has dimension at least two for general data.
For this lower bound we study the variations themselves.

Fix an ordered basis \(x,y\) of \(P\) and normalize its area form
by \(\varepsilon(x,y)=1\). We can describe \(\mathcal W_P\)
as the span of the values of a single holomorphic map \(\Psi_{x,y}\)
on \(P\) near zero. For \(p,z\in P\) it satisfies
\[
     2w_p(1)z=\varepsilon(p,z)\Psi_{x,y}(p),\qquad
     \Psi_{x,y}(tp)=T(x,y)+\tfrac t3 k_p+O(t^2).
\]
In particular \(\Psi_{x,y}(0)=T(x,y)\). A change of basis multiplies
the entire map by the determinant of the change, so its projective
directions depend only on \(P\).

To see this, write \(p=ax+by\). The columns \(U=2w_p(1)x\) and
\(V'=2w_p(1)y\) satisfy \(aU+bV'=0\) since \(w_p(1)p=0\).
At \(b=0\) the column \(U\) vanishes. Holomorphic divisibility
by \(b\) gives \(U=-b\Psi_{x,y}\) and then \(V'=a\Psi_{x,y}\).
The expansion follows from \(w_{tp}(1)=w_p(t)\), \eqref{eq:w}
and alternation in the basis arguments. In the coordinates \(a,b\)
the Taylor coefficients of \(\Psi_{x,y}\) are polynomial in \(x,y\).

For general \(P\), all our projective curves start at
\([T(x,y)]\). The ray \(tp\) in \(P\) gives tangent direction
\(k_p\bmod T(P,P)\) whenever this class is nonzero. We will
prove that a general ray gives a nonzero tangent and that these
curves cannot all have the same image germ. To distinguish them
we use a second point on the closure of a general curve.

\vspace{0.1cm}

\subsection{A common direction for fixed first velocity}\label{sec:common}

Keep \(x\) fixed and let the second velocity vary in \(V\), so that
the initial plane varies too. We call \([u]\) a \emph{common direction}
for \(x\) if \(u^2\in I_x\) and \([u]\) belongs to the Zariski closure
of \([w_x(t)z]\) for general \(z\in V\). By Lemma~\ref{lem:finite}
there are only finitely many candidates for general \(x\).

\begin{lemma}\label{lem:endpoint}
For a general base point and general \(x,y\), the closure of
\([w_x(t)y]\) contains a common direction for \(x\).
\end{lemma}

The point in this lemma may lie outside the small arc parametrized
by \(t\). We find it by passing to the projective closure of the
entire matrix of first variations. This lets us compare different
second velocities at the \emph{same} point of the closure.

\vspace{0.1cm}

\subsection{The variation matrix at infinity}\label{sec:endpoint-proof}
Write \(t=r^2\) to give time and the square of a variation the same
degree in \eqref{eq:w}. For a general vertex \(x_0\) and velocity
\(x\), let \(C\) be the Zariski closure of the germ
\[
 [1:r:w_x(r^2)]\ \in\ \mathbb P({\mathbb C}\oplus{\mathbb C}\oplus\operatorname{End}V).
\]
This is an irreducible algebraic curve. Indeed, by (ii) of
Section~\ref{sec:metric} we can choose a basis of vectors \(b\)
such that \(L\) is injective on \(V\otimes\Span{x,b}\) for every
basis vector. Each column \(w=w_x(r^2)b\) then satisfies
\[
           w+\Gamma_b(w^2)=r^2 T(x,b)/2
\]
by \eqref{eq:small-solutions}. The Jacobian with respect to the
columns at zero is the identity. Thus the equations define a smooth
curve near zero and the germ is open in the unique component there.

Use coordinates \([\alpha:R:B]\) on the projective space. At a
point with \(\alpha=R=0\) the terms of \eqref{eq:w} linear in
\(w\) and in \(t\) disappear. The square remaining there will
determine the common direction.

\begin{lemma}\label{lem:growth}
For general \(x_0,x,y\) there is a point \([0:0:\Theta]\) on \(C\),
and every such point satisfies \(\Theta y\ne0\).
\end{lemma}

\begin{proof}[Proof of Lemma~\ref{lem:endpoint} from Lemma~\ref{lem:growth}]
For every \(z\in V\), homogenizing \eqref{eq:w} on \(C\) gives
\[
 (Bz)^2-L\big(R^2 T(x,z)/2-\alpha Bz,z\big)\in I_x .
\]
At \([0:0:\Theta]\) this implies \((\Theta z)^2\in I_x\) for
all \(z\). By Lemma~\ref{lem:finite}, \(\im\Theta\) is a line
\({\mathbb C}u\). For each \(z\notin\ker\Theta\), the projection
\([\alpha:R:B]\mapsto[Bz]\) is defined at that point.
Thus \([u]\) lies in the closure of \([w_x(t)z]\), in particular
for the prescribed \(y\).
\end{proof}

\begin{proof}[Proof of Lemma~\ref{lem:growth}]
Avoiding the locus \(\alpha=R=0\) would impose a bound on the
growth of \(w_x(r^2)\) along the algebraic curve. Comparing this
bound at two origins of the same geodesic will contradict the
nonvanishing of \(J_x\) in (iii) of Section~\ref{sec:metric}.
We first justify that the bound, if it holds for general data,
can be used at both origins.

\smallskip\noindent\emph{The dependence on the initial data.}
For a linear form \(\rho(R,B)\), consider the condition that
\(\rho\) be nonzero at every point of \(C\) with \(\alpha=0\).
We test the two forms
\[
       R,\qquad R+\lambda(By),\qquad \lambda\in V^* .
\]
Both have derivative one on the germ at \(r=0\). For the first
form the condition says that \(C\) misses \(\alpha=R=0\).
The second will show that the column \(By\) is nonzero at every
point in this locus for general data.

For each coordinate \(g\) of \((R,B)\) let \(F(X,Z)\) be the
irreducible equation of the plane curve traced by \((\rho,g)\)
on the affine germ. Write \(d=\deg F\). The test is that the
coefficient of \(Z^d\) be nonzero for every \(g\).
Indeed if \(\rho\) is nonzero everywhere at infinity, the projection
\([\alpha:\rho:g]\) is defined on all of \(C\). Its image is closed
and misses \([0:0:1]\). Conversely, at a point at infinity where
\(\rho=0\), some \(g\) is nonzero, so the corresponding plane curve
contains \([0:0:1]\).

This test holds or fails for general data in the sense of
Section~\ref{sec:general}. To see this, form the Taylor columns of
\(\rho^i g^j\), \(i+j\le m\), on the germ. Their entries are holomorphic
in the base point and polynomial in \(x,y,\lambda\), by the geodesic
equations. Dependence is the vanishing of all full column minors.
For some \(m\) these minors vanish identically. Indeed the closed
dependence sets cover an open set of data since every such germ
lies on a plane curve. By Baire's theorem one has interior, and
the identity theorem applies. Take the first such \(m\). A nonzero
minor in degree \(m-1\) gives \(d=m\) for general data. In degree
\(d\) there is just one relation up to scale, since every relation
is divisible by \(F\). Thus a maximal minor recovers its coefficients
up to scale, giving the asserted test.

For fixed \(C\) the second form passes the test for general \(y,\lambda\).
Each of the finitely many points at infinity excludes just one
equation \(R+\lambda(By)=0\), which cannot hold identically
since \((R,B)\ne0\). Thus the test passes for jointly general
data, as failure on an open set would give failure for general
\(y,\lambda\) at some fixed \(C\). In particular, for general
\(x_0,x,y\), no point \([0:0:\Theta]\) can have \(\Theta y=0\).

\smallskip\noindent\emph{The growth bound at two origins.}
Suppose the first form \(R\) were also nonzero everywhere at
infinity for general \(x_0,x\). On the affine curve we would have
\[
                    \|B\|\le c_0(1+|r|).
\]
Otherwise a sequence with \(\|B\|/(1+|r|)\to\infty\)
has a subsequence converging projectively to a point
\([0:0:\Theta]\). This estimate holds with its own constant
at each nearby origin \(p_s\), since the same open conditions
persist for small \(s\).

The relevant matrix is the inverse of a divided difference,
\[
  N_s(t)=\left(\frac{\Phi(t)-\Phi(s)}{t-s}\right)^{-1},
   \qquad \Phi=\Phi_x .
\]
At \(t=s\) we take \(N_s(s)=\Phi'(s)^{-1}\).
By \eqref{eq:side-velocity} we have
\[
   N_0(t)=K_x(t),\qquad -\mathrm d_1\ell(p_s,p_t)=N_s(t)\Phi'(s).
\]
Thus \(N_0(t)-\Id\) and \(N_s(t)\Phi'(s)-\Id\) are the variation
matrices with origins \(x_0\) and \(p_s\), respectively.
We will show that \(N_s(t)-N_0(t)\) is independent of \(t\).

Fix \(s\) small. On the joint germ of \(t,r,r',N_0,N_s\), with
\(r^2=t\) and \((r')^2=t-s\), we have
\[
       (t-s)(N_s-N_0)=N_s\big(\Phi(s)N_0-s\Id\big).
\]
Indeed, multiply the defining identity for \(N_s\) on the right
by \(N_0\) and use \(\Phi(t)N_0=t\Id\).
Take the affine Zariski closure of the joint germ near a small
\(t\ne0,s\). Both matrices are algebraic over \({\mathbb C}(t)\), so
this closure is an irreducible curve. The displayed identity holds
on it, as do the two growth bounds since the two projections
belong to the corresponding affine curves.

In particular both \(N_s,N_0\) are bounded for bounded \(t\).
For large \(|t|\) they are \(O(|t|^{1/2})\) since \(\Phi'(s)\)
is fixed and invertible. The product on the right is therefore
\(O(|t|)\), and \(N_s-N_0\) is again bounded. Each entry of
the difference is constant. Indeed, close the graph of an entry
in the product of the projective completion with \(\mathbb P^1\).
The affine graph is dense there in the ordinary topology, so
boundedness excludes infinity in the second factor. The projective
image is therefore a point.

\smallskip\noindent\emph{The mixed derivative.}
Since \(N_s(0)=N_0(s)\), evaluating the difference at zero gives
\[
                   N_s(t)=N_0(t)+N_0(s)-\Id .
\]
This identity for all small \(s,t\) forces the mixed derivative
at the origin to vanish. To compute it directly set \(A=T_x\)
and \(A'=(\nabla'_xT)(x,\cdot)\) at \(x_0\).
Expanding \(\Phi\) by its differential equation gives
\[
 \frac{\Phi(t)-\Phi(s)}{t-s}
 =\Id-\tfrac12(t+s)A+\tfrac16(t^2+ts+s^2)(A^2-A')
      +O((|s|+|t|)^3).
\]
In the inverse the coefficient of \(st\) is
\[
  \left.\partial_s\partial_tN_s(t)\right|_{s=t=0}
  =\tfrac12 A^2-\tfrac16(A^2-A')
  =\tfrac16 J_x\ne0 .
\]
This contradiction proves the lemma.
\end{proof}

\vspace{0.1cm}

\subsection{The tangent at the torsion direction}

We return to a general plane \(P=\Span{x,y}\). To show that the
direction of \(w_x(t)y\) varies, we separate the common direction
for \(x\) from the initial direction \([T(x,y)]\).
By Lemma~\ref{lem:finite} the former belongs to a finite set.
The following rank argument lets us vary the latter.

\begin{lemma}\label{lem:torsion-rank-two}
If \(r=\max_x\rank T_x\), then at each \(x\) of maximal rank
we have \(T(V,\ker T_x)\subset T_x V\) and
\(\dim\im T\le r+\binom r2\).
\end{lemma}
\begin{proof}
Put \(T_x\) in rank normal form. In \(T_x+tT_z\), every minor
of size \(r+1\) bordering the identity block vanishes. Its linear
term gives the corresponding entry of the block from \(\ker T_x\)
to \(V/T_xV\). Hence \(T\) modulo \(T_xV\) factors through
\(\Lambda^2(V/\ker T_x)\).
\end{proof}

\begin{lemma}\label{lem:tangent}
At a general point, for general \(x,y\),
\[
 \rank T_x\ge2,\qquad T(x,y)\wedge k_x\ne0,\qquad T(x,y)\notin P .
\]
\end{lemma}
\begin{proof}
First observe that if \(k_x\in T(P,P)\), then by \eqref{eq:hook}
\[
       \Gamma_y(T(x,y)^2)=-2k_x/3\in T(P,P).
\]
Thus \(w\mapsto w+\Gamma_y(w^2)\) preserves the line \(T(P,P)\).
Its derivative at zero is the identity. By uniqueness of the small
solution in Lemma~\ref{lem:determination}, the solution on the
line is also the solution in \(V\). Hence \(w_x(t)y\in T(P,P)\)
for all small \(t\). In particular a common direction different
from \([T(x,y)]\) already forces \(T(x,y)\wedge k_x\ne0\).

\smallskip\noindent\emph{Excluding rank one.}
Suppose \(\rank T_x\le1\) for general \(x\) on an open set of
base points. Then \(\mathcal T=\im T\) is a line by
Lemma~\ref{lem:torsion-rank-two} and \standing. For general \(x\)
we have \(S^2\mathcal T\not\subset I_x\), since \(I_x\cap I_{x'}=0\) for
a general pair \(x,x'\) by (ii) of Section~\ref{sec:metric}.
Thus the common direction in Lemma~\ref{lem:endpoint} differs from
\([T(x,y)]\) and \(T(x,y)\wedge k_x\ne0\).

We show next that the curvature identities force the opposite
conclusion. The rank condition passes to the real diagonal and
back to its complexification by minors. On the diagonal choose a
local generator \(v\) of \(\mathcal T\) and write \(T=\psi\otimes v\).
Let \(q:V\to V/\mathcal T\) be the quotient and set
\(Ap=q(\nabla'_p v)\). By \eqref{eq:curv} and \eqref{eq:potential},
\[
             (S^2q)L(a,b)=(qa)(qb)+\psi(a,b)B
\]
for some \(B\in S^2(V/\mathcal T)\), since the term differentiating \(\psi\)
has a factor \(v\). For \(p=x,y\) we have \(qk_p=\psi(x,y)Ap\).
Projecting \eqref{eq:pure} and cancelling \(\psi(x,y)\) gives
\[
                  (Ay)(qx)-(Ax)(qy)\in {\mathbb C}B .
\]
If \(Ax\notin {\mathbb C}qx\), project once more, modulo \(qx\), and vary
\(y\). Multiplication by the image of \(Ax\) is injective, so the
left side spans a space of dimension at least \(n-2\ge2\), a
contradiction. Hence \(A\) vanishes on \(\mathcal T\) and the induced
endomorphism of \(V/\mathcal T\) preserves every line. Write \(A=\gamma q\).
Modulo \(\mathcal T\), equation~\eqref{eq:cyclic} now reads
\[
              \gamma\sum_{\mathrm{cyc}}\psi(x,y)qp=0 .
\]
Choose \(\psi(x,y)\ne0\) and \(qp\) outside the span of \(qx,qy\).
This gives \(\gamma=0\), hence \(k_x\in \mathcal T=T(P,P)\) for general
data, a contradiction.

\smallskip\noindent\emph{The general tangent.}
We have \(\rank T_x\ge2\). For fixed general \(x\), the direction
\([T(x,y)]\) therefore avoids the finitely many square directions
in \(I_x\) for general \(y\). Lemma~\ref{lem:endpoint} and the
first paragraph give \(T(x,y)\wedge k_x\ne0\).
Finally, if \(T(x,y)\in P\), the diagonal identity gives
\(\Gamma(T(x,y)^2)=T(x,y)\otimes T(x,y)\). Its coefficient at
\(y\) would make \(k_x\) proportional to \(T(x,y)\).
\end{proof}

\vspace{0.1cm}

\subsection{The directions of the first variations form a surface}\label{sec:moving-proof}
We have a family of nonconstant curves through \([T(x,y)]\) on
a general \(P\). Suppose they traced the same curve. As we vary
the first velocity in \(P\), Lemma~\ref{lem:endpoint} would then
give infinitely many points on that curve whose squares have
decomposable inverse under \(L\). The proof below follows the two
factors of this inverse. The second recovers the first velocity.
The first will force the entire torsion image \(\mathcal T\) to have
dimension two.

\begin{lemma}\label{lem:curve}
For general data the map \(p\mapsto[\Psi_{x,y}(p)]\) has rank two
somewhere arbitrarily close to zero.
\end{lemma}
\begin{proof}
A nonzero Taylor coefficient of
\(\Psi_{x,y}\wedge\partial_1\Psi_{x,y}\wedge\partial_2\Psi_{x,y}\)
for one choice suffices, by the polynomial dependence in
Section~\ref{sec:first-side} and holomorphic dependence on the
vertex. Suppose all these coefficients vanish. The projective
rank is then at most one, and equals one at zero by
Lemma~\ref{lem:tangent}. The constant rank theorem makes the
local image a smooth curve germ. Each general ray gives the same
germ since its derivative is nonzero. By
Section~\ref{sec:endpoint-proof} the variation matrix on such
a ray traces an algebraic curve. Consequently \(Y_P\) is an
irreducible algebraic curve.

\smallskip\noindent\emph{The two factors of the inverse.}
Fix a general \(P\). For a general basis \(x,y\) the curve contains
a common direction \([u]\) for \(x\), with
\(\Gamma(u^2)=a\otimes x\). Distinct first directions give distinct
points since \(I_x\cap I_{x'}=0\) for independent \(x,x'\in P\).
The rank-one condition on \(\Gamma(u^2)\) therefore holds on a
dense subset of the curve and hence everywhere. Write
\[
               \Gamma(u^2)=a(u)\otimes p(u)
               \qquad ([u]\in Y_P),
\]
where the lines of both factors are determined.

Along \(w=w_x(t)y\) we have
\(\Gamma_y(w^2)=tT(x,y)/2-w\). This is generically nonzero by
Lemma~\ref{lem:tangent} and \eqref{eq:w}, so it represents the
first factor. Passing to the closure gives
\[
            a(u)\wedge u\wedge T(x,y)=0
                     \qquad([u]\in Y_P).
\]
At \(u=T(x,y)\), the two coefficients of \(\Gamma(u^2)\) are
\(2k_y/3\) and \(-2k_x/3\) by \eqref{eq:hook}. Thus
\(k_x\wedge k_y=0\), and \(a(u)\) and \(u\) are linearly independent at this
point. Only finitely many points of the curve can have
\(a(u)\in {\mathbb C}u\). Each would account for at most one first
direction \([x]\), namely \([p(u)]\).

\smallskip\noindent\emph{Varying the second velocity outside \(P\).}
Avoid these finitely many directions and take a common \([u]\)
for \(x\) as above. We can take \(x\) general in \(V\), so the same
curve argument applies on \(P(x,z)=\Span{x,z}\) for general \(z\).
Since \([u]\) is common, it belongs to \(Y_{P(x,z)}\). For fixed
representatives \(x,u\), the equation \(L_x a=u^2\) determines
\(a\) independently of \(z\). The exterior product just obtained
therefore gives \(a\wedge u\wedge T(x,z)=0\) for general \(z\).
As \(a,u\) are independent, Lemma~\ref{lem:tangent} implies
\[
                       T_xV=\Span{u,a}.
\]
Such \(x\)'s are dense in \(V\), since on each general plane we
excluded only finitely many additional first directions.
In particular \(\rank T_x=2\) generically.

\smallskip\noindent\emph{Transport of the torsion image.}
Put \(A_x=T_xV\). On the dense set just found,
\(A_x=\Span{u,a}\) with \(L_xa=u^2\). We can choose such a pair
holomorphically on an open set. Indeed on the projective line of
\(A_x\), membership \(u^2\in L_x(A_x)\) is a system of binary
quadrics, at least one nonzero since \(\dim S^2 A_x=3\).
After shrinking, the roots of one nonzero quadratic are holomorphic,
either distinct or a persistent double root. Since there are at
most two choices and the required pairs occur densely, one root
satisfies all the equations and gives independent \(u,a\) on
an open set.

Along the geodesic of \(x\), Lemmas~\ref{lem:finite}
and~\ref{lem:edge-comparison} let us take \(u\) constant. By
\eqref{eq:square-transport}, \(\dot a=T|_{p_t}(x,a)\in A_x(t)\).
Thus \(A_x(t)=\Span{u,a(t)}\) stays fixed.
For parallel \(y\), both \(T|_{p_t}(x,y)\) and its derivative
then belong to this fixed plane. The formula for \(k_x\) gives
\(k_x\in A_x\). This inclusion extends to general data by minors.
Now interchange \(x,y\). Since \(k_x\wedge k_y=0\),
Lemma~\ref{lem:tangent} gives
\[
 T_xV=\Span{T(x,y),k_x}=\Span{T(x,y),k_y}=T_yV .
\]
Fixing one general \(x\) and varying \(y\) shows that \(\mathcal T=\im T\)
is this same two-plane.

\smallskip\noindent\emph{A rank contradiction.}
For \(z\in V\) consider \(B_z:\mathcal T\to S^2V/S^2\mathcal T\), \(b\mapsto L(b,z)\).
For the dense set of \(x\)'s above, \(B_x a=0\) and
\(L(a,x)=u^2\) with \(a,u\) independent in \(\mathcal T\).
Thus \(\rank B_z\le1\) for all \(z\). It is one generically,
since otherwise \(L\) would inject the four-space \(\mathcal T\otimes P\)
into the three-space \(S^2\mathcal T\).
On the rank-one locus the kernel varies continuously, so
\(L(\ker B_z,z)\) consists of tensors of rank at most one by
density. Choose one of the above \(x\)'s there and set \(z=x+t a\).
Then \(a\in\ker B_z\) for every \(t\), but
\(L(a,z)=u^2+t a^2\) has rank two for small nonzero \(t\).
\end{proof}

\begin{proof}[Proof of Proposition~\ref{prop:moving}]
By Lemma~\ref{lem:curve} the irreducible set \(Y_P\subseteq Z_P\)
has dimension at least two. Lemma~\ref{lem:plane} shows that it is
a projective plane. Its span is \(\mathbb P(\mathcal W_P)\), so
\(\dim\mathcal W_P=3\), and polarization gives
\(S^2\mathcal W_P\subseteq\mathcal L_P\).
The Taylor coefficients of \(\Psi_{x,y}\) span \(\mathcal W_P\)
by the identity theorem. Three independent coefficients give a
holomorphic frame on a dense open set. It is rational in \(P\) if
we take a rational basis in a Grassmannian chart. On the locus of
injectivity \(S^2\mathcal W_P\subseteq\mathcal L_P\) persists by
minors.
\end{proof}

\vspace{0.3cm}

\section{Moving the vertex along a side}\label{sec:vertex}

Assume \standing. At a general vertex and for a general
\(P=\Span{x,y}\), Proposition~\ref{prop:moving} gives a three-space
\(\mathcal W=\mathcal W_P\) containing \(T(P,P)\).
We compare it with the three-space \(P+T(P,P)\). If they coincide
for general data, then moving the vertex along either side will
leave \(\mathcal W\) fixed. We show that this would make \(\mathcal W\)
closed under both \(T\) and \(L\), contrary to Lemma~\ref{lem:three-test}.
Thus \(P+\mathcal W\) has dimension at least four.

The same comparison will then give a more precise result. The
two spaces of first variations, one at each vertex, intersect in
the plane spanned by \(T(x,y)\) and \(k_x\). This identifies the
projective curve traced by \([w_x(t)y]\).

\vspace{0.1cm}

\subsection{From first variations to finite triangles}

To move the vertex, we compare displacements before either
side has shrunk. The definition of \(\mathcal W_P\) controls only
the term of first order in \(s\). The constraint on squares gives
all higher orders at once.

\begin{lemma}\label{lem:finite-displacements}
At a general vertex and for a general \(P\), every sufficiently
small triangle with initial velocities in \(P\) has displacement
in \(\mathcal W_P\).
\end{lemma}
\begin{proof}
The quotient \(d(t,s)/(ts)\) extends with nonzero value
\(-T(x,y)/2\) at the origin. As we vary the basis of \(P\)
and both times, the projective directions of the displacements
have irreducible Zariski closure by the identity theorem.
This closure lies in \(Z_P\) by \eqref{eq:triangle}. Shrinking
one side shows that it contains \(Y_P=\mathbb P(\mathcal W_P)\).
By Lemma~\ref{lem:plane} it equals that plane.
\end{proof}

Choose a chart of vertices and planes on which the three Taylor
coefficients in the proof of Proposition~\ref{prop:moving} stay
independent and \(L\) stays injective on \(V\otimes P\). We call
such a chart \emph{regular}. On it the conclusion of
Lemma~\ref{lem:finite-displacements} holds at every point, since
the minors testing membership in \(\mathcal W_P\) are holomorphic.
This allows us to use planes determined by the moving vertex.

\vspace{0.1cm}

\subsection{Two triangles with a common side}\label{sec:shift}
As in Figure~\ref{fig:triangle}(a), move the vertex \(x_0\) to \(p_r\),
keeping the side from \(q_s\) to \(p_t\). In the original parallel
frame we have
\[
 \ell(p_r,p_t)=(t-r)x,\qquad \ell(p_r,q_s)=sy-rx-d(r,s).
\]
For \(s\ne0\), \(t\ne r\), the initial plane at \(p_r\) is
spanned by these velocities. The two triangles share the side
from \(q_s\) to \(p_t\). Summing the velocities at \(p_r\) gives
\begin{equation}
 P_{r,s}=\Span{x,y-d(r,s)/s},\qquad
 d(t,s)-d(r,s)\in \mathcal W_{r,s}:=\mathcal W_{P_{r,s}}(p_r).
 \label{eq:vertex}
\end{equation}
Here \(\mathcal W_{P_{r,s}}(p_r)\) denotes the space at the new
vertex. The quotient \(d(r,s)/s\) extends holomorphically across
\(s=0\), even though both velocities then lie on \({\mathbb C}x\).
Writing \(v(t)=w_x(t)y\), we obtain
\[
    P_r=P_{r,0}=\Span{x,y+v(r)},\qquad
    \mathcal W_r=\mathcal W_{r,0}.
\]
Since \(P_{0,0}=P\), all the new planes remain in the regular chart
for small \(r,s\). The inclusion in \eqref{eq:vertex} follows
from Lemma~\ref{lem:finite-displacements} for independent velocities
and extends by continuity.

Since \(P_{r,s}\) does not depend on \(t\), neither does
\(\mathcal W_{r,s}\). Subtracting \eqref{eq:vertex} at \(t=0\), where
\(d(0,s)=0\), gives \(d(t,s)\in\mathcal W\cap\mathcal W_{r,s}\). Dividing by \(-s\)
and letting \(s\to0\) gives
\[
             v(t)\in\mathcal W\cap\mathcal W_r
                         \qquad\text{for all small }t .
\]
Thus the two spaces share the entire curve at the original vertex.

\vspace{0.1cm}

\subsection{The curvature image at the new vertex}

We next compare the images that contain the squares of these
variations. The column image \(I_x\) stays fixed along the geodesic
by Lemma~\ref{lem:edge-comparison}. Only the second column
contributes a change modulo \(I_x\). More precisely,
\begin{equation}
        \mathcal L_{P_r}(p_r)=I_x+\im(L_y+2m_{v(r)}).
        \label{eq:moved-image}
\end{equation}
To see this, orient the joining side from \(q_s\) to \(p_r\)
and put \(u(s)=\ell(q_s,p_r)\), \(M(s)=M_{q_sp_r}\).
At \(s=0\) we have
\[
 u=rx,\quad u'=-y-v(r),\quad M=L_x\Phi_x(r),\quad
 M'=2m_{u'}+L(y,\cdot)=-L_y-2m_{v(r)} .
\]
Differentiate the terminal column
\(L_{p_r,u(s)}=M(s)\,\mathrm d_2\ell(q_s,p_r)\)
in \eqref{eq:edge-comparison}. Modulo \(I_x\), the term containing
\(M(0)\) disappears. Thus
\[
 L_{p_r,y+v(r)}\equiv
      (L_y+2m_{v(r)})\,\mathrm d_2\ell(x_0,p_r)\pmod {I_x}.
\]
The last factor is invertible and \(\im L_{p_r,x}=I_x\).
Taking images proves \eqref{eq:moved-image}.

If the two spaces of variations agree, then both curvature images
contain \(S^2\mathcal W\). We can use their difference to recover
the two coefficients of \(\Gamma\) on this symmetric square.

\begin{lemma}\label{lem:shift}
For a general ordered basis \(x,y\) at a general base point,
if \(\mathcal W_r=\mathcal W\) for all small \(r\), then \(\Gamma_y(S^2\mathcal W)\subset \mathcal W\).
If the same holds in the reversed order, then
\begin{equation}
                           L(\mathcal W,P)=S^2\mathcal W .
                           \label{eq:preserve}
\end{equation}
\end{lemma}
\begin{proof}
For \(G\in S^2\mathcal W=S^2\mathcal W_r\), we have
\(G\in\mathcal L_{P_r}(p_r)\). By \eqref{eq:moved-image} we can write
\[
     G\equiv L_y b(r)+2v(r)b(r)\pmod{I_x},\qquad b(0)=\Gamma_y(G).
\]
The map \(b\mapsto L_y b\bmod I_x\) is injective. An invertible
minor at \(r=0\) therefore gives a unique holomorphic \(b(r)\).
Since \(G\in\mathcal L_P\) as well, we obtain \(v(r)b(r)\in\mathcal L_P\).

For a general basis and general small \(r\) we may apply
\eqref{eq:tangent} at \(u=v(r)\) to deduce \(b(r)\in\mathcal W\).
Indeed, as the basis and \(r\) vary, the directions \([v(r)]\)
are Zariski dense in \(\mathbb P(\mathcal W)\).
The equality in \eqref{eq:tangent} says that the columns of
\([L_x,L_y,m_{v(r)}]\) have rank \(2n+n-3\).
Some minor of this order therefore has a nonzero Taylor coefficient
in \(r\), polynomial in the basis and holomorphic in the vertex.
This gives the required generality.

Letting \(r\to0\) yields \(\Gamma_y(G)\in\mathcal W\).
Reversing the order gives the other coefficient, so
\(\Gamma(S^2\mathcal W)\subseteq\mathcal W\otimes P\).
Both spaces have dimension six, proving \eqref{eq:preserve}.
\end{proof}

\vspace{0.1cm}

\subsection{The initial plane is not contained in \texorpdfstring{\(\mathcal W_P\)}{the span of first variations}}
\begin{proof}[Proof of Proposition~\ref{prop:fixed-span}]
Suppose \(P\subseteq\mathcal W\) for general data. The inclusion
then holds throughout the regular chart by minors, so
\(P_r\subseteq\mathcal W_r\).
The intersection contains \(x,v(r)\) and \(y+v(r)\), hence
\(x,y,v(r)\). These vectors are independent for small nonzero \(r\)
since \(v'(0)=T(x,y)/2\notin P\). Thus \(\mathcal W_r=\mathcal W\).
This holds in both orders, so Lemma~\ref{lem:shift} gives
\[
                    L(\mathcal W,P)=S^2\mathcal W .
\]

Next we test the direction added to \(P\).
Since \(\mathcal W=P+T(P,P)\), we first use
\(L(a,b)+L(b,a)=2ab\) to obtain \(L(P,\mathcal W)\subseteq S^2\mathcal W\).
The remaining value is \(L(T(x,y),T(x,y))=T(x,y)^2\).
Consequently \(L(\mathcal W,\mathcal W)\subseteq S^2\mathcal W\).

For torsion we vary \(P\) \emph{inside} \(\mathcal W\).
For every sufficiently close plane \(P'\subset\mathcal W\),
injectivity and equality of dimensions give
\(L(\mathcal W,P')=S^2\mathcal W\). Thus \(\mathbb P(\mathcal W)\subset Z_{P'}\).
We chose \(P\) in the open set of Lemma~\ref{lem:plane} and
Proposition~\ref{prop:moving}, so their conclusions still hold
for nearby \(P'\). The unique projective plane in \(Z_{P'}\)
is \(\mathbb P(\mathcal W_{P'})\), giving \(\mathcal W_{P'}=\mathcal W\).
The first coefficient of each variation now gives
\(T(P',P')\subseteq\mathcal W\). Polynomiality extends this from
an open set of planes in \(\mathcal W\) to
\(T(\mathcal W,\mathcal W)\subseteq\mathcal W\).
Lemma~\ref{lem:three-test} excludes such a three-space through \(P\).
\end{proof}

\vspace{0.1cm}

\subsection{The space of first variations moves with the vertex}

We have excluded \(P\subseteq\mathcal W_P\). To determine the
intersection \(\mathcal W_P\cap\mathcal W_r\), we also exclude
\(\mathcal W_r=\mathcal W_P\) without assuming that inclusion.
By Lemma~\ref{lem:shift}, it suffices to rule out a single equality
at the original vertex.

\begin{proposition}\label{prop:no-preserve}
Assume \standing. For general \(P\) we have \(L(\mathcal W_P,P)\ne S^2\mathcal W_P\).
\end{proposition}
\begin{proof}
Suppose equality holds for general \(P\). Fix a general \(x\) and put
\[
             R_x=\bigcap_{y\ {\rm general}}\mathcal W_{\Span{x,y}} .
\]
The common direction of Lemma~\ref{lem:endpoint} gives \(R_x\ne0\).
These spaces vary rationally with \(x\). Indeed, after clearing
denominators, membership amounts to the vanishing of the coefficients
in \(y\) of a system of linear equations. Our assumption gives
\(L(R_x,x)\subset S^2 R_x\), since the image of each tensor as a
map \(V^*\to V\) lies in every \(\mathcal W_{\Span{x,y}}\). A fixed \(R_x\)
would contradict Proposition~\ref{prop:compact}. This excludes
dimension three, when \(R_x=\mathcal W_P=R_y\).

\smallskip\noindent\emph{A factor in \(R_x\).}
We claim that \(L(R_x,V)\subset R_x V\).
Fix \(v\in R_x\) and differentiate
\(L(v,y)\in S^2\mathcal W_P\) in \(y\) along a general \(z\).
Each product retains a factor in \(\mathcal W_P\), so \(L(v,z)\in \mathcal W_P V\).
Modulo \(R_x\) this tensor is a quadric on the dual of
\(\mathcal W_{\Span{x,z}}/R_x\), a space of dimension at most two.
If nonzero it factors over \({\mathbb C}\) as \(ab\).
For general \(y\) either \(a\) or \(b\) then belongs to \(\mathcal W_P/R_x\).
By irreducibility one fixed factor does so for general \(y\),
contradicting the definition of \(R_x\).

\smallskip\noindent\emph{The family of subspaces \(R_x\).}
Put \(A=\bigcap_x R_x\), with \(x\) general. Then \(R_x/A\)
is a varying line. This is clear if \(\dim R_x=1\).
Otherwise the projective lines \(\mathbb P R_x\) meet pairwise
since \(R_x+R_y=\mathcal W_P\). A line meeting two fixed intersecting lines
lies in their plane or passes through their intersection.
By irreducibility all our lines are coplanar or concurrent.
Coplanarity would make \(\mathcal W_P=R_x+R_y\) fixed, contradicting
Proposition~\ref{prop:compact} by our assumed equality.
Thus the lines have a common point.

Let \(q\colon V\to V/A\) be the quotient. For \(c\in A\),
\((S^2 q)L(c,x)\) belongs to \(S^2(qR_x)\). It vanishes, since
a linear family of squares on varying lines is zero. Indeed, a sum
of two independent squares has rank two. Hence
\(\widetilde L(qv,y)=(S^2q)L(v,y)\) is well defined.
For a rational generator \(a_x\) of \(qR_x\) the claim gives
\[
                      \widetilde L(a_x,y)=a_x B_x y .
\]
The map \(B_x:V\to V/A\) is rational in \(x\). It is uniformly
bounded, since
\[
 \|a_x\|\,\|B_x y\|/\sqrt2
 \le \|a_x B_x y\|
 \le \|\widetilde L\|\,\|a_x\|\,\|y\|
\]
for a Hermitian norm and its induced tensor norm.
A bounded rational function is constant on general affine lines,
so \(B_x=B\) is independent of \(x\).

\smallskip\noindent\emph{Recovering the original velocities.}
The inclusion \(L(R_x,x)\subset S^2 R_x\) gives \(Bx\in qR_x\).
For \(v\in R_x\setminus A\), cancel \(qv\) in
\((qv)Bv=(qv)^2\) by the diagonal. Thus \(Bv=qv\) on all of
\(R_x\) by linearity.
We show that the \(R_x\) span \(V\). Let \(U\) be their span.
If \(A=0\), the relation \(Bx\in R_x\) for general \(x\) gives
\(B(V)\subseteq U\). Then \(L(a_x,y)=a_x By\) gives
\(L(U,V)\subseteq S^2U\). If \(A\ne0\), the same inclusion
follows from \(L(R_x,y)\subseteq S^2\mathcal W_P\) and
\(\mathcal W_P=R_x+R_y\).
Proposition~\ref{prop:compact} gives \(U=V\) in both cases.
Thus \(B=q\) and \(qx\in qR_x\). Since \(A\subseteq R_x\),
we have \(x\in R_x\). Applying this also to \(y\) gives
\(P\subseteq\mathcal W_P\), contrary to Proposition~\ref{prop:fixed-span}.
\end{proof}

\vspace{0.1cm}

\subsection{The intersection of the two spaces}\label{sec:span}

\begin{lemma}\label{lem:intersection}
Assume \standing. At a general base point and for general \(x,y\),
the three-spaces \(\mathcal W=\mathcal W_P\) and \(\mathcal W_r\) are distinct for general small
\(r\), and
\[
             \mathcal W\cap \mathcal W_r=\Span{T(x,y),k_x}.
\]
\end{lemma}
\begin{proof}
If \(\mathcal W_r=\mathcal W\) for all small \(r\) for general data, the same holds
in both orders. Lemma~\ref{lem:shift} then contradicts
Proposition~\ref{prop:no-preserve}. Thus the spaces are generically
distinct. Indeed, equality is tested by minors, whose Taylor
coefficients in \(r\) are rational in the basis and holomorphic in
the base point on the regular chart.

Their intersection contains \(v(t)=w_x(t)y\) for every small \(t\).
In particular it contains \(T(x,y),k_x\) by \eqref{eq:w}. These vectors
are independent by Lemma~\ref{lem:tangent}, so they span the
intersection.
\end{proof}

\vspace{0.3cm}

\section{Varying the initial plane at a fixed vertex}\label{sec:lines}

Assume \standing\ and fix a general base point. We prove
Proposition~\ref{prop:plane-recovered}. As \(P=\Span{x,y}\) varies,
we will find a line \({\mathbb C}a\) common to the spaces \(\mathcal W_P\)
and show that \(\mathcal W_P=P+{\mathbb C}a\) for general \(P\).

\vspace{0.1cm}

\subsection{The common point for a fixed velocity}
For general \(x,y\)
the projective curve \([w_x(t)y]\) traces part of a line.
Indeed, its values lie in the projectivization of the intersection
in Lemma~\ref{lem:intersection}, and the direction varies by
Lemma~\ref{lem:tangent}. Thus its Zariski closure is
\[
             \mathbb P\bigl(\Span{T(x,y),k_x(x,y)}\bigr).
\]
We can vary the pair in two ways. If we keep \(P=\Span{x,y}\)
fixed, all these lines pass through \([T(x,y)]\). If we keep
\(x\) fixed and allow \(y\) to vary in \(V\), the lines again
have a point in common by Lemma~\ref{lem:endpoint}. We show that
this second point is unique and can be written as \([Ex]\) with
\(E\) linear. The two points together will determine the line.

Fix a general \(P\) and choose an ordered basis \(x,y\). For
\(p\in P\) write \(k_p=k_p(x,y)\). The expansion of the map
\(\Psi_{x,y}\) in Section~\ref{sec:first-side} gives
\[
             \Psi_{x,y}(tp)=T(x,y)+\tfrac t3 k_p+O(t^2).
\]
For a general ray \(tp\) the projective image therefore has closure
\(\mathbb P(\Span{T(x,y),k_p})\). Together these lines span
\(\mathbb P(\mathcal W_P)\), since the values of \(\Psi_{x,y}\)
span \(\mathcal W_P\). If \(\pi\) is the quotient by \({\mathbb C}T(x,y)\),
the linear map
\[
             P\longrightarrow\mathcal W_P/{\mathbb C}T(x,y),\qquad
             p\longmapsto \pi k_p
\]
is surjective. Both spaces have dimension two, so it is an
isomorphism. In particular
\[
             \mathcal W_P=\Span{T(x,y),k_x,k_y}.
\]
By Proposition~\ref{prop:fixed-span}, at least one of \(k_x,k_y\)
lies outside \(P+{\mathbb C}T(x,y)\). Thus the coefficient of \(t^2\) in
\eqref{eq:w}, in one of the two orders, already gives a direction
outside \(P+T(P,P)\).

For a general \(p\in P\), projection from \([T(x,y)]\) sends every
other point of \(\mathbb P(\Span{T(x,y),k_p})\) to \([\pi k_p]\).
To use this isomorphism for the common point of \(p\), we first
show that this point avoids the center of projection.

\begin{lemma}\label{lem:endpoint-linear}
At a general base point there exist a linear map \(E\colon V\to V\),
a nonzero one-form \(\lambda\) and a nonzero two-form \(\varphi\)
such that for general \(x,y\)
\begin{equation}
       (Ex)^2\in I_x,\qquad \mathcal W_P=\Span{T(x,y),Ex,Ey},
       \label{eq:lift}
\end{equation}
and for every pair \(x,y\) and \(p\in\Span{x,y}\)
\begin{equation}
            -\tfrac23 k_p=\lambda(p)T(x,y)+\varphi(x,y)Ep .
            \label{eq:coefs}
\end{equation}
\end{lemma}

\begin{proof}
\emph{Uniqueness for fixed \(x\).}
For general \(x\) put
\[
       \mathcal R_x=\bigcap_{y\ \mathrm{general}}
                     \Span{T(x,y),k_x(x,y)} .
\]
Lemma~\ref{lem:endpoint} gives a nonzero \(u_x\in\mathcal R_x\)
with \(u_x^2\in I_x\). To test whether \(v\in\mathcal R_x\), set
each coefficient in \(y\) of \(v\wedge T(x,y)\wedge k_x(x,y)\)
equal to zero. This gives linear equations in \(v\) with coefficients
polynomial in \(x\).

Suppose \(\dim\mathcal R_x=2\) for general \(x\). All the planes
in the intersection then coincide. They contain \(T_xV\), so
\(\mathcal R_x=T_xV\) by Lemma~\ref{lem:tangent}. In particular,
\(k_x,k_y\in \mathcal T=\im T\) for a general pair. Lemma~\ref{lem:torsion-rank-two}
gives \(\dim \mathcal T\le3\), whence
\(\mathcal W_P=\Span{T(x,y),k_x,k_y}=\mathcal T\). The space of first
variations would be independent of \(P\).

To rule this out, fix \(Q\in S^2\mathcal T\). For general \(x,y\) we have
\(Q\in\mathcal L_P\) by Proposition~\ref{prop:moving}, so we can write
\[
             Q=L(a,x)+L(b,y),\qquad
             \Gamma(Q)=a\otimes x+b\otimes y.
\]
The vectors \(a,b\) depend rationally on \(x,y\) by injectivity.
Differentiate first in \(x\) and then separately in \(y\), keeping
\(Q\) fixed. The derivatives of \(a,b\) contribute terms in
\(\mathcal L_P\), so \(L(a,V)+L(b,V)\subset\mathcal L_P\).
For the fixed pair, let \(U_0\) span all these \(a,b\) as \(Q\)
varies. Since \(\Gamma(S^2\mathcal T)\subset U_0\otimes P\), we have
\(\dim U_0\ge3\). Also \(S^2U_0\subset L(U_0,V)\subset\mathcal L_P\).
Thus \(\mathbb P(U_0)\) and \(\mathbb P(\mathcal T)\) both lie in \(Z_P\).
Lemma~\ref{lem:plane} gives \(U_0=\mathcal T\). Equality of dimensions now
gives \(\Gamma(S^2\mathcal T)=\mathcal T\otimes P\). Varying \(P\), we obtain
\(L(\mathcal T,V)=S^2\mathcal T\), contrary to Proposition~\ref{prop:compact} since
\(n\ge4\).

\smallskip\noindent\emph{Linearity in the velocity.}
We have proved that \(\mathcal R_x\) is a line. Its defining
equations give a rational map \([x]\mapsto[u_x]\) on \(\mathbb P V\).
Restrict it to \(\mathbb P P\) for a general plane \(P=\Span{x,y}\).
Cancelling common factors extends the map across the finitely many
missing points. The inclusion \(u_p^2\in I_p\) persists there,
since \(L_p\) has constant rank for \(0\ne p\in P\).

Choose the area form \(\varepsilon\) with \(\varepsilon(x,y)=1\).
For any \(0\ne p\in P\), contraction in the second factor by
\(\varepsilon(p,\cdot)\) kills \(\Gamma(I_p)=V\otimes {\mathbb C}p\).
By \eqref{eq:hook} the same contraction gives
\[
   \bigl(\Id\otimes\varepsilon(p,\cdot)\bigr)
            \Gamma\bigl(T(x,y)^2\bigr)=-\tfrac23 k_p\ne0 ,
\]
where the last inequality follows from the isomorphism above.
Thus \([u_p]\ne[T(x,y)]\) everywhere on \(\mathbb P P\).

For general \(p\), the point \([u_p]\) lies on the line through
\([T(x,y)]\) and \([k_p]\). The composite
\[
            [p]\longmapsto [u_p]\longmapsto[\pi u_p]=[\pi k_p]
\]
is therefore a projective isomorphism on the whole line
\(\mathbb P P\). The projection is given by linear forms with no
common zero on the image. Hence the coordinates of \([u_p]\) on
\(\mathbb P P\) have degree one after cancellation. On \(\mathbb P V\)
choose homogeneous coordinates for the rational map without a common
factor. Their common zero set has codimension at least two, so a
general projective line misses it. The restriction to such a line
needs no cancellation, and the original coordinates already have
degree one. Write \(u_x=Ex\). Since \(\pi Ex,\pi Ey\) span the
quotient, we obtain \eqref{eq:lift}.

\smallskip\noindent\emph{The coefficients as the plane varies.}
Put \(\beta_p=-2k_p/3\). The maps \(p\mapsto\pi\beta_p\) and
\(p\mapsto\pi Ep\) induce the same projective isomorphism. Hence
for our ordered basis there are a linear form \(\lambda_P\) on
\(P\) and a scalar \(\varphi_P\ne0\) such that
\[
             \beta_p=\lambda_P(p)T(x,y)+\varphi_P Ep.
\]
Changing the basis multiplies both \(\beta_p\) and \(T(x,y)\)
by its determinant. Thus \(\lambda_P\) is unchanged and
\(\varphi_P\) is multiplied by that determinant.

Fix general \(x\) and reduce this formula for \(p=x\) modulo
\({\mathbb C}Ex\). The map \(y\mapsto T(x,y)\bmod {\mathbb C}Ex\) has rank at
least two. Otherwise all the lines through \([Ex]\) and
\([T(x,y)]\) would coincide, contrary to \(\dim\mathcal R_x=1\).
Since \(\beta_x\) is linear in \(y\), comparing two independent
images and their sum shows that \(\lambda_P(x)\) depends only
on \(x\). The resulting rational function is linear on general
planes and hence additive on general pairs. Differentiating
additivity in the first variable shows that its differential is
constant. By homogeneity it extends to a linear form \(\lambda\) on \(V\).

The coefficient of \(Ex\) in \(\beta_x-\lambda(x)T(x,y)\) is
linear in \(y\) and changes sign on interchanging \(x,y\).
It therefore extends to an alternating bilinear form \(\varphi\).
This gives \eqref{eq:coefs} for general pairs and then for all
pairs by polynomiality. If \(\lambda=0\), \eqref{eq:pure} would give
\(T(x,y)=0\) whenever \(\varphi(x,y)=0\). This would force
\(\rank T_x\le1\), contrary to Lemma~\ref{lem:tangent}.
\end{proof}

\vspace{0.1cm}

\subsection{The splitting determined by the common points}

The inclusion \((Ex)^2\in I_x=L_x(V)\) determines a unique
preimage for general \(x\). Identifying it will give a splitting
of \(V\) even when \(E\) is singular.

\begin{lemma}\label{lem:lift-square}
The endomorphism \(E\) is nonscalar, has rank at least two, and satisfies
\[
                L(E^2x,x)=(Ex)^2\qquad(x\in V).
\]
Moreover \(V=\im E\oplus\ker E\).
\end{lemma}
\begin{proof}
By \eqref{eq:lift}, \(Ex,Ey\) are independent for general \(x,y\).
If \(E\) were scalar, this would put \(P\) in \(\mathcal W_P\),
contrary to Proposition~\ref{prop:fixed-span}.

Write \(Nx=L_x^{-1}((Ex)^2)\) for general \(x\). The preimage
depends rationally on \(x\) and is homogeneous of degree one.
On a general two-plane \(L_x\) is injective for every \(x\ne0\).
Solving by nonvanishing minors makes \(Nx\) regular away from
zero on this plane. A homogeneous rational function of degree
one on a two-plane without poles away from zero is linear, since
a nonconstant homogeneous denominator would vanish along a line.
By additivity on general pairs, \(N\) is linear on \(V\).
Thus \(L(Nx,x)=(Ex)^2\) holds for every \(x\).

To identify \(N\), take a Jordan chain \(a_0,\ldots,a_{j-1}\)
of \(N\) at \(\nu\), with \((N-\nu\Id)a_i=a_{i-1}\) for \(i>0\).
Put \(X=\sum_{i=0}^{j-1}z^ia_i\). Modulo \(z^j\) we have
\[
            NX=(\nu+z)X,\qquad (EX)^2=(\nu+z)X^2 .
\]
If \(\nu=0\), then \(Ea_0=0\) and \(j=1\), since otherwise the
linear coefficients would give \(0=a_0^2\). If \(\nu\ne0\),
choose the square root \(r(z)\) of \(\nu+z\) with
\(Ea_0=r(0)a_0\). Then \((EX-rX)(EX+rX)=0\) modulo \(z^j\).
The second factor has nonzero constant term, so comparison of
successive coefficients gives \(EX=rX\). Thus \(E^2X=r^2X=NX\)
on these chains and \(E\) is invertible on the nonzero generalized
eigenspaces of \(N\). This gives \(N=E^2\) and the asserted splitting.
\end{proof}

\vspace{0.1cm}

\subsection{From a common point to a common line}\label{sec:common-line}

For fixed \(x\) the point \([Ex]\) is independent of \(y\).
We now let both velocities vary. To prove
Proposition~\ref{prop:plane-recovered}, it suffices to find
\(a\ne0\) depending only on the vertex such that for general \(x,y\),
\[
       Ex,\ Ey,\ T(x,y)\ \in\ P+{\mathbb C}a,\qquad P=\Span{x,y}.
\]
For general \(P\) these vectors span \(\mathcal W_P\) by
\eqref{eq:lift}. Since \(\dim\mathcal W_P=3\), the inclusion would
give \(\mathcal W_P=P+{\mathbb C}a\).

The coefficient \(\lambda\) in \eqref{eq:coefs} singles out a
vector of \(P\) against which we can compare \(T(x,y)\). Put
\[
 z=z(x,y)=\lambda(x)y-\lambda(y)x,\qquad
 \mathcal A(x,y)=L(Ex,y)-L(Ey,x).
\]
Thus \(z\in\ker\lambda\), and \(\mathcal A\) is the alternating part of
\(L(Ex,y)\) multiplied by two.

\begin{lemma}\label{lem:two-squares}
For every pair \(x,y\) we have
\begin{equation}\label{eq:two-squares}
     L(E^2x,x)=(Ex)^2,\qquad
     T(x,y)^2=L(T(x,y),z)+\varphi(x,y)\mathcal A(x,y).
\end{equation}
\end{lemma}
\begin{proof}
The first identity is Lemma~\ref{lem:lift-square}. For the second,
substitute \eqref{eq:coefs} in
\(\tfrac32 T(x,y)^2=L(k_y,x)-L(k_x,y)\) from \eqref{eq:pure}.
The two terms containing \(\lambda\) combine to give
\(\tfrac32 L(T(x,y),z)\).
\end{proof}

We state the pointwise consequence separately. If all torsion values
lie in the image of \(E\), then \(L\) preserves this image.
When \(E\) is invertible and the torsion leaves some initial
plane, the identities put both \(Ex-\sigma x\) and
\(T(x,y)-z\) on the same fixed line.

\begin{proposition}\label{prop:common-line}
Let \(\dim_{\mathbb C}V=n\ge4\), let \(L\colon V\times V\to S^2V\) be
bilinear with \(L(x,x)=x^2\), and let \(T\colon\Lambda^2V\to V\)
have rank at least two. Suppose \eqref{eq:two-squares} holds
with \(E\colon V\to V\) linear, \(\lambda\ne0\) linear and
\(\varphi\ne0\) alternating bilinear. If \(\im T\subset U=\im E\),
then
\[
                         L(U,V)\subset S^2U .
\]
If also \(U=V\) and \(T(x,y)\notin\Span{x,y}\) for some pair,
there exist \(a\ne0\), a scalar \(\sigma\ne0\), a linear form
\(\alpha\) and an alternating form \(\nu\) such that
\begin{equation}\label{eq:one-line}
           Ex=\sigma x+\alpha(x)a,\qquad T(x,y)=z+\nu(x,y)a .
\end{equation}
\end{proposition}

For the geometric application, we verify \(\im T\subset U\) in
Section~\ref{sec:kernel-transport} by differentiating along the slice. We first prove the proposition using only the two
identities at a point.

\vspace{0.1cm}

\subsection{Curvature on the image of \texorpdfstring{\(E\)}{E}}

The first square in \eqref{eq:two-squares} determines the symmetric
part of \(L(Eu,v)\) on \(U\). The second will control its
alternating part.

\begin{lemma}\label{lem:normalize}
Let \(L(x,x)=x^2\) and \(L(E^2x,x)=(Ex)^2\). With \(U=\im E\)
and \(K=\ker E\) we have \(V=U\oplus K\), \(L(U,K)=0\),
\(\mathcal A(K,V)=0\) and \(\mathcal A(x,Ex)=0\). Put \(A=(E|_U)^{-1}\).
The map
\[
       G(uv)=\tfrac12\bigl(L(Eu,v)+L(Ev,u)\bigr),\qquad u,v\in U,
\]
is an automorphism of \(S^2U\), and
\begin{equation}\label{eq:normalize}
 G((Au)u)=u^2,\qquad L(u,v)=G((Au)v)+\tfrac12 \mathcal A(Au,v)
                   \qquad(u,v\in U).
\end{equation}
\end{lemma}
\begin{proof}
If \(E^2x=0\), then \((Ex)^2=0\), so \(Ex=0\). Thus \(E^2V=U\)
and \(V=U\oplus K\). Polarization against a vector of \(K\)
gives \(L(U,K)=0\), hence \(\mathcal A(K,V)=0\). Also
\(\mathcal A(x,Ex)=(Ex)^2-L(E^2x,x)=0\).
For \(u\in U\) the first square at \(Au\) gives
\(L(Eu,Au)=u^2=L(u,u)\). It follows that \(G((Au)u)=u^2\).
The image of \(G\colon S^2U\to S^2V\) contains \(S^2U\), hence
equals it by dimension. Adding the alternating part gives the
second formula in \eqref{eq:normalize}.
\end{proof}

Put \(V_0=\ker\lambda\). If \(x,y\in V_0\), then \(z=0\). Thus the
second square restricts \(\mathcal A\) most directly on this hyperplane.

\begin{lemma}\label{lem:factoring}
On \(V_0\times V_0\) we have
\(T(x,y)=\varphi(x,y)a_0\) and \(\mathcal A(x,y)=\varphi(x,y)a_0^2\)
for a fixed \(a_0\in V\). In particular \(\mathcal B=\mathcal A(\Lambda^2V_0)\)
has dimension at most one. For every \(v\in V\),
\[
                  \mathcal A(v,z)\equiv\lambda(v)\mathcal A(x,y)\pmod{\mathcal B}.
\]
\end{lemma}
\begin{proof}
On \(V_0\times V_0\) we have \(T(x,y)^2=\varphi(x,y)\mathcal A(x,y)\).
A nonzero alternating form is irreducible as a polynomial in a
pair of vectors. Indeed, by bidegree a factorization would express
it as a product of two linear forms in separate variables, giving
rank one. Thus if \(\varphi|_{V_0\times V_0}\ne0\), it divides each
coordinate of \(T(x,y)\) there, and the asserted formulas follow
by degree and cancellation.

Choose \(e\) with \(\lambda(e)=1\). If
\(\varphi|_{V_0\times V_0}=0\), then \(T(V_0,V_0)=0\). For \(w,y\in V_0\)
apply the second square to \(e+w,y\). The vectors \(T(e+w,y)\)
and \(z(e+w,y)=y\) are independent of \(w\), as is
\(\varphi(e+w,y)=\varphi(e,y)\). The last quantity is nonzero
for general \(y\in V_0\), since \(\varphi\ne0\). Hence \(\mathcal A(w,y)=0\)
and we can take \(a_0=0\).

Finally, subtract the \(e\)-components of \(x,y\) to obtain
\(\mathcal A(x,y)\equiv \mathcal A(e,z)\pmod{\mathcal B}\). Since \(z\in V_0\),
we also have \(\mathcal A(v,z)\equiv\lambda(v)\mathcal A(e,z)\pmod{\mathcal B}\).
\end{proof}

\vspace{0.1cm}

\subsection{The common line from a symmetric product}

\begin{proof}[Proof of Proposition~\ref{prop:common-line}]
Let \(Q\) project onto \(U\) along \(K\). Since \(T(x,y)\in U\),
we can apply Lemma~\ref{lem:normalize} to both terms in
\(T(x,y)^2-L(T(x,y),z)\). The second uses only \(Qz\) because
\(L(U,K)=0\). We obtain
\[
  2G\bigl((A T(x,y))(T(x,y)-Qz)\bigr)
        = \mathcal A(A T(x,y),z)+2\varphi(x,y)\mathcal A(x,y).
\]
Lemma~\ref{lem:factoring} combines the two terms on the right.
With the alternating form \(\psi=\lambda\circ A\circ T+2\varphi\)
we get
\begin{equation}\label{eq:unified-square}
  2G\bigl((A T(x,y))(T(x,y)-Qz)\bigr)
               \equiv\psi(x,y)\mathcal A(x,y)\pmod{\mathcal B}.
\end{equation}
We use the same observation twice. When the right side vanishes,
the product on the left before applying \(G\) lies in
\(G^{-1}\mathcal B\), a space of dimension at most one.
A fixed nonzero quadratic polynomial on \(U^*\) has at most
two linear factors up to scalars. Thus on an irreducible family
where this product is generically nonzero, each factor has
constant direction.

\smallskip\noindent\emph{Preservation of \(U\).}
By Lemma~\ref{lem:factoring}, \(\mathcal B\subset S^2U\), since
its nonzero generator, if any, is proportional to the square of
a torsion value. If \(\psi\not\equiv0\), \eqref{eq:unified-square}
gives \(\mathcal A(x,y)\in S^2U\) for general pairs, hence for every pair.

If \(\psi\equiv0\), apply the observation to \(V\times V\).
The direction of \(A T(x,y)\) varies since \(A\) is invertible
on \(U\) and \(\rank T\ge2\). The product therefore vanishes
identically, giving \(T(x,y)=Qz\) first for general pairs and
then for all pairs. As \(L(U,K)=0\), we have
\(L(T(x,y),z)=T(x,y)^2\). The second square gives
\(\varphi(x,y)\mathcal A(x,y)=0\), whence \(\mathcal A=0\).
In both cases \eqref{eq:normalize} gives \(L(U,U)\subset S^2U\).
Together with \(L(U,K)=0\) this proves the first assertion.

\smallskip\noindent\emph{Agreement with \(z\) on a hypersurface.}
Suppose \(U=V\) and \(T(x,y)\notin\Span{x,y}\) for some pair.
Then \(Q=\Id\) and \(\psi\not\equiv0\), since otherwise we
would have \(T(x,y)=z\) everywhere. Consider
\[
                X=\{(x,y)\in V\times V:\psi(x,y)=0\}.
\]
The nonzero alternating form \(\psi\) is irreducible, as in
Lemma~\ref{lem:factoring}. Thus \(X\) is irreducible and any
bilinear form vanishing on \(X\) is a scalar multiple of \(\psi\).
In particular \(T\) cannot vanish identically on \(X\), by its
rank.

We claim \(T(x,y)=z\) on \(X\). If the product in
\eqref{eq:unified-square} is nonzero somewhere on \(X\), then
\(\mathcal B\ne0\). By the observation above and invertibility
of \(A\), there are two fixed lines containing the values on \(X\)
of \(T(x,y)\) and \(T(x,y)-z\), respectively. Hence \(z(X)\) lies
in their sum.

Choose \(e\) with \(\lambda(e)=1\). If \(\psi|_{V_0\times V_0}\ne0\), then for
general \(y\in V_0\) we can solve \(\psi(e+w,y)=0\) with \(w\in V_0\).
Since \(z(e+w,y)=y\), the values \(z(X)\) span \(V_0\), of dimension
at least three. If \(\psi|_{V_0\times V_0}=0\), then \(V_0\times V_0\subset X\).
There \(z=0\), and Lemma~\ref{lem:factoring} implies that
\(T\) is nonzero somewhere because \(\mathcal B\ne0\). Thus the two
fixed lines coincide. Yet \(z(e,y)=y\) for every \(y\) in the
kernel of \(\psi(e,\cdot)|_{V_0}\), of dimension at least two.
Both cases are impossible. The product therefore vanishes on \(X\).
Since \(T\) is nonzero on a dense open subset of \(X\), this proves
the claim.

\smallskip\noindent\emph{The same line for the two differences.}
The claim gives \(T(x,y)=z+\psi(x,y)a\) for a fixed \(a\ne0\).
On \(V_0\times V_0\) this puts \(T\) in \({\mathbb C}a\), so
\(\mathcal B\subset {\mathbb C}a^2\) by Lemma~\ref{lem:factoring}.
Substitute in \eqref{eq:unified-square} and use \(G((Aa)a)=a^2\).
Cancelling \(\psi\) gives
\[
            \mathcal A(x,y)\equiv 2G((Az)a)\pmod{{\mathbb C}a^2}.
\]
Take \(y=Ex\). Since \(\mathcal A(x,Ex)=0\), invertibility of \(G\) gives
\((Az)a\in {\mathbb C}(Aa)a\). Cancelling \(a\) and applying \(E\), we find
\[
                 \lambda(x)Ex-\lambda(Ex)x\in {\mathbb C}a.
\]
For \(x\in V_0\setminus {\mathbb C}a\) this implies \(\lambda(Ex)=0\).
Hence \(\lambda\circ E=\sigma\lambda\) with \(\sigma\ne0\) by
invertibility of \(E\). Now take \(\lambda(x)\ne0\) to obtain
\(Ex-\sigma x\in {\mathbb C}a\), and extend by linearity. This is
\eqref{eq:one-line} with \(\nu=\psi\).
\end{proof}

\vspace{0.1cm}

\subsection{The image of \texorpdfstring{\(E\)}{E} contains the torsion}\label{sec:kernel-transport}

We return to the holomorphic slice. If \(E\) has a kernel, we
show that \(T(x,y)\) has no component in it. The first step is to
show that translating a velocity by a kernel vector leaves the
torsion unchanged.

\begin{lemma}\label{lem:splitting}
Under \standing, at a general point the map \(E\) of
Lemma~\ref{lem:endpoint-linear} satisfies \(\im T\subset U=\im E\).
\end{lemma}
\begin{proof}
Suppose \(K=\ker E\ne0\) at general points. We can choose \(E\)
holomorphically on a chart of constant rank. Indeed, the linear
conditions \(Fx\in\mathcal R_x\) on an endomorphism \(F\), for
general \(x\), determine \(F\) up to scale. Compare the values of
\(F\) and \(E\) on two vectors with independent \(E\)-images and on
their sum. Finitely many velocities suffice at a general point,
and a nonvanishing minor gives the local choice.

\smallskip\noindent\emph{The mixed torsion.}
Let \(Q\) be the projection onto \(U\) along \(K\). Write
\(x=u+w\) with \(u\in U,\ w\in K\). By Lemma~\ref{lem:normalize},
\(L(U,K)=0\), so
\[
                  L_x(Qx)=(Qx)^2 .
\]
Along a geodesic of general velocity \(x\), the image \(I_x\)
stays fixed and contains only finitely many square directions
by Lemmas~\ref{lem:edge-comparison} and~\ref{lem:finite}.
Thus \([Qx]\) is constant in the parallel frame. Writing
\((\nabla'_x Q)x=bQx\) and using \(\nabla'_x L_x=-L_xT_x\)
from \eqref{eq:transport}, we get
\[
                  L_x(bQx-T_xQx)=2bL_x(Qx).
\]
By injectivity, \((\nabla'_x Q)x=-T(w,u)\) and
\(T(w,u)\in {\mathbb C}u\). These relations extend by polynomiality.
Since a linear map preserving every line is scalar, there is a
linear form \(\chi\) on \(K\) such that
\[
                (\nabla'_x Q)x=-T(w,u),\qquad T(w,u)=\chi(w)u .
\]
The mixed term in the first identity gives
\((\nabla'_w Q)u+(\nabla'_u Q)w=-\chi(w)u\).
The two terms lie in \(K\) and \(U\), respectively. Consequently
for local sections of the two subbundles we have
\[
             \nabla'_w U\subset U,\qquad
             (\nabla'_u w)_U=\chi(w)u .
\]

\smallskip\noindent\emph{Differentiation along \(U\).}
Take sections \(u,v\) of \(U\) and \(w\) of \(K\).
Differentiating \(L(v,w)=0\) along \(u\) and using
\eqref{eq:transport} gives
\[
 L(j,w)=-\chi(w)\bigl(L(v,u)-vu\bigr),\qquad
                j=\bigl(\nabla'_u v+\tfrac12 T(v,u)\bigr)_K .
\]
Suppose \(\chi\ne0\) at a general point. Let \(K_0\subset K\)
span the values of \(j\) there. The last formula gives
\(L(K_0,\ker\chi)=0\). If \(b\in K_0\cap\ker\chi\) then
\(b^2=L(b,b)=0\), so \(\dim K_0\le1\).
If \(K_0\ne0\), take \(w\) to be a generator. Then
\(\chi(w)\ne0\) and \(L(j,w)\in {\mathbb C}w^2\). It follows that
\(L(v,u)-vu\in S^2K_0\). This inclusion also holds if
\(K_0=0\), by taking any \(w\) with \(\chi(w)\ne0\).

We get \(L(K_0,K)\subset S^2K_0\). Together with
\(L(U,K)=0\) and \(L(w,u)=2wu\) this gives
\(L(U+K_0,V)\subset S^2(U+K_0)\).
Proposition~\ref{prop:compact} forces \(U+K_0=V\), so \(K=K_0\)
is a line. Now \(L(x,y)-xy\in KV\) for every pair. Thus projection
modulo \(P+K\) kills \(\mathcal L_P=L(V,P)\), which contains
\(S^2\mathcal W_P\) for general \(P\). It follows that
\(\mathcal W_P\subset P+K\), with equality by dimension. This
contradicts Proposition~\ref{prop:fixed-span}. Hence \(\chi=0\).

\smallskip\noindent\emph{Differentiation along \(K\).}
Differentiate \(L(v,w)=0\) along \(p\in K\). Since
\(T(K,U)=0\) and \(\nabla'_p U\subset U\), \eqref{eq:transport}
now gives, with \(s=(\nabla'_p w)_U\) and \(t=T(p,w)/2\),
\[
          0=L(v,s)+L(t,v)=L(v,s-t_U)+2tv\qquad(v\in U).
\]
If \(s-t_U\ne0\), taking \(v=s-t_U\) gives \(s-t_U=-2t\).
Otherwise \(t=s=0\). In either case \(t\in U\) and \(s=-t\).
For the pair \(p,w\) we have \(z(p,w)\in K\) and \(\mathcal A(p,w)=0\).
The second square in \eqref{eq:two-squares} gives \(4t^2=0\),
since \(L(U,K)=0\). Thus \(t=s=0\). We have proved
\[
                    T(K,V)=0,\qquad \nabla'_V K\subset K .
\]

\smallskip\noindent\emph{Translating the second velocity.}
Recall \(V_0=\ker\lambda\). By Lemma~\ref{lem:factoring},
\(\dim T(V_0,V_0)\le1\). If \(K\not\subset V_0\), then \(V_0+K=V\),
so \(T(K,V)=0\) would force \(\rank T\le1\). Thus \(K\subset V_0\).
Differentiating \(T(x,w)=0\) along \(x\) gives
\((\nabla'_xT)(x,w)=0\) because \(K\) is parallel on the slice.
Hence \(k_x(x,w)=0\), and \eqref{eq:coefs} gives
\(\varphi(V,K)=0\).

Replace \(y\) by \(y+w\) in the second square of \eqref{eq:two-squares}.
The values of \(T,\varphi,\mathcal A\) stay fixed, while \(z\) changes
by \(\lambda(x)w\). Thus \(L(T(x,y),w)=0\) for general \(x\)
and hence for all \(x,y\) and all \(w\in K\).
Take \(w=(T(x,y))_K\). Since \(L(U,K)=0\), we get \(w^2=0\).
This proves that \(T(x,y)\in U\).
\end{proof}

\begin{proof}[Proof of Proposition~\ref{prop:plane-recovered}]
At a general point we now have \(\im T\subset U\) by
Lemma~\ref{lem:splitting}. The remaining hypotheses of
Proposition~\ref{prop:common-line} follow from \eqref{eq:potential}
and Lemmas~\ref{lem:tangent}, \ref{lem:endpoint-linear}
and~\ref{lem:two-squares}. Its first assertion gives
\(L(U,V)\subset S^2U\). Since \(U\) contains the nonzero torsion
image, Proposition~\ref{prop:compact} forces \(U=V\).
The second assertion gives one line \({\mathbb C}a\), independent of
\(x,y\), such that for general \(P=\Span{x,y}\)
\[
          \mathcal W_P=\Span{Ex,Ey,T(x,y)}\subset P+{\mathbb C}a .
\]
The left side has dimension three, so equality holds.
\end{proof}

\vspace{0.3cm}

\appendix
\addtocontents{toc}{\protect\smallskip}
\section{Subspaces preserved by the curvature}\label{sec:compact}

We return to the Hermitian manifold and prove property (i) of
Section~\ref{sec:metric}. Recall that \(L(u,v)+L(v,u)=2uv\).
For a subspace \(I\subset V\), the inclusion \(L(I,V)\subset S^2I\)
says that putting just the first argument in \(I\) forces both
output factors to lie in \(I\). We use compactness to exclude
such subspaces at general points.

\begin{proposition}\label{prop:compact}
Let \((M^n,g)\) be compact and connected with constant Chern holomorphic
sectional curvature \(c\ne0\), and let \(n\ge2\).
At each point \(x_0\) outside a proper real analytic subset of \(M\),
the only subspaces \(I\subset V=T^{1,0}_{x_0}M\) satisfying
\[
                         L(I,V)\subset S^2I
\]
are \(0\) and \(V\).
\end{proposition}

We keep these hypotheses on \(M\) throughout this appendix.
The proof compares two connections on \(\mathcal V=T^{1,0}M\).
For the first, a characteristic form of top degree is a nonzero
constant times the volume form. If proper nonzero subspaces \(I\)
occur on a set of positive volume, they give a subbundle whose
orthogonal complement \(K\) is holomorphic. We use \(K\) to construct
a second connection for which the same characteristic form vanishes.
The contradiction comes from integrating over \(M\).

We use the proposition in Appendix~\ref{sec:inject} and in the
proofs of Propositions~\ref{prop:no-preserve} and~\ref{prop:plane-recovered}.

\vspace{0.1cm}

\subsection{A nonzero characteristic number}

The curvature equation determines the part of \(R\) symmetric
in the two holomorphic and the two barred indices.
We first symmetrize the holomorphic indices by changing the connection.
Set
\[
 \widehat\nabla_u x=\nabla_u x-\tfrac12T(u,x),\qquad
 \widehat\nabla''=\bar\partial
\]
for \(u,x\) of type \((1,0)\). In holomorphic coordinates this
averages the two orders of the lower indices of the Christoffel symbols.
Differentiating in a barred direction gives the mixed curvature
\begin{equation}
 \widehat R(u,\bar Y)x
  =\tfrac12\big(R(u,\bar Y)x+R(x,\bar Y)u\big).
 \label{eq:symmetrized-curvature}
\end{equation}

For a matrix \(\Omega\) of two-forms, let
\(h_n(\Omega)=[s^n]\det(\Id-s\Omega)^{-1}\) be the complete
homogeneous symmetric polynomial of degree \(n\). This choice
allows us to use the determinant average of
Section~\ref{sec:determinant}. In a unitary coframe let
\(\beta=\sum_j\varphi^j\wedge\bar\varphi^j\) and \(\omega=\mathrm i\beta\).

\begin{lemma}\label{lem:characteristic-number}
For the full curvature of \(\widehat\nabla\) we have
\[
 h_n\!\left(\frac{\mathrm i \Omega_{\widehat\nabla}}{2\pi}\right)
   =\binom{2n}{n}\left(\frac{c}{4\pi}\right)^n\omega^n .
\]
Consequently \(\int_M h_n(\mathrm i\Omega/(2\pi))\ne0\)
for the curvature \(\Omega\) of any complex connection on \(\mathcal V\).
\end{lemma}

\begin{proof}
Since \(\widehat\nabla''=\bar\partial\), the \((0,2)\) part of
the curvature vanishes. A product of \(n\) entries with even one
\((2,0)\) factor has holomorphic degree greater than \(n\). Hence
only the matrix \(\widehat R\) of mixed curvature forms contributes.

For the standard complex Gaussian \(z\) of Lemma~\ref{lem:gaussian},
\[
      \mathbb E\big[(\bar z^{\,T}\widehat R z)^n\big]=n!\,h_n(\widehat R).
\]
Indeed, the entries of \(\widehat R\) commute. Pairing the \(n\)
copies of \(z\) with the \(n\) copies of \(\bar z\) gives a sum over
permutations in which a cycle of length \(k\) contributes
\(\operatorname{tr}(\widehat R^k)\). The exponential generating
function of the moments is therefore
\(\exp(\sum_{k\ge1}s^k\operatorname{tr}(\widehat R^k)/k)
=\det(\Id-s\widehat R)^{-1}\).

To evaluate the same moment, take \(\mathcal P\) and its Jacobian
\(\mathsf M\) from Section~\ref{sec:determinant} for the map \(L\)
of \eqref{eq:potential}. By conjugate symmetry of the Chern curvature
and \eqref{eq:symmetrized-curvature},
\[
 c\mathcal P_j(z)=\tfrac12\sum_{i,k,\ell}
       \widehat R_{i\bar j k\bar\ell}z_i z_k\bar z_\ell .
\]
Differentiation in \(z_i\) gives equal contributions from the two
holomorphic slots. Thus the coefficient of
\(\varphi^i\wedge\bar\varphi^j\) in \(\bar z^{\,T}\widehat R z\)
is \(c\mathsf M_{ji}(z)\). Taking the top power and applying
Lemma~\ref{lem:gaussian}, we obtain
\[
 n!\,h_n(\widehat R)=c^n\mathbb E(\det\mathsf M)\,\beta^n
 =2^{1-n}\frac{(2n-1)!}{(n-1)!}c^n\beta^n.
\]
Multiplication by \((\mathrm i/(2\pi))^n/n!\) gives the formula.
Its integral is nonzero for either sign of \(c\), since \(\omega^n\)
is a positive volume form. Chern--Weil transgression and Stokes'
theorem give independence of the connection.
\end{proof}

\vspace{0.1cm}

\subsection{From a subspace to a subbundle}
We first show that solutions of \(L(I,V)\subset S^2 I\) of a fixed
dimension fit together. For any solution \(I\) let \(q:V\to V/I\)
be the quotient. The projection \(S^2q\) kills \(L(u,v)\) if
\(u\in I\), and also if \(v\in I\) by \(L(u,v)+L(v,u)=2uv\).
Hence
\[
             L_q(qu,qv)=(S^2q)L(u,v),\qquad L_q(a,a)=a^2
\]
defines a bilinear map on the quotient with the same diagonal identity.

\begin{lemma}\label{lem:subbundle}
Fix \(0<r<n\). At each point there is at most one \(r\)-dimensional
subspace \(I\subset V\) with \(L(I,V)\subset S^2I\).
The points where it exists form a real analytic subset of \(M\).
If this subset has positive volume, it is all of \(M\), and these
subspaces form a real analytic subbundle of \(\mathcal V\).
\end{lemma}
\begin{proof}
At a given point any two solutions are nested. Otherwise we could
choose \(u\in I\setminus I'\) and \(v\in I'\setminus I\), giving
\(2uv=L(u,v)+L(v,u)\in S^2I+S^2I'\). Modulo \(I\cap I'\),
the images of \(I,I'\) meet only at zero, so their symmetric squares
cannot contain the nonzero mixed product of the two images.
This proves uniqueness in dimension \(r\).

The existence locus is closed by compactness of the Grassmannian.
By the same compactness and uniqueness, solutions near a point of
this locus must stay close to the solution there. In a Grassmannian
chart we now linearize \(L(I,V)\subset S^2I\) with \(L\) fixed.
Let \(\sigma:I\to V/I\) be in the kernel of the linearization.
When a product of two vectors in \(I\) varies, each term of its
derivative retains a factor in \(I\). Projecting both output factors
in the linearized equation gives
\[
                       L_q(\sigma u,qv)=0
                    \qquad (u\in I,\ v\in V).
\]
Taking \(qv=\sigma u\) gives \((\sigma u)^2=0\), hence \(\sigma=0\).

The derivative in the subspace variables is therefore injective.
Since \(L\) is real analytic by Section~\ref{sec:analytic}, the
implicit function theorem applied to an invertible minor yields
a real analytic candidate for \(I\). Substitution into the remaining
equations gives local defining equations for the existence locus.
The same argument works for holomorphic parameters on the
complexification. A real analytic subset of positive volume in
connected \(M\) is all of \(M\), and the local choices of \(I\)
then agree by uniqueness.
\end{proof}

The next step is differential. We use the transport equation to
show that \(I\) contains the entire torsion image \(\mathcal T\).
\begin{lemma}\label{lem:invariant}
Let \(I\) be a real analytic subbundle of \(\mathcal V\) over an open
set, with \(0<\rank I<n\) and \(L(I,V)\subset S^2I\) at each point.
Then \(\nabla'I\subset I\), \(T(V,V)\subset I\) and \(\nabla'\cross\)
takes values in \(S^2I\).
\end{lemma}
\begin{proof}
For a section \(u\) of \(I\), differentiate \(L(u,x)\in S^2I\)
in direction \(p\) and project both output factors. As in the proof
above, the derivative of a section of \(S^2I\) projects to zero.
By \eqref{eq:transport},
\[
 -2L_q(q\nabla'_p u,qx)
   =L_q(qT(u,p),qx)+L_q(qT(u,x),qp).
\]
First take \(x\in I\). We get \(L_q(qT(u,x),qp)=0\) for every \(p\),
so \(T(I,I)\subset I\) by the diagonal identity. Taking \(p\in I\)
and varying \(x\) now gives \(\nabla'_I I\subset I\).

It follows that we can differentiate \(L(u,x)\in S^2I\) along \(u\)
without leaving \(S^2I\). Subtracting the terms from differentiating
\(u,x\) gives
\[
     (\nabla'_u L)(u,x)=L(T(u,x),u)\in S^2I
\]
by \eqref{eq:transport}. Adding \(L(u,T(u,x))\) gives
\(2uT(u,x)\in S^2I\), so \(T(I,V)\subset I\).

The projected equation now gives \(\nabla'I\subset I\) in all
directions. Thus \((\nabla'_p L)(u,x)\in S^2I\) for arbitrary \(p\).
In \eqref{eq:transport} the only term still to be placed in \(S^2I\)
is \(L(T(p,x),u)\). Adding \(L(u,T(p,x))\) as before yields
\(T(V,V)\subset I\). For these inclusions compare
\cite[Proposition~8.8]{QT}.

Every term on the right of \eqref{eq:transport} now has first
argument in \(I\), even when both arguments of \(L\) on the left
are arbitrary. Thus \(\nabla'\cross=2c\nabla'L\) takes values in \(S^2I\).
\end{proof}

\vspace{0.1cm}

\subsection{Curvature along the orthogonal complement}
In the setting of Lemma~\ref{lem:invariant}, let \(K=I^\perp\).
We show that for \(u\in K\) the curvature \(\widehat R(u,\bar Y)\)
depends on \(\bar Y\) only through the restriction to \(K\) of the
covector \(\xi_Y(x)=(x,Y)\).

Use the metric induced from \(V\otimes V\) on \(S^2V\), and the metric
on \(\Lambda^2V\) for which increasing pairs from a unitary basis
are orthonormal. With these conventions put
\[
    G(u,x)=\cross^*(ux)-c\,u\wedge x \qquad (u\in K,\ x\in V).
\]
We write \(\iota_\xi(a\wedge b)=\xi(a)b-\xi(b)a\).

\begin{lemma}\label{lem:mixed}
The subbundle \(K\) is holomorphic, and
\(G:K\otimes\mathcal V\to\Lambda^2K\) is a holomorphic bundle map.
We have
\begin{equation}
 \begin{aligned}
 G(u,v)-G(v,u)&=-2c\,u\wedge v &&(u,v\in K),\\
 \widehat R(u,\bar Y)x
    &=c\,\xi_Y(u)x+\tfrac12\iota_{\xi_Y}G(u,x) &&(u\in K).
 \end{aligned}\label{eq:mixed}
\end{equation}
\end{lemma}
\begin{proof}
By metric compatibility, \(\nabla'I\subset I\) implies that
\(\nabla''=\bar\partial\) preserves \(K\), so \(K\) is holomorphic.
Since \(\nabla'\cross\) takes values in \(S^2I\), its adjoint
\(\nabla''\cross^*\) vanishes on \(KV\). This proves holomorphicity of \(G\).

For \(v\in I\) we have \(\cross(p,v)-2cpv\in S^2I\) by
\eqref{eq:potential} and \(L(v,p)\in S^2I\). Hence
\[
 (\cross^*(ux),p\wedge v)=(ux,\cross(p,v))
     =c(u,p)(x,v)=(c\,u\wedge x,p\wedge v).
\]
The subtraction in \(G\) therefore makes \(G(u,x)\) orthogonal to
\(V\wedge I\), giving \(G(u,x)\in\Lambda^2K\).

The first identity in \eqref{eq:mixed} follows from symmetry of \(uv\).
Symmetrizing \eqref{eq:curv} as in \eqref{eq:symmetrized-curvature}
leaves the terms \(c(\xi_Y(u)x+\xi_Y(x)u)/2\) and
\(\iota_{\xi_Y}\cross^*(ux)/2\). Substituting
\(\cross^*(ux)=G(u,x)+c\,u\wedge x\) gives the second identity.
\end{proof}

\vspace{0.1cm}

\subsection{Eliminating a barred covector}
Suppose that \(K\) has rank \(k\). A nonzero product of \(n\)
mixed curvature entries must use all \(k\) holomorphic directions
of \(K\). By \eqref{eq:mixed} their barred covectors lie in a space
of dimension \(k\). It suffices to lower this dimension by one.
The following criterion explains how a change of connection does this.

\begin{lemma}[A trace criterion]\label{lem:covectors}
Let \(\mathcal E\) be a holomorphic bundle on a compact connected
complex \(n\)-manifold, and let \(D\) be a connection on
\(\mathcal E\) with \(D''=\bar\partial\). Let \(K\subset T^{1,0}M\)
be a holomorphic subbundle of rank \(k>0\). Suppose that
\[
 \Omega_D(u,\bar Y)=\mathcal R_{\theta_Y}(u)\qquad (u\in K),
\]
where \(\theta_Y=\theta(\bar Y)\) for a \(K^*\)-valued
\((0,1)\)-form \(\theta\), and
\(\mathcal R:K^*\otimes K\to\operatorname{End}\mathcal E\)
is holomorphic. If a smooth section \(b\) of \(K^*\) and a
holomorphic endomorphism \(A\) of \(K\) satisfy
\[
       \bar\partial_{\bar Y}b=-\theta_Y\circ A,\qquad
                       \operatorname{tr}A\ne0,
\]
then \(\mathcal E\) admits a connection for which every product
of \(n\) curvature entries vanishes.
\end{lemma}
\begin{proof}
The coefficients of the characteristic polynomial of \(A\) are
holomorphic functions on a compact connected manifold, hence
constant. Choose a nonzero eigenvalue \(\mu\).
Extend \(u\mapsto\mathcal R_b(u)/\mu\) from \(K\) to a smooth
endomorphism-valued \((1,0)\)-form \(\Psi\). For \(u\in K\),
holomorphicity of \(K\) and \(\mathcal R\) gives
\begin{equation}
  \Omega_{D-\Psi}(u,\bar Y)
  =\Omega_D(u,\bar Y)+(\bar\partial_{\bar Y}\Psi)(u)
  =\mathcal R_{\theta_Y\circ(\Id-A/\mu)}(u).
  \label{eq:corrected-curvature}
\end{equation}
Since \((D-\Psi)''=\bar\partial\), only mixed entries can contribute
to a product of \(n\) curvature entries. In an adapted frame each
nonzero term would use all \(k\) directions of \(K\). The corresponding
\(k\) barred covectors lie in a space of dimension at most
\(\rank(\Id-A/\mu)<k\), so their wedge product vanishes.
\end{proof}

The proof needs only one nonzero eigenvalue. Thus, if a Chern
number of top degree is nonzero, any holomorphic \(A\) for which
\(\theta\circ A\) is \(\bar\partial\)-exact must be nilpotent.

We apply the criterion to \(D=\widehat\nabla\) on \(\mathcal V\).
By \eqref{eq:mixed} we may take
\[
 \theta_Y=\xi_Y|_K,\qquad
 \mathcal R_\eta(u)x=c\,\eta(u)x+\tfrac12\iota_\eta G(u,x).
\]
We obtain \(b\) by tracing covariant derivatives in directions
transverse to a holomorphic subbundle of \(K\). For a line bundle
the trace is on \(\mathcal V/K\), and the issue is whether the
derivative descends to this quotient. For \(k\ge2\), \(G\) itself
gives a holomorphic splitting that allows us to take two traces.

\vspace{0.1cm}

\subsection{The trace transverse to a line}
\begin{lemma}\label{lem:line-case}
Under the hypotheses of Proposition~\ref{prop:compact}, let \(I\)
be a real analytic subbundle of \(\mathcal V\) over \(M\)
with \(L(I,V)\subset S^2I\) at each point. If \(K=I^\perp\) is a line
bundle, then some complex connection on \(\mathcal V\) has vanishing
top form \(h_n(\mathrm i\Omega/(2\pi))\).
\end{lemma}
\begin{proof}
For a local holomorphic generator \(Z\) of \(K\) we have
\(\widehat R(Z,\bar Y)=c\,\xi_Y(Z)\Id\) since \(\Lambda^2K=0\).
To trace \(X\mapsto\widehat\nabla_XZ\) on \(Q=\mathcal V/K\),
we first show that \(\widehat\nabla_ZZ\in K\).

\smallskip\noindent\emph{The two derivatives of \(Z\).}
Write \(q:\mathcal V\to Q\) for the quotient, give \(Q\) the
quotient metric, and put
\[
 A X=\nabla_X Z,\qquad B X=\widehat\nabla_X Z,\qquad
 N=B-A=\tfrac12 T(Z,\cdot),\qquad S=qA,\qquad F=qB .
\]
Symmetry in the holomorphic slots of \(\widehat R\) gives the
first of the two identities
\[
 (\bar\partial_{\bar Y}B)X=-c\,\xi_Y(Z)X,\qquad
 (\bar\partial_{\bar Y}A)X=-R(X,\bar Y)Z .
\]
By Lemma~\ref{lem:invariant}, \((NX,Z)=0\). Differentiating for
holomorphic \(X\) and using \eqref{eq:symmetrized-curvature} gives
\[
 (R(Z,\bar Y)X,Z)=c(Z,Y)(X,Z)+(NX,AY).
\]
Taking adjoints yields
\(R(Y,\bar Z)Z=c(Y,Z)Z+N^*AY\).
The map on the left is \(2c|Z|^2\Id-R(Z,\bar Z)\), hence self-adjoint.
Thus \(N^*A\) is self-adjoint. Since \(q^*q\) projects orthogonally
off \(K\) and \(N^*K=0\), it follows that
\[
                       F^*S=S^*S+N^*A=S^*F .
\]

\smallskip\noindent\emph{Descent to the quotient.}
In holomorphic frames differentiate by
\(\delta=-(c|Z|^2)^{-1}\bar Z\). The curvature formulas imply
\[
           \delta F=q,\qquad \delta q=0,\qquad \delta S=C S ,
\]
where \(C\) is induced on \(Q\) by \(N^*/(c|Z|^2)\), since \(N^*K=0\).
Thus the rows of \(S\) differentiate into their own span, while
the derivatives of the rows of \(F\) are the rows of \(q\).

To compare these row spaces, let \(r=n-1\) and form the column of
\(n\)-forms
\[
 \Xi(t)=(F_1+tq_1)\wedge\cdots\wedge(F_r+tq_r)\wedge S ,
\]
where the subscripts denote rows. We have \(\Xi(0)=0\).
Indeed, wherever \(F\) is onto, \(F^*S=S^*F\) implies \(S\ker F=0\)
by injectivity of \(F^*\). Elsewhere the rows of \(F\) are dependent.
Now \(\delta\Xi=\partial_t\Xi+C\Xi\). Starting with the constant
term, comparison of successive coefficients gives \(\Xi(t)=0\).
The leading coefficient says that every row of \(S\) lies in the span
of the rows of \(q\). Thus \(S\) kills \(\ker q=K\), and
\(FZ=SZ=0\) since \(NZ=0\).

Consequently \(F\) induces an endomorphism of \(Q\). Its trace
\(b(Z)\) is tensorial in \(Z\) since \(q\) kills the term
differentiating a multiplier of \(Z\). Taking the trace on \(Q\) in
\(\bar\partial_{\bar Y}F=-c\,\xi_Y(Z)q\) gives
\((\bar\partial_{\bar Y}b)(Z)=-c(n-1)\xi_Y(Z)\).
Apply Lemma~\ref{lem:covectors} with \(A=c(n-1)\Id_K\).
\end{proof}

\vspace{0.1cm}

\subsection{Two transverse traces in higher rank}
\begin{lemma}\label{lem:rank-two-case}
Under the hypotheses of Lemma~\ref{lem:mixed} on \(M\), if
\(2\le k=\rank K<n\), some complex connection on \(\mathcal V\)
has vanishing top form \(h_n(\mathrm i\Omega/(2\pi))\).
\end{lemma}
\begin{proof}
We first obtain a holomorphic direct summand of \(\mathcal V\)
contained in \(K\). In a local holomorphic frame \(e_i\) of \(K\)
with dual \(e^i\), put
\[
      Bx=\sum_{i=1}^k\iota_{e^i}G(e_i,x),\qquad
      g_{ij}=(e^i\wedge e^j)G(e_i,e_j).
\]
Contraction defines a global holomorphic map \(B:\mathcal V\to K\).
By \eqref{eq:mixed}, \(g_{ij}+g_{ji}=-2c\) for \(i\ne j\).
Thus \(\operatorname{tr}B=\sum_{i,j}g_{ij}=-ck(k-1)\ne0\).
Viewed as an endomorphism of \(\mathcal V\), \(B\) has constant
characteristic polynomial by compactness. For a nonzero eigenvalue
its spectral projection is a polynomial in \(B\) with zero constant
term. The generalized eigenspace is therefore a holomorphic
summand \(\mathcal H\subset K\).

Write
\[
 \mathcal V=\mathcal H\oplus\mathcal J,\qquad
 K=\mathcal H\oplus\mathcal E,\qquad \mathcal E=K\cap\mathcal J .
\]
Let \(P_{\mathcal H},P_{\mathcal J}\) be the holomorphic projections.
For \(u\in K\) put
\[
 b(u)=\operatorname{tr}_{\mathcal J}
       \big(x\longmapsto P_{\mathcal J}\widehat\nabla_x(P_{\mathcal H}u)\big)
       +\operatorname{tr}_{\mathcal H}
       \big(x\longmapsto P_{\mathcal H}\widehat\nabla_x(P_{\mathcal J}u)\big).
\]
Each projection kills the derivative of a scalar multiplier, so
\(b\) is a section of \(K^*\). In a holomorphic frame, symmetry of
\(\widehat R\) shows that \(-(\bar\partial_{\bar Y}b)(u)\) is
given by the same two traces with the covariant derivatives replaced
by \(\widehat R(P_{\mathcal H}u,\bar Y)x\) and
\(\widehat R(P_{\mathcal J}u,\bar Y)x\), respectively. Both projected
vectors lie in \(K\), so \eqref{eq:mixed} expresses the result as
\(\xi_Y(Au)\) with \(A\) a holomorphic endomorphism of \(K\).
Indeed the coefficients of \(\xi_Y|_K\) involve only \(c,G\)
and the projections.

To compute \(\tr A\), take an adapted frame whose first
\(r=\rank\mathcal H\) vectors span \(\mathcal H\) and whose next
\(k-r\) span \(\mathcal E\). For \(i\le r<j\le k\) the two traces
together contribute
\[
                 c+\tfrac12g_{ij}+c+\tfrac12g_{ji}=c.
\]
For \(i\le r\) and \(j>k\) only the scalar term of the first trace
contributes, since contraction of \(G\) takes values in \(K\).
The contribution is again \(c\). Thus \(\tr A=cr(n-r)\ne0\),
and Lemma~\ref{lem:covectors} applies.
\end{proof}

\begin{proof}[Proof of Proposition~\ref{prop:compact}]
For \(0<r<n\) the locus admitting an \(r\)-dimensional subspace
\(I\) with \(L(I,V)\subset S^2I\) is real analytic by
Lemma~\ref{lem:subbundle}. If it had positive volume, the lemma
would give such a subbundle \(I\) over all of \(M\).
By Lemmas~\ref{lem:invariant} and~\ref{lem:mixed}, \(K=I^\perp\)
is holomorphic and the mixed curvature satisfies \eqref{eq:mixed}.
According to the rank of \(K\), Lemma~\ref{lem:line-case}
or~\ref{lem:rank-two-case} gives a connection on \(\mathcal V\)
with vanishing top form, contradicting
Lemma~\ref{lem:characteristic-number}. Thus the union of these
finitely many loci has volume zero and is a proper real analytic
subset of \(M\).
\end{proof}

\vspace{0.3cm}

\section{Injectivity on a general two-plane}\label{sec:inject}

For \(P=\Span{x,y}\), the curvature equations place the squares of
the first variations in \(\mathcal L_P=L(V,x)+L(V,y)\).
To recover the variations from their squares, we show that the two
columns in a representation \(L(a,x)+L(b,y)\) are unique. We now prove property (ii)
of Section~\ref{sec:metric}.

\begin{proposition}\label{prop:inject}
Assume the hypotheses of Proposition~\ref{prop:compact} and
\(n\ge3\). At a general point where \(T\ne0\) and for a general
two-plane \(P\subset V\), the map \(L:V\otimes P\to S^2V\) is injective.
\end{proposition}

Lemma~\ref{lem:projection} leaves room for just one independent
relation between the columns. We will see that such a relation for
general \(P\) forces either a proper subspace preserved by \(L\),
or a symmetry of \(L\) which puts \(T(x,y)\) in \(\Span{x,y}\)
for every pair. Proposition~\ref{prop:compact} rules out the first
possibility at a general point. We treat the second by first considering
torsion that always lies in the initial plane.

\vspace{0.1cm}

\subsection{When torsion lies in the initial plane}
We call the torsion \emph{vectorial} if
\(T(x,y)=\alpha(x)y-\alpha(y)x\) for a one-form \(\alpha\).
This is equivalent to \(T(x,y)\in\Span{x,y}\) for every pair.
Indeed, for \(x\ne0\) the induced map of \(T_x\) on \(V/{\mathbb C}x\)
then preserves every line. Its scalar is
\(\alpha(x)=\tr(T_x)/(n-1)\), and interchanging \(x,y\)
gives the other coefficient.

\begin{lemma}\label{lem:conformal}
Let \(H=c\ne0\) and \(n\ge2\). For \(n=2\) assume in addition
that \(M\) is compact and connected. If the torsion is vectorial on
an open set, then it vanishes there.
\end{lemma}
\begin{proof}
We prove \(\nabla'_p\alpha=-2\alpha(p)\alpha\).
For \(n=2\), Lemma~\ref{lem:surface} gives this identity
unless \(L(I,V)\subset S^2I\) for a line \(I\).
Proposition~\ref{prop:compact} excludes such a line at general points,
and the identity extends by continuity.

For \(n\ge3\) we can use three independent vectors in
\eqref{eq:cyclic}. The cyclic sum of \(T(T(p,x),y)\) vanishes
for vectorial torsion, so comparison of the coefficients of
\(p,x,y\) gives symmetry of \(\nabla'\alpha\).
Put \(\beta=\nabla'\alpha+\tfrac12\alpha\otimes\alpha\).
For \(p=x,y\) we have \(k_p=\beta(p,x)y-\beta(p,y)x\).
Substitution into \eqref{eq:pure} gives
\[
 \tfrac32 T(x,y)^2=2\beta(x,y)xy-\beta(y,y)x^2-\beta(x,x)y^2 .
\]
The coefficient of \(y^2\) gives
\(\beta(x,x)=-\tfrac32\alpha(x)^2\), proving the claim by polarization.

Thus in both cases \(\nabla'_pT=-2\alpha(p)T\). Since
\(T_x^2=\alpha(x)T_x\), we obtain
\((\nabla'_xT)(x,\cdot)+2T_x^2=0\) for every \(x\).
This is the same condition \(J=0\) as on the three-dimensional
leaves in Section~\ref{sec:test}. Proposition~\ref{prop:repeated}
rules it out on any open set where \(T\ne0\).
\end{proof}

\vspace{0.1cm}

\subsection{Relations between the two columns}
For a subspace \(U\subset V\), write
\(K_U=\ker(L|_{V\otimes U})\) and \(\mathcal L_U=L(V,U)\).
If \(U\) is a general \(k\)-plane and \(Q\) is a general complement,
Lemma~\ref{lem:projection} gives surjectivity onto \(S^2V/S^2Q\),
a space of dimension \(kn-\binom{k}{2}\). Counting dimensions yields
\begin{equation}\label{eq:kernel-bound}
       \dim K_U+\dim(\mathcal L_U\cap S^2Q)=\binom{k}{2}.
\end{equation}
In particular, \(K_P\) has dimension at most one for a general
two-plane. If there is a relation, we collect its first factors
as \(P\) varies.

\begin{lemma}\label{lem:kernel-symmetry}
Let \(V\) be a complex vector space of dimension \(n\ge3\), and
let \(L:V\times V\to S^2V\) be bilinear with \(L(v,v)=v^2\).
Suppose \(K_P\ne0\) for a general two-plane \(P\). Let \(I\) be the
smallest subspace with \(K_P\subset I\otimes P\) for general \(P\).
Then \(L(I,V)=S^2I\). If \(I=V\), there is an invertible
\(\Theta\in\operatorname{End}(V)\) such that
\[
                         L(\Theta x,y)=L(\Theta y,x).
\]
\end{lemma}
\begin{proof}
Taking \(k=1,2\) in \eqref{eq:kernel-bound} shows that
\(L_x=L(\cdot,x)\) is injective for general \(x\), and that
\(K_{\Span{x,y}}\) is a line for general \(x,y\). Write a generator as
\[
     a\otimes y-b\otimes x,\qquad L(a,y)=L(b,x).
\]
Both coefficients are nonzero. Write
\([a]=[a_x(y)]\), so that \([b]=[a_y(x)]\).
These directions are rational by minors. The vectors \(a_x(y)\)
for general pairs span \(I\). Put \(r=\dim I\).

\smallskip\noindent\emph{When one fixed \(x\) suffices.}
Suppose first that for fixed general \(x\) the \(a_x(y)\)
already span \(I\). Choose general \(y_1,\ldots,y_r\) so that
\(a_i=a_x(y_i)\) form a basis of \(I\). Near \(y_i\) choose a
local generator with coefficients \(a(y),b(y)\) in \(I\) and
\(a(y_i)=a_i\). Differentiating \(L(a(y),y)=L(b(y),x)\) gives
\[
                    L(a_i,V)\subset L(I,x)+L(I,y_i).
\]
Start with \(L(I,x)\) and add the spaces \(L(a_i,V)\) in order.
At step \(i\), every \(L(a_j,y_i)\) with \(j<i\) is already
present and \(L(a_i,y_i)\in L(I,x)\). Thus
\[
            \dim L(I,V)\le r+\sum_{i=1}^r(r-i)=\dim S^2I.
\]
Polarization gives \(S^2I\subset L(I,V)\), proving equality.
Moreover, the map \(L(a_1,\cdot)\) modulo \(L(I,x)\) vanishes
on both \(x\) and \(y_1\), so it adds at most \(n-2\) dimensions.
If \(r=n\), the inequality above would therefore be strict.
Thus \(I\) is proper in this case.

\smallskip\noindent\emph{Varying \(y\) in a pencil.}
We claim that the preceding case applies whenever
\([a_x(y)]\) varies with \(y\) for general \(x\). For a general triple
\(x,y,z\), take the coefficient of \(y\) in the second factor of
\(K_{\Span{x,y,z}}\). By \eqref{eq:kernel-bound} with \(k=3\),
its image has dimension at most two, since the line
\(K_{\Span{x,z}}\) maps to zero. This image contains
\(a_x(y+t z)\) for general \(t\), by the relation for \(x,y+t z\).
At zero and infinity the limiting directions are \([a_x(y)]\) and
\([a_x(z)]\), since rescaling the second vector preserves its coefficient
line. By assumption these directions are distinct, so the image is
\(\Span{a_x(y),a_x(z)}\). It also contains \(a_z(y)\), by the
relation for \(y,z\). Thus for fixed general \(x\), the span from
varying the second vector contains \(a_z(y)\) for general \(y,z\).
This proves the claim.

\smallskip\noindent\emph{A symmetry of \(L\).}
We are left with \([a_x(y)]=[a(x)]\) for general pairs.
The map \([a(x)]\) is nonconstant, since a constant direction
was covered by the first case. For fixed general \(x\),
\(L(a(x),V)\subset I_x\), and the linear map
\[
                  y\longmapsto L_x^{-1}L(a(x),y)
\]
represents \([a(y)]\) and has rank at least two. Choose one such
representative \(\Theta\). For each general \(x\), the map
\(y\mapsto L_x^{-1}L(\Theta x,y)\) is proportional to \(\Theta\).
Indeed, two linear representatives of a nonconstant projective map
have the same proportionality factor on vectors with independent
images, by evaluating on their sum. Evaluation at \(y=x\) fixes
the factor as one, giving the claimed symmetry by bilinearity.

Now \(I=\im\Theta\), and \(L(\Theta x,y)\) descends by symmetry
in both variables to \(V/\ker\Theta\). Thus
\(\dim L(I,V)\le\dim S^2I\). As before, polarization gives equality
of the spaces. When \(I=V\), the map \(\Theta\) is invertible.
\end{proof}

\vspace{0.1cm}

\subsection{The two possible planes of square directions}
\begin{proof}[Proof of Proposition~\ref{prop:inject}]
Work at a point where Proposition~\ref{prop:compact} excludes
proper nonzero preserved subspaces. If \(K_P\ne0\) for general \(P\),
Lemma~\ref{lem:kernel-symmetry} gives an invertible \(\Theta\).
Its symmetry defines a linear map \(G:S^2V\to S^2V\) by
\(G(xy)=L(\Theta x,y)\). Since \(G((\Theta^{-1}v)v)=v^2\), the
map \(G\) is surjective and hence invertible. Thus
\[
 G^{-1}L(a,b)=(\Theta^{-1}a)b,\qquad G^{-1}\mathcal L_P=PV,\qquad
 2G^{-1}(uv)=(\Theta^{-1}u)v+(\Theta^{-1}v)u .
\]
Consequently \(v^2\in\mathcal L_P\) precisely when
\((\Theta^{-1}v)v\) vanishes in \(S^2(V/P)\), that is,
\[
                    Z_P=\mathbb P(P)\cup\mathbb P(\Theta P).
\]
We use the initial tangents of the variation curves to show that
\(T(x,y)\) always lies in the first plane.

For any independent \(x,y\) let \(P=\Span{x,y}\). Applying
\(G^{-1}\) to \eqref{eq:pure} gives
\[
     \tfrac32(\Theta^{-1}T(x,y))T(x,y)
               =(\Theta^{-1}k_y)x-(\Theta^{-1}k_x)y .
\]
The coefficient of \(t^3\) in \((w_x(t)y)^2\) is \(T(x,y)k_x/6\)
by \eqref{eq:w}. The reversed order gives \(T(x,y)k_y/6\), since
both factors change sign. Hence both products lie in \(\mathcal L_P\).

Suppose \(T(x,y)\notin P\). The displayed identity modulo \(P\)
gives \(\Theta^{-1}T(x,y)\in P\). Applying \(G^{-1}\) to the two
products and projecting again gives \(\Theta^{-1}k_x,\Theta^{-1}k_y\in P\).
The right side of the identity therefore lies in \(S^2P\), whereas
the left is the product of a nonzero vector in \(P\) with a vector
outside \(P\), up to a nonzero factor. This contradiction proves
that the torsion is vectorial at the point.

Finally, failure of injectivity for general \(P\) is real analytic
in the base point, by taking the coefficients of maximal minors in
plane coordinates. On any open set of failure with \(T\ne0\), the
argument above gives vectorial torsion at general points and hence
everywhere by continuity. Lemma~\ref{lem:conformal} excludes this,
proving the proposition.
\end{proof}

\vspace{0.3cm}

\section{The mixed curvature obstruction}\label{sec:repeated}

We now prove property (iii) of Section~\ref{sec:metric}. Recall that
\(J_x=(\nabla'_xT)(x,\cdot)+2T_x^2\). This operator vanishes in the
three-dimensional calculation of Theorem~\ref{thm:three} and for the
vectorial torsion of Lemma~\ref{lem:conformal}. It also occurs as
six times the coefficient of \(st\) in \(N_s(t)\) in the proof of
Lemma~\ref{lem:growth}. We show that vanishing in all directions
on an open set forces the metric to be K\"ahler there.

\begin{proposition}\label{prop:repeated}
Let \(n\ge2\) and \(H=c\ne0\). On a region where \(T\ne0\), the equation
\[
                  (\nabla'_xT)(x,\cdot)+2T_x^2=0
\]
cannot hold on a nonempty open set of points and directions.
\end{proposition}

We use the two types of derivatives separately. On the holomorphic
slice the equation forces \(T_x\) to act by a scalar on its own
image for every \(x\). This gives a projection onto the torsion
image \(\mathcal T\) and makes the torsion vectorial modulo \(\rad T\).
On the Hermitian manifold we then differentiate in a barred direction
and use the mixed curvature to exclude this form of \(T\).
The argument is local in every dimension.

\vspace{0.1cm}

\subsection{A projection onto the torsion image}
\begin{lemma}\label{lem:normal-form}
Suppose \(T\ne0\) and \(J_x=0\) for every \(x\) at each point of an
open set. Then
\begin{equation}
          T(x,y)^2=L(T_xT(x,y),y)-L(T_yT(x,y),x)
          \label{eq:binary-square}
\end{equation}
for all \(x,y\). After shrinking the open set there are a nowhere
vanishing \((1,0)\)-form \(\mu\) and a section \(e\) with \(\mu(e)=1\)
such that \(\Pi=T_e\) is a projection with \(\Pi e=0\), \(\mu\Pi=0\),
and
\[
 T(x,y)=\mu(x)\Pi y-\mu(y)\Pi x,\qquad
 \nabla'_p T=-2\mu(p)T .
\]
In particular \(\ker\mu=\mathcal T\oplus K\), where
\(\mathcal T=\im\Pi=\im T\) and \(K=\ker(\Pi|_{\ker\mu})=\rad T\).
\end{lemma}
\begin{proof}
\emph{The commutator of \(T_x\) and \(T_y\).}
By polarization and the cyclic identity we have
\begin{equation}\label{eq:repeated-full}
 (\nabla'_pT)(q,r)=-T_pT(q,r)-T(T_pq,r)-T(q,T_pr).
\end{equation}
Indeed the difference of the two sides vanishes for \(p=q\)
and is skew in \(q,r\), so it is alternating. Its cyclic sum
vanishes by \eqref{eq:cyclic}.

Take parallel fields \(x,y\) along the slice and write
\(D_p=\nabla'_p\), \(B=T_x\), \(A=T_y\), \(C=[B,A]\). The value
\(T(x,y)\) varies with the point. By \eqref{eq:repeated-full},
\[
\begin{aligned}
 D_x T(x,y)&=-2B T(x,y), & D_y T(x,y)&=-2A T(x,y),\\
 D_xB&=-2B^2, & D_xA&=-BA-AB-T_{T(x,y)} .
\end{aligned}
\]
We also have \(D_{T(x,y)}T(x,y)=C T(x,y)\).
Differentiating the first two identities gives
\([D_x,D_y]T(x,y)=-4C T(x,y)\), since \(D_xA-D_yB=-2T_{T(x,y)}\).
Flatness and the bracket \([e_x,e_y]=-e_{T(x,y)}\) give another value,
\(-D_{T(x,y)}T(x,y)=-C T(x,y)\). Thus \(C T(x,y)=0\).

\medskip\noindent\emph{Two derivatives of the square identity.}
The hypothesis gives \(k_x=-3B T(x,y)/2\) and
\(k_y=-3A T(x,y)/2\). Hence \eqref{eq:pure} becomes
\eqref{eq:binary-square}. We differentiate it first along the
geodesic of \(x\) and then, independently, in the vector \(y\)
at the initial point.

For the geodesic derivative we have
\[
 D_x(B T(x,y))=-4B^2T(x,y),\qquad
 D_x(A T(x,y))=-4AB T(x,y)
\]
since \(BA T(x,y)=AB T(x,y)\). The transport equation gives
\[
\begin{aligned}
 2(D_xL)(B T(x,y),y)
   &=-L(B^2T(x,y),y)-L(AB T(x,y),x)\\
   &\quad +L(T(x,y),B T(x,y)),\\
 (D_xL)(A T(x,y),x)&=-L(AB T(x,y),x).
\end{aligned}
\]
Putting \(N=L(B^2T(x,y),y)-L(AB T(x,y),x)\), we therefore obtain
\[
             -8 T(x,y)(B T(x,y))=-9N+L(T(x,y),B T(x,y)).
\]
At the initial point, take the coefficient of \(t\) in
\eqref{eq:binary-square} after replacing \(y\) by \(y+tT(x,y)\).
This gives
\[
                2 T(x,y)(B T(x,y))=N+L(B T(x,y),T(x,y)).
\]
By \(L(u,v)+L(v,u)=2uv\) we conclude that
\(N=L(T(x,y),B T(x,y))\). Substituting in the first identity gives
\[
        Q(T(x,y),B T(x,y))=0,\qquad Q(u,v)=L(u,v)-uv.
\]

\medskip\noindent\emph{The scalar action on the image.}
For fixed \(x\), the vectors \(T(x,y)\) fill \(\im B\). Polarizing
the last identity and using alternation of \(Q\), we get
\(Q(Bu,v)=Q(u,Bv)\) on this image. Thus \(Q(B^2u,u)=0\) for
\(u\in\im B\).

Differentiate \(Q(T(x,y),B T(x,y))=0\) along \(x\).
The derivatives of the arguments contribute zero by alternation
and the identity just proved. By \eqref{eq:transport},
\[
\begin{aligned}
 0&=2(D_xL)(T(x,y),B T(x,y))\\
  &=-(B T(x,y))^2+L(T(T(x,y),B T(x,y)),x)+L(B^2T(x,y),T(x,y)).
\end{aligned}
\]
On the other hand, \eqref{eq:binary-square} for the pair
\(x,T(x,y)\) gives
\[
 (B T(x,y))^2=L(B^2T(x,y),T(x,y))-L(T(T(x,y),B T(x,y)),x).
\]
Adding the two expressions for the square and using \(Q(B^2u,u)=0\)
gives \((Bu)^2=u(B^2u)\) for all \(u\in\im B\).
Projection modulo \(u\) gives \(Bu\in {\mathbb C}u\). Thus \(B\) preserves
every line of its image and acts there by a scalar.

\medskip\noindent\emph{Recovering the projection.}
Shrink the open set so that \(r=\rank T_x\) for general \(x\)
is constant. Taking the trace and extending by polynomiality gives
\[
              T_x^2=\mu(x)T_x,\qquad \mu(x)=\tr(T_x)/r .
\]
For \(x,y\in\ker\mu\), both \(T_x^2y\) and \(T_y^2x\) vanish,
so \eqref{eq:binary-square} gives \(T(x,y)=0\). In particular
\(\mu\) is nowhere zero. Choose a section \(e\) with \(\mu(e)=1\)
and put \(\Pi=T_e\). Then \(\Pi^2=\Pi,\ \Pi e=0\).
Expanding relative to \(V={\mathbb C}e\oplus\ker\mu\) gives
\[
                      T(x,y)=\mu(x)\Pi y-\mu(y)\Pi x .
\]
Thus \(\mathcal T=\im\Pi\) and \(\rank\Pi=r\), since \(\rank T_e\le r\)
and \(\im T_x\subset\im\Pi\) for every \(x\). Taking the trace
in \(y\) gives \(\mu\Pi=0\).

Substitution in \eqref{eq:repeated-full} gives
\(\nabla'_p T=-2\mu(p)T\). The projection \(\Pi\) splits
\(\ker\mu\) into \(\mathcal T\) and \(\ker\Pi\cap\ker\mu\), and the displayed
formula for \(T\) identifies the latter space with \(\rad T\).
\end{proof}

\vspace{0.1cm}

\subsection{A mixed derivative of the one-form}
The one-form in the normal form is a multiple of \(\tr T_x\).
Taking the trace in \(\nabla'_pT=-2\mu(p)T\) therefore gives
\(\nabla'_p\mu=-2\mu(p)\mu\). We record how its barred derivative
is related to the curvature.

\begin{lemma}\label{lem:mixed-form}
Let \(\alpha\) be a one-form of type \((1,0)\) with
\(\nabla'_p\alpha=-2\alpha(p)\alpha\), and define the endomorphism
\(S\) by
\[
                (Sa,q)=-\frac{1}{2c}(\nabla''_{\bar q}\alpha)(a).
\]
Then
\begin{equation}
 \frac{\alpha(R(p,\bar q)a)}{2c}
   =\big((\nabla'_p S)a+2\alpha(a)Sp+2\alpha(p)Sa,q\big).
 \label{eq:mixed-form}
\end{equation}
\end{lemma}
\begin{proof}
Commute the two covariant derivatives on \(\alpha\). Mixed torsion
vanishes and the curvature acts on the covector by \(-\alpha R\).
Differentiation of \(-2\alpha(p)\alpha(a)\) in the barred direction
gives the last two terms.
\end{proof}

\vspace{0.1cm}

\subsection{Passing to the quotient by the torsion kernel}
The normal form gives vectorial torsion modulo \(K=\rad T\). To use
\eqref{eq:mixed-form}, we differentiate this statement while
allowing \(K\) to vary.

\begin{lemma}\label{lem:projected}
Let \(H=c\ne0\), and let \(\mathcal T=\im T\) and \(K=\rad T\) have constant
rank on an open set where \(T\ne0\). There is no one-form \(\alpha\)
of type \((1,0)\) there satisfying
\[
  \nabla'_p T=-2\alpha(p)T,\qquad
  \ker\alpha=\mathcal T\oplus K,\qquad T(a,w)=\alpha(a)w\quad(w\in \mathcal T).
\]
\end{lemma}
\begin{proof}
The direct sum and the last identity give \(T(\ker\alpha,\ker\alpha)=0\).
Hence \(\alpha\) is nowhere zero. Taking the trace of \(T_a\) gives
\(\tr T_a=(\dim \mathcal T)\alpha(a)\), so \(\nabla'_p\alpha=-2\alpha(p)\alpha\).
The equation for \(\nabla'T\) also shows that \(\nabla'\) preserves
both \(\mathcal T\) and \(K\).

\smallskip\noindent\emph{Choosing a complement.}
At a fixed point choose any \(e\) with \(\alpha(e)=1\).
Extend it to a local section with \(\alpha(e)=1\) and
\(\nabla'_p e\in {\mathbb C}e\) at the point by normalizing a section with
zero covariant derivative there. Put \(U={\mathbb C}e+\mathcal T\) and let \(q_U\)
be projection onto \(U\) along \(K\). Then \(\nabla' q_U=0\)
at the chosen point.

For all \(p,a\) the difference
\[
                    T(p,a)-\alpha(p)a+\alpha(a)p
\]
belongs to \(K\), and it vanishes when \(p,a\in U\). If \(p,a\)
lie in \(U\) at the point and are extended with zero derivative
there, the barred derivative of the difference belongs to \(K\)
at the point. Indeed, a section of \(K\) vanishing at a point
has derivative in the same fibre, even if \(K\) is not holomorphic.
Thus, by \eqref{eq:curv} and \eqref{eq:potential}, for \(a,b\in U\)
\[
        (S^2 q_U)L(a,b)=ab+(q_U Sa)b-(q_U Sb)a ,
\]
where \(S\) is the endomorphism of Lemma~\ref{lem:mixed-form}.
This identity holds on the neighborhood with the varying \(U\).

\smallskip\noindent\emph{The holomorphic derivative.}
Differentiate along \(p\in U\) at the point, using \(\nabla' q_U=0\).
Substituting \(T(a,b)=\alpha(a)b-\alpha(b)a\) on \(U\) into
\eqref{eq:transport}, we obtain
\[
 \begin{aligned}
 &(q_U(\nabla'_p S)a)b-(q_U(\nabla'_p S)b)a\\
 &\qquad=\alpha(a)pb-\alpha(b)pa
        -\alpha(p)\big((q_U Sa)b-(q_U Sb)a\big).
 \end{aligned}
\]
An endomorphism \(A\) of \(U\) satisfying \((Aa)b=(Ab)a\)
for all \(a,b\) is scalar, as projection modulo \(a\) shows.
Consequently, for a one-form \(\delta\) on \(U\),
\begin{equation}
 q_U(\nabla'_p S)a=\alpha(a)p-\alpha(p)q_U Sa+\delta(p)a .
 \label{eq:projected-mixed}
\end{equation}

To determine the scalar term, alternate \eqref{eq:mixed-form}
in \(p,a\). Using \(R(p,\bar q)a-R(a,\bar q)p=-(\nabla''_{\bar q}T)(p,a)\)
and differentiating \(\alpha T=0\) gives
\[
       (\nabla'_p S)a-(\nabla'_a S)p=-S T(p,a).
\]
Projection and \eqref{eq:projected-mixed} now give
\((\alpha(a)-\delta(a))p=(\alpha(p)-\delta(p))a\).
Since \(\dim U\ge2\), this determines \(\delta=\alpha|_U\).

\smallskip\noindent\emph{The curvature contraction.}
Let \(Z\) be the metric dual of \(\alpha\). Take \(p=a\in U\)
and \(q=Z\) in \eqref{eq:mixed-form}. By \eqref{eq:curv},
\(\alpha(R(p,\bar Z)p)=c\alpha(p)^2\). Using \(\alpha q_U=\alpha\)
and \eqref{eq:projected-mixed}, we obtain
\[
        \tfrac12\alpha(p)^2=2\alpha(p)^2+3\alpha(p)\alpha(Sp).
\]
For any \(p\) with \(\alpha(p)\ne0\) we can take \(e=p/\alpha(p)\)
in our choice of \(U\). Thus \(\alpha S=-\alpha/2\) throughout
the open set. Differentiating this identity and using
\(\nabla'_p\alpha=-2\alpha(p)\alpha\) gives
\(\alpha((\nabla'_p S)a)=0\). Yet applying \(\alpha\) to
\eqref{eq:projected-mixed} gives \(\tfrac52\alpha(p)\alpha(a)\)
for \(p,a\in U\), a contradiction when \(p=a=e\).
\end{proof}

\begin{proof}[Proof of Proposition~\ref{prop:repeated}]
An identity on an open set of directions holds in every direction
by polynomiality. Apply Lemma~\ref{lem:normal-form} on the resulting
open set of points. For \(w\in \mathcal T\) we have \(\Pi w=w\), hence
\(T(a,w)=\mu(a)w\). All hypotheses of Lemma~\ref{lem:projected}
now hold with \(\alpha=\mu\), giving the contradiction.
\end{proof}

\vspace{0.7cm}

\addtocontents{toc}{\protect\smallskip}
\noindent\textbf{Generative AI disclosure.}
We used OpenAI's ChatGPT and Codex extensively to explore how our
earlier rigidity proof could extend beyond the Bismut torsion-parallel case.
We asked what could replace the Lie-bracket argument. We explored
many directions and obtained partial results. In our interaction
with the tools, we came to understand the geometric ideas behind
these results and why they fell short of the general case.
Eventually the tools supplied the main technical ideas, including
the use of geodesic triangles to study torsion. We developed the
exposition around the geometry behind the proof and drew out the
arguments that can be used elsewhere. We checked the arguments and take
full responsibility for the mathematical claims and proofs in this
paper.

\vspace{0.3cm}

\noindent\textbf{Declaration of competing interests.}
The authors declare that they have no competing interests.

\vspace{0.3cm}

\noindent\textbf{Statement on data availability.}
Data sharing is not applicable to this article as no datasets were generated during the current study.


\end{document}